\documentclass{amsart}

\usepackage[utf8]{inputenc}
\usepackage[colorlinks=true, linkcolor=black, citecolor=black, filecolor=black, urlcolor=black, pdfborder={0 0 0}, linktoc=all]{hyperref}
\usepackage{amsmath, amsthm, amssymb, mathtools, empheq, cite, enumitem}
\usepackage{todonotes, diagbox,cleveref, caption, subcaption, graphicx, pdfpages, pgf, pgfplots, tikz, pgfplots, tikz-cd,pgfmath, mathpazo, ifthen, color}
\usepackage[x11names, table]{xcolor}
\usetikzlibrary{calc, math, intersections, arrows, patterns.meta}
\pgfplotsset{compat=1.8}
\usepackage[framemethod=TikZ]{mdframed}
\usepgfplotslibrary{groupplots}
\makeatletter
\usepackage{stackengine}
\newtheorem{theorem}{Theorem}[section]
\newtheorem{corollary}[theorem]{Corollary}
\newtheorem{proposition}[theorem]{Proposition}
\newtheorem{lemma}[theorem]{Lemma}

\theoremstyle{definition}
\newtheorem{definition}[theorem]{Definition}
\newtheorem{example}[theorem]{Example}

\newtheorem{remark}[theorem]{Remark}

\newtheorem{observation}[theorem]{Observation}

\newtheorem{notation}[theorem]{Notation} 

\newcommand{\rank}[1]{\operatorname{rank}({#1})}
\newcommand{\NC}[1]{\operatorname{NC}({#1})}
\newcommand{\Dyck}[1]{\operatorname{Dyck}({#1})}
\newcommand{\Park}[1]{\operatorname{Park}({#1})}

\newcommand{\NCs}[1]{\operatorname{NC}_{#1}}
\newcommand{\Catt}[2]{\operatorname{Cat}^{(#1)}(#2)}

\newcommand{\NCm}[2]{\operatorname{NC}^{#1}_{#2}}
\newcommand{\Catp}[2]{\operatorname{Cat}^{#1}(#2)}
\newcommand{\arcc}[3]{#1 \mathbin{\stackon[-1.5pt]{$\smallfrown$}{$\scriptstyle #3$}} #2}
\newcommand{\dist}[2]{\operatorname{dist}({#1}, {#2})}

\makeatletter
\renewcommand{\p@subfigure}{\thefigure\space(}
\crefformat{subfigure}{#2Figure~#1)#3}
\Crefformat{subfigure}{#2Figure~#1)#3}
\makeatother

\title[$s$-Noncrossing Partitions]{$s$-Noncrossing Partitions
}
\author[C.~Ceballos]{Cesar Ceballos}
\address[C.~Ceballos]{Institute of Geometry, University of Technology Graz, Austria}
\email{cesar.ceballos@tugraz.at}
\author[M.~M\"uller]{Matthias M\"uller}
\address[M.~M\"uller]{Institute of Geometry, University of Technology Graz, Austria}
\email{matthias.mueller@tugraz.at}

\newcommand{\defn}[1]{{\color{green!50!black}\textbf{\emph{#1}}}}


\begin{document}

\begin{abstract}
We introduce the poset of $s$-noncrossing partitions for a sequence $s$ of positive integers and generalize classical enumerative results. 
In particular, using purely bijective proofs, we find the number of $k$-multichains, the sum of the evaluation of the Möbius function at the top elements, and the number of maximal chains in terms of generalized parking functions.
\end{abstract}

\maketitle

\tableofcontents

\section{Introduction}

Noncrossing partitions are fundamental combinatorial objects that bridge diverse areas of mathematics, from combinatorics and free probability theory to cluster algebras, hyperplane arrangements, and Coxeter groups. They were introduced by Kreweras in~1972~\cite{kreweras1972} and possess a natural refinement order giving rise to the lattice of noncrossing partitions. This lattice exhibits remarkable enumerative properties; most fundamental is that its elements are counted by the Catalan numbers $C_n = \frac{1}{n+1}\binom{2n}{n}$. The following classical results are particularly relevant for our purposes.

\begin{theorem}[Kreweras 1972 \textnormal{\cite{kreweras1972}}]\label{kreweras1}
The number of multichains $x_1 \leq x_2 \leq \dots \leq x_k$ in the lattice of noncrossing partitions $\NC{n}$ is the Fuss-Catalan number $\frac{1}{kn+1} \binom{(k+1)n}{n}$.
\end{theorem}

\begin{corollary}[Kreweras 1972 \textnormal{\cite{kreweras1972}}]\label{kreweras2}
For the lattice of noncrossing partitions $\NC{n}$:
\begin{enumerate}
    \item The M\"obius function satisfies $\mu_{\NC{n}}(\hat{0},\hat{1}) = (-1)^{n-1}C_{n-1}$. \label{kreweras2_item1}
    \item The number of maximal chains is $n^{n-2}$, which corresponds to the number of parking functions of length $n-1$. \label{kreweras2_item2}
\end{enumerate}
\end{corollary}

In~\Cref{section_s_noncrossing_partitions}, we introduce a family of combinatorial objects called \defn{$s$-noncrossing partitions}, where $s=(s_1,\dots,s_n)$ is a sequence of positive integers. As shown in~\cite{mueller2026vcorelabelorder}, these partitions are in bijection with \defn{$\nu$-Dyck paths} for $\nu = \nu(s) \coloneqq NE^{s_1} \dots NE^{s_n}$, that is, lattice paths from the starting point to the final point of $\nu$ that stay weakly above $\nu$. By a result of Kreweras, they are counted by the determinantal formula  
$$ \det \left( \binom{\sum_{k=1}^{i} s_k + 1}{j - i + 1} \right)_{\! 1 \le i, j \le n-1},$$
which can be considered as the \defn{$s$-Catalan number}. The classical and Fuss-Catalan Catalan numbers are recovered when $s=1^n=(1,\dots,1)$ and $s=m^n=(m,\dots,m)$, respectively. 

The $s$-noncrossing partitions carry a natural refinement order, which we denote by~$\NCs{s}$; see~\Cref{Fig_s_ncp} for an example. This poset provides a simple combinatorial model for Reading's core label order of the corresponding $\nu$-Tamari lattice~\cite{mueller2026vcorelabelorder}, a lattice introduced by Préville-Ratelle and Viennot~\cite{preville2017nutamari}, which has important connections to algebraic combinatorics, geometry, and representation theory.

Our goal is to investigate the enumerative properties of the poset of $s$-noncrossing partitions. 
Let $ks=(ks_1,\dots,ks_n)$ denote the component-wise scaling of $s$ by a positive integer $k$. We generalize Theorem~\ref{kreweras1} as follows:

\begin{theorem}\label{first_maintheorem}
The number of $k$-multichains $x_1\leq \dots \leq x_k$ of $s$-noncrossing partitions is equal to the number of $ks$-noncrossing partitions.
\end{theorem}

We denote the set of maximal elements of~$\NCs{s}$ by $\mathbb{\hat{1}}$ and consider the path $\nu^{\downarrow} = \nu^{\downarrow}(s) \coloneqq E^{s_1-1} \dots NE^{s_n}$.
Using natural extended definitions of Dyck paths and parking functions, we generalize Corollary~\ref{kreweras2} as follows:

\begin{theorem}\label{second_maintheorem}
For a sequence $s=(s_1,\dots,s_n)$ of positive integers, the poset $\NCs{s}$ satisfies:
\begin{enumerate}
    \item $\sum_{\alpha \in \mathbb{\hat 1}} \mu_{\NCs{s}} (\hat{0}, \alpha) =  {(-1)}^{n-1} \cdot$ $\# \{\nu^\downarrow \text{-Dyck paths}\}$.\label{second_maintheorem1}
    \item The number of maximal chains in $\NCs{s}$ is the number of $\nu^\downarrow$-parking functions.\label{second_maintheorem2}
\end{enumerate}
\end{theorem}


Specializing our results to $s=(1,\dots,1)$ recovers the classical
enumerative formulas for noncrossing partitions
(\Cref{kreweras1,kreweras2}).
Several further generalizations of these results have been explored,
in particular within the framework of finite Coxeter groups and their
Fuss--Catalan extensions
\cite{chapoton_eneumerative_2004,Edelman1980_chain,REINER1997195,Reiner2004,Armstrong2009}.
We discuss in \Cref{section::relations} how these results relate to
our framework and how our formulas specialize to the corresponding
Coxeter-theoretic enumerations.

Another well-studied generalization is given by rational noncrossing
partitions (also called inhomogeneous noncrossing partitions),
introduced by Armstrong, Rhoades, and Williams~\cite{Arm2013}.
These are defined for pairs of coprime positive integers $(a,b)$ and
carry a natural poset structure given by refinement.
In the Fuss--Catalan case, where $(a,b)=(n,mn+1)$, the underlying
partitions are precisely the $m$-divisible noncrossing partitions
of $[mn]$. However, the resulting poset differs from the poset of
$s$-noncrossing partitions for $s=m^n$.
Nevertheless, these two posets share striking enumerative
properties: they have the same number of maximal chains and the same
sum of Möbius function values over their maximal elements.
We illustrate this coincidence and show that it does not extend
to the general rational case.

\section{Multichains and scaled \texorpdfstring{$s$-}-noncrossing partitions}\label{section_s_noncrossing_partitions}

In this section, we introduce a class of combinatorial objects called \emph{$s$-noncrossing partitions}, which generalize the classical notion of noncrossing partitions. 
Recall that for a positive integer $n$, a partition $\alpha$ of $[n]:=\{1,\ldots,n\}$ is \defn{noncrossing} if there do not exist integers \(1\leq a<b<c<d\leq n\) such that \(a,c\) belong to one block of~$\alpha$ and \(b,d\) belong to another block of~$\alpha$.
Equivalently, place $1,2,\ldots,n$ in this order on a horizontal line. For each block of $\alpha$, connect its elements by arcs drawn above the line, with consecutive elements of the block connected by an arc. The partition~$\alpha$ is noncrossing if it can be drawn such that no two such arcs cross.
We say that $\alpha$ \defn{refines} $\alpha'$ if every block of $\alpha'$ is a union of blocks from $\alpha$; in that case, we write $\alpha\leq \alpha'$.
The \defn{poset of noncrossing partitions} of $[n]$ with this refinement order is denoted by $\NC{n}$.

For a finite sequence of positive integers $s = (s_1, \dots, s_n)$, we let $\vert{}s\vert{} = s_1 + \dots + s_n$ and define $[s] = \{1, \dots, \vert{}s\vert{}\}$ consisting of the numbers from $1$ up to $\vert{}s\vert{}$. For each $j \in [n]$, we define the \defn{strip}~$S_j \subseteq [s]$ as the set of indices $S_j = \{s_0 + \dots + s_{j-1} + 1, \dots, s_1 + \dots + s_j\},$ with $s_0 = 0$. The minimal element of~$S_j$ is called a \defn{first column index} of $[s]$.

\begin{definition}\label{def_s_ncp}
A subset $B \subseteq [s]$ satisfies the \defn{first column property} if
\begin{equation}\tag{FCP}\label{first_column_property}
    \text{every non-minimal element of } B \text{ is a first column index of } [s].
\end{equation}
An \defn{$s$-noncrossing partition} $\alpha$ is a noncrossing partition of $[s]$ such that each of its blocks satisfies the first column property~\eqref{first_column_property}. 
We denote by $\NCs{s}$ the \defn{poset of $s$-noncrossing partitions} ordered by refinement. For a sequence $s = (s_1, \dots, s_n)$ and an integer $k \ge 0$, we define the \defn{scaled sequence}~$k s \coloneqq (k s_1, \dots, k s_n)$.
\end{definition}

\begin{example}
Let $s=(1,2,1)$, so that $[s]=\{1,2,3,4\}$, with first column indices $1$, $2$, and $4$. The resulting poset of $s$-noncrossing partitions, $\NCs{s}$, is illustrated in~\Cref{Fig_s_ncp}, where the first column indices are circled. As an example of~\Cref{first_maintheorem}, one can verify that, for $k=2$, there are exactly $18$ $k$-multichains in $\NCs{s}$, which coincides with the number of $ks$-noncrossing partitions.

 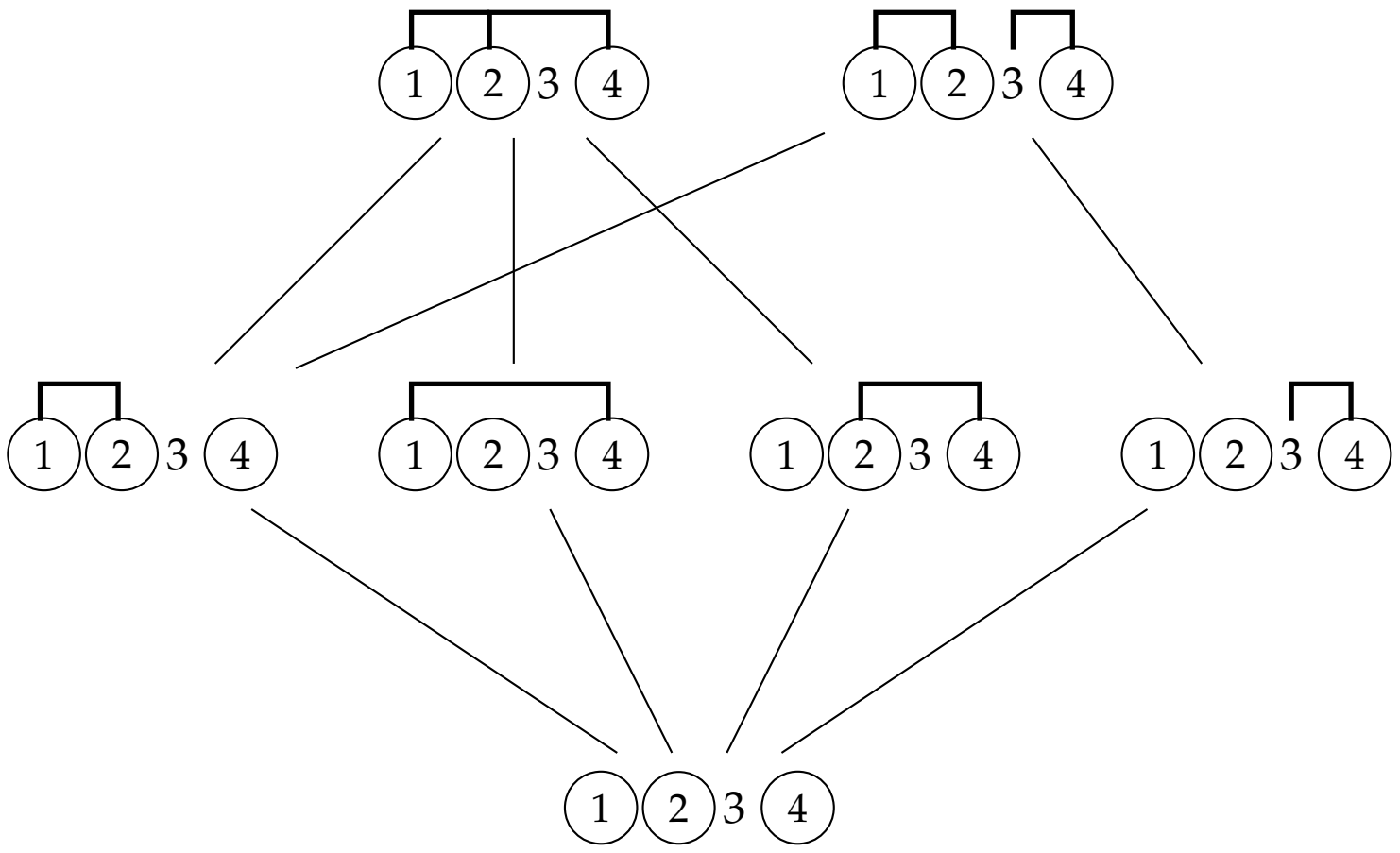
\begin{figure}[h]
\centering
\begin{tikzpicture}[x=1.3cm,y=1.3cm]
  \def\n{4}
      \node at (-.5,-3)    (I)  {%
\begin{tikzpicture}[scale=0.2] 
    \node[anchor=south west,scale=.8, circle, draw] (n1) at (-2,-.6) {\color{black}{$1$}};    
    \node[anchor=south west,scale=.8, circle, draw] (n2) at (.1,-.6) {\color{black}{$2$}};
    \node[anchor=south west,scale=.8, circle, draw] (n4) at (3.3,-.6) {\color{black}{$4$}};
\node[scale=0.9] at (2.3,0.1) {$3$};

\end{tikzpicture}
      };
      \node at (-3.5,-1) (A1) {%
\begin{tikzpicture}[scale=0.2] 
    \node[anchor=south west,scale=.8, circle, draw] (n1) at (-2,-.6) {\color{black}{$1$}};    
    \node[anchor=south west,scale=.8, circle, draw] (n2) at (.1,-.6) {\color{black}{$2$}};
    \node[anchor=south west,scale=.8, circle, draw] (n4) at (3.3,-.6) {\color{black}{$4$}};
\node[scale=0.9] at (2.3,0.1) {$3$};

\draw[line width=1pt] (0.7,1)--(0.7,2)--(-1.4,2)--(-1.4,1); 
\end{tikzpicture}
      };
      \node at (-1.5,-1)  (A2) {%
\begin{tikzpicture}[scale=0.2] 
    \node[anchor=south west,scale=.8, circle, draw] (n1) at (-2,-.6) {\color{black}{$1$}};    
    \node[anchor=south west,scale=.8, circle, draw] (n2) at (.1,-.6) {\color{black}{$2$}};
    \node[anchor=south west,scale=.8, circle, draw] (n4) at (3.3,-.6) {\color{black}{$4$}};
\node[scale=0.9] at (2.3,0.1) {$3$};

\draw[line width=1pt] (-1.4,1)--(-1.4,2)--(3.9,2)--(3.9,1); 
\end{tikzpicture}
      };
      \node at (.5,-1)   (A3) {%
\begin{tikzpicture}[scale=0.2] 
  \node[anchor=south west,scale=.8, circle, draw] (n1) at (-2,-.6) {\color{black}{$1$}};    
    \node[anchor=south west,scale=.8, circle, draw] (n2) at (.1,-.6) {\color{black}{$2$}};
    \node[anchor=south west,scale=.8, circle, draw] (n4) at (3.3,-.6) {\color{black}{$4$}};
\node[scale=0.9] at (2.3,0.1) {$3$};

\draw[line width=1pt] (0.7,1)--(0.7,2)--(3.9,2)--(3.9,1); 
\end{tikzpicture}
      };
      \node at (2.5,-1)  (A4) {%
\begin{tikzpicture}[scale=0.2] 
    \node[anchor=south west,scale=.8, circle, draw] (n1) at (-2,-.6) {\color{black}{$1$}};    
    \node[anchor=south west,scale=.8, circle, draw] (n2) at (.1,-.6) {\color{black}{$2$}};
    \node[anchor=south west,scale=.8, circle, draw] (n4) at (3.3,-.6) {\color{black}{$4$}};
\node[scale=0.9] at (2.3,0.1) {$3$};

\draw[line width=1pt] (2.3,1)--(2.3,2)--(3.9,2)--(3.9,1); 

\end{tikzpicture}
      };
      \node at (-1.5,1)  (alpha) {%
\begin{tikzpicture}[scale=0.2] 
    \node[anchor=south west,scale=.8, circle, draw] (n1) at (-2,-.6) {\color{black}{$1$}};    
    \node[anchor=south west,scale=.8, circle, draw] (n2) at (.1,-.6) {\color{black}{$2$}};
    \node[anchor=south west,scale=.8, circle, draw] (n4) at (3.3,-.6) {\color{black}{$4$}};
 \node[scale=0.9] at (2.3,0.1) {$3$};

\draw[line width=1pt] (0.7,1)--(0.7,2)--(3.9,2)--(3.9,1); 
\draw[line width=1pt] (0.7,2)--(-1.4,2)--(-1.4,1);

\end{tikzpicture}
      };
      \node at (1,1)   (beta) {%
\begin{tikzpicture}[scale=0.2] 
    \node[anchor=south west,scale=.8, circle, draw] (n1) at (-2,-.6) {\color{black}{$1$}};    
    \node[anchor=south west,scale=.8, circle, draw] (n2) at (.1,-.6) {\color{black}{$2$}};
    \node[anchor=south west,scale=.8, circle, draw] (n4) at (3.3,-.6) {\color{black}{$4$}};
\node[scale=0.9] at (2.3,0.1) {$3$};

\draw[line width=1pt] (2.3,1)--(2.3,2)--(3.9,2)--(3.9,1); 
\draw[line width=1pt] (0.7,1)--(0.7,2)--(-1.4,2)--(-1.4,1); 

\end{tikzpicture}
      };

      \draw (I) -- (A1) -- (alpha);
      \draw (I) -- (A2) -- (alpha);
      \draw (I) -- (A3) -- (alpha);
      \draw (I) -- (A4) -- (beta);
      \draw (A1) -- (beta);
  \end{tikzpicture}
\caption{The poset of $s$-noncrossing partitions for $s=(1,2,1)$.}
\label{Fig_s_ncp}
\end{figure}
\end{example}

\begin{remark}
    For the sequence $s=1^n=(1,\dots,1)$, every index is a first column index. Therefore, the poset of $s$-noncrossing partitions is the classical lattice of noncrossing partitions $\NC{n}$.
\end{remark}

\begin{remark}\label{reamrk_lastentry}
    Note that for a sequence of positive integers $s = (s_1, \dots, s_n)$, the poset~$\NCs{s}$ is isomorphic to $\NCs{s'}$, where~$s' = (s_1, \dots, s_{n-1}, 1)$. This follows because the last $s_{n}-1$ indices of $n$ are nonfirst column indices. By Definition~\ref{def_s_ncp}, any element of a block that is not the minimum must be a first column index, therefore, these indices can only serve as the minimal elements of their respective blocks. Since there are no larger first column indices available to be merged with, they necessarily appear as singleton blocks.
\end{remark}

\subsection{Paths on \texorpdfstring{$s$-}-noncrossing partitions}\label{section::paths_on_ncp}
We will establish \Cref{first_maintheorem} by constructing a bijection between $ks$-noncrossing partitions and $k$-multichains $x_1 \le \cdots \le x_k$ of~$s$-noncrossing partitions. To this end, we first introduce the notion of paths on a $ks$-noncrossing partition. Our primary objective is to establish that these paths exhibit a specific nested structure, as detailed in Proposition~\ref{nested_property}.

\begin{notation}
    We relabel the elements of a scaled sequence $ks$ from left to right as $1^{k}, \dots, 1^{1},$ $2^{k}, \dots, 2^{1},$ $\dots,$ $\vert{}s\vert{}^{k}, \dots, \vert{}s\vert{}^{1}$.
\end{notation}

\begin{lemma}\label{lemma_scaled_first_column_index}
 The first column indices of $[ks]$ are of the form $b^{k}$ where $b \in[s]$ is a first column index of $[s]$ and we refer to them by omitting the upper index $b=b^{k}$.
\end{lemma}
\begin{proof}
    A first column index $b$ of $[s]$ is the minimal element of its strip $b\in S_j$, meaning $b = s_0 + \cdots + s_{j-1} + 1$. This is $( s_0 + \cdots + s_{j-1})$-many elements are smaller than~$b$. In the scaled sequence $ks$ each element $i<b$ is replaced by $k$ elements, identified with $i^k,\dots,i^1$. Hence, there are $k( s_0 + \cdots + s_{j-1})$-many elements smaller than $b^k$, the leftmost copy of $b$. This is equivalent to $b^k = k(s_0 + \cdots + s_{j-1}) + 1$, which is precisely the condition for $b^k$ to be a first column index of $[k s]$.
\end{proof}

\begin{definition}\label{def_edge}
    Let $\alpha$ be a $ks$-noncrossing partition. An \defn{edge} of $\alpha$ is a pair $(a^i, b)$ such that $a<b$ and the elements~$a^i$ and $b$ belong to the same block of $\alpha$, and there is no element $c$ in this block satisfying $a < c < b$. 
    We refer to $i$ as the~\defn{color} of the edge $(a^i, b)$. Equivalently, edges of $\alpha$ correspond to pairs of consecutive elements in a block of $\alpha$. The \defn{edge decomposition} of $\alpha$ is the collection of all its edges. An example is illustrated in \Cref{Fig_edge_decomposition}.
     \begin{figure}[h]
    \centering
    \includegraphics[width=0.8\textwidth]{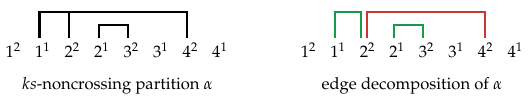} 
    \caption{Edge decomposition of a $ks$-noncrossing partition~$\alpha$ for~$s=(1,1,1,1)$ and $k=2$.}
    \label{Fig_edge_decomposition}
    \end{figure}
\end{definition}
\begin{remark}\label{remark_entering}
The edge decomposition of a $ks$-noncrossing partition $\alpha$ is unique. In particular, two edges ending at the same value $c$ must be the same; more precisely, if $(a^i,c)$ and $(b ^j,c)$ are edges of $\alpha$, then $a=b$ and $i=j$.
\end{remark}
\begin{definition}\label{def_path}
    A $ks$-noncrossing partition~$\alpha$ has an \defn{increasing path $a_0^{i_0}\rightarrow a_\ell$} if there are numbers $a_0<a_1<\dots <a_\ell$ and~$i_0,\dots,i_{\ell-1}\in[k]$ such that the column indices~$a_{r-1}^{i_{r-1}}, a_r$ belong to the same block of $\alpha$ for $r=1,\dots,\ell$. In other words, there are edges of the form 
    $$(a_0^{i_0}, a_1), (a_1^{i_1}, a_2),\dots , (a_{\ell-1}^{i_{\ell-1}}, a_\ell).$$
    An increasing path $a_0^{i_0}\rightarrow a_\ell$ starting at $a_0^{i_0}$ is \defn{maximal} if $a_\ell$ is the largest possible value among all such paths. We denote the \defn{maximal path} starting with an edge~$(a^i,b)$ by $\mathcal{P}_\alpha (a^i,b)=(a_0^{i_0}, a_1), (a_1^{i_1}, a_2),\dots , (a_{\ell-1}^{i_{\ell-1}}, m)$, such that~$(a_0^{i_0}, a_1)=(a^i,b)$ and $m$ is maximal. The \defn{maximal restricted path} $\widetilde{\mathcal{P}}_\alpha (a^i,b)$ is the maximal path starting at~$(a^i,b)$, that after leaving $(a^i,b)$ traverses only edges whose colors are greater than~$i$.
\end{definition}

\begin{example}\label{example_paths}
Set $s=(1,1,1,1,1,1,1,1)$ and $k=3$, and let $\alpha$ be the $ks$-noncrossing partition illustrated in \Cref{Fig_path}. The maximal path $\mathcal{P}_\alpha(1^2,5)$ is given by $\mathcal{P}_\alpha(1^2,5)=(1^2,5),(5^1,6),(6^3,8)$. The maximal restricted path~$\widetilde{\mathcal{P}}_\alpha (1^2,5)$ uses only the edge $(1^2,5)$, as illustrated in~\Cref{Fig_restricted_path}, because the edge $(5^1,6)$ has a smaller color that cannot be used.
    \begin{figure}[h]
    \centering
    \includegraphics[width=1\textwidth]{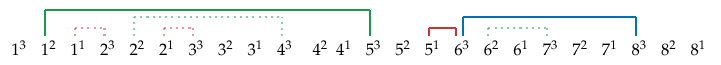} 
    \caption{The maximal path $\mathcal{P}_\alpha (1^2,5)$ on a $3s$-noncrossing partition $\alpha$ for $s=(1,1,1,1,1,1,1,1)$.}
    \label{Fig_path}
    \end{figure}
     \begin{figure}[h]
    \centering
    \includegraphics[width=1\textwidth]{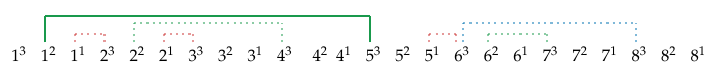} 
    \caption{The maximal restricted path $\widetilde{\mathcal{P}}_\alpha (1^2,5)$ on a $3s$-noncrossing partition $\alpha$ for $s=(1,1,1,1,1,1,1,1)$.}
    \label{Fig_restricted_path}
    \end{figure}
\end{example}

\begin{lemma}[Nested Property $1$]\label{nested_property_1}
    If two increasing paths end at the same $b\in[ks]$, then one must be a sufix of the other.
\end{lemma}
\begin{proof}
    Let $\mathcal{P}'$ and $\mathcal{P}$ be two paths ending at the same vertex $b \in [ks]$. By Remark~\ref{remark_entering}, their last edge must be equal. Applying this argument inductively backward along the paths proves the result.
\end{proof}

\begin{lemma}\label{lemma_subpath}
For any edge $(a^i,b)$ of a $ks$-noncrossing partition $\alpha$, the maximal restricted path $\widetilde{\mathcal{P}}_\alpha (a^i,b)$ is a subpath of the maximal path $\mathcal{P}_\alpha (a^i,b)$.
\end{lemma}

\begin{proof}
Let $\mathcal{P}_\alpha (a^i,b) = (a_0^{i_0},a_1), (a_1^{i_1} , a_2), \dots, (a_{\ell-1}^{i_{\ell-1}}, m)$ be the maximal path starting with the edge $(a^i,b)$, where~$m$ is maximal. Similarly, let the maximal restricted path be $\widetilde{\mathcal{P}}_\alpha (a^i,b) = (b_0^{j_0},b_1), (b_1^{j_1}, b_2), \dots, (b_{r-1}^{j_{r-1}}, \widetilde{m})$, where $j_1,\dots ,j_{r-1} > i$ and $\widetilde{m}$ maximal. We prove the claim by induction on the number of edges of the maximal restricted path. By Definition~\ref{def_path}, $\mathcal{P}_\alpha (a^i,b)$ and $\widetilde{\mathcal{P}}_\alpha (a^i,b)$, start with the edge $(a^i,b)$. Thus,~$a_0^{i_0} = b_0^{j_0} = a^i$ and $a_1 = b_1 = b$, which establishes the base case. For the inductive step, assume that the first $k$ edges coincide. Consider the~$(k+1)$st edge~$(b_{k}^{j_{k}}, b_{k+1})$ of the maximal restricted path~$\widetilde{\mathcal{P}}_\alpha (a^i,b)$. If no such edge exists, the claim holds. Since the edge starting at $a^{i_{k}}$ is unique, it is enough to show~$i_{k}=j_{k}$. Suppose, for contradiction, that $i_{k} \neq j_{k}$. If $i_{k} > j_{k}$, the existence of the edge~$(a_k^{i_k}, a_{k+1})$, together with the noncrossing property, implies that the maximal restricted path~$\widetilde{\mathcal{P}}_{\alpha}(a^i,b)$ cannot pass beyond the vertex $a_{k+1}-1$. This contradicts the assumed maximality of~$\widetilde{\mathcal{P}}_{\alpha}(a^i,b)$. The symmetric case $i_{k} < j_{k}$ yields a contradiction to the maximality of~$\mathcal{P}_{\alpha}(a^i,b)$. Hence $i_{k} = j_{k}$. Applying the induction hypothesis then shows that every edge of $\widetilde{\mathcal{P}}_{\alpha}(a^i,b)$ appears in $\mathcal{P}_{\alpha}(a^i,b)$.
\end{proof}

\begin{proposition}[Nested Property $2$]\label{nested_property}
The following properties hold for maximal paths on a~$ks$-noncrossing partition $\alpha$:
\begin{enumerate}

    \item If $\mathcal{P}_\alpha (a^i,b) = (a_0^{i_0}, a_1), (a_1^{i_1}, a_2), \dots, (a_\ell^{i_\ell}, m)$, then for any $0 \leq j \leq \ell$, the maximal path originating at the edge $(a_j^{i_j}, a_{j+1})$ is the suffix of $\mathcal{P}_\alpha (a^i,b)$ starting with the edge $(a_j^{i_j}, a_{j+1})$. In symbols, \[\mathcal{P}_\alpha (a_j^{i_j}, a_{j+1}) = (a_j^{i_j}, a_{j+1}), \dots, (a_\ell^{i_\ell}, m).\] \label{nested1}

    \item If an edge $(\hat{a}^j, \hat{b})$ belongs to the maximal restricted path $\widetilde{\mathcal{P}}_\alpha (a^i,b)$, then the maximal restricted path originating at $(\hat{a}^j, \hat{b})$ is contained within~$\widetilde{\mathcal{P}}_\alpha (a^i,b)$, 
    \[ \widetilde{\mathcal{P}}_\alpha (\hat{a}^j, \hat{b}) \subseteq \widetilde{\mathcal{P}}_\alpha (a^i,b). \] \label{nested2}
\end{enumerate}
\end{proposition}
\begin{proof}
\eqref{nested1}: By definition, both $\mathcal{P}_\alpha (a^i, b)$ and $\mathcal{P}_\alpha (a_j^{i_j}, a_{j+1})$ contain the edge $(a_j^{i_j}, a_{j+1})$. We proceed by induction to show that all subsequent edges must coincide. Assume both paths have reached the vertex $a_{k+1}$ for some $k \geq j$, and let $(a_{k+1}^{j'}, c)$ be the next edge in the path $\mathcal{P}_\alpha (a_j^{i_j}, a_{j+1})$. We compare this with the edge $(a_{k+1}^{i_{k+1}}, a_{k+2})$ from the original maximal path $\mathcal{P}_\alpha (a^i, b)$. Assume for contradiction, $j' \neq i_{k+1}$. Otherwise, we are done by Remark~\ref{remark_entering}. We distinguish two cases:
\begin{itemize}
    \item If $j' < i_{k+1}$, the edge $(a_{k+1}^{j'}, c)$ cannot cross the edge $(a_{k+1}^{i_{k+1}}, a_{k+2})$, hence the path can reach at most $a_{k+2}-1$. This contradicts the maximality of $\mathcal{P}_\alpha (a_j^{i_j}, a_{j+1})$, as the path could have reached a larger terminal column index by choosing the edge with color $i_{k+1}$.

    \item If $j' > i_{k+1}$, then by Remark~\ref{remark_entering}, the target vertex $c$ cannot be any of $\{a_{k+2}, \dots, a_\ell, m\}$, because these vertices already possess unique entering edges in $\alpha$. Furthermore, the noncrossing property prevents 
    $(a_{k+1}^{j'}, c)$ from terminating between these vertices without creating a crossing. Consequently, $c>m$. However, this contradicts the maximality of the original path $\mathcal{P}_\alpha (a^i, b)$, which must reach the largest possible $m$.
\end{itemize}
It follows that $j' = i_{k+1}$ and $c = a_{k+2}$. By induction, the edges of $\mathcal{P}_\alpha (a_j^{i_j}, a_{j+1})$ coincide with the suffix of $\mathcal{P}_\alpha (a^i, b)$ up to its terminal vertex $m$.

\eqref{nested2}: Let $(\hat{a}^j, \hat{b})$ be an edge in $\widetilde{\mathcal{P}}_\alpha (a^i,b)$ other than the initial edge. By Lemma~\ref{lemma_subpath} and \eqref{nested1} both $\widetilde{\mathcal{P}}_\alpha (a^i, b)$ and $\widetilde{\mathcal{P}}_\alpha (\hat{a}^j, \hat{b})$ are subpaths of the maximal path $\mathcal{P}_\alpha (a^i, b)$. Moreover, by Definition~\ref{def_path}, the color index $j$ must satisfy~$j > i$. Since any subsequent edge in $\alpha$ with a color index $k > j$ also satisfies $k > i$, the set of permissible edges for $\widetilde{\mathcal{P}}_\alpha (\hat{a}^j, \hat{b})$ is a subset of those available to $\widetilde{\mathcal{P}}_\alpha (a^i,b)$. Both paths select the same edges of $\mathcal{P}_\alpha (a^i, b)$ as long as the color index exceeds~$j$. If at any vertex the color $j'$ satisfies $i < j' \leq j$, the restricted path $\widetilde{\mathcal{P}}_\alpha (\hat{a}^j, \hat{b})$ terminates, while the original path $\widetilde{\mathcal{P}}_\alpha (a^i,b)$ potentially continues. In either case, all edges of the former are contained in the latter.
\end{proof}

We say that $b^{i'}$ \defn{lies between} $a^i$ and $c=c^k$ if either $a < b < c$, or if $a = b$ and~$i' < i$.
\begin{lemma}\label{crossing_lemma}
    Let $\mathcal{P}(a^i,c_0)$ be a maximal increasing path in a $ks$-noncrossing partition~$\alpha$ finishing at $c^k=c$. Then every maximal increasing path $\mathcal{P}(b^j,d_0)$ such that $b^j$ lies between $a^i$ and $c$ reaches at most $c-1$.
\end{lemma}
\begin{proof}
Suppose, towards a contradiction, there is a maximal increasing path~$\mathcal{P}(b^j, d_0)$ such that $b^j$ lies between $a^i$ and $c$, and this path reaches at least some element $d > b$. 
Let the path $\mathcal{P}(a^i, c_0)$ be given by $$(a^i, c_0), (c_0^{i_0}, c_1), \dots, (c_{\ell-1}^{i_{\ell-1}}, c_\ell = c).$$
By the noncrossing property of $\alpha$, the element $b^j$ must be such that $b \in \{c_0, \dots, c_{\ell-1}\}$. Therefore, say $b^j = c_m^j$ for some $0 \le m \le \ell-1$, with $j \geq i_m$. Then the subpath~$a^i \to c_m^{k}$, concatenated with the path $c_m^j = b^j \to d$, forms an increasing path in $\alpha$ from $a^i$ reaching $d > b$. This contradicts the maximality of $\mathcal{P}(a^i, c_0)$.
\end{proof}

\subsection{From \texorpdfstring{$ks$-}-noncrossing partitions to \texorpdfstring{$k$-}-multichains}

We identify $k$-multichains of $s$-noncrossing partitions with $k$-tuples $\mathbf{x}=(x_1, \dots , x_k)$ such that $x_1 \leq \dots \leq x_k$.
In this subsection, we construct a map 
$$\tau \colon \{ks\text{-noncrossing partitions}\} \longrightarrow \{k\text{-multichains in } \NCs{s}\}, $$
which sends a $ks$-noncrossing partition $\alpha$ to a $k$-tuple $\tau(\alpha) = (\tau_1(\alpha), \dots, \tau_k(\alpha))$.

\begin{definition}\label{definition_tau}
The $k$-tuple $\tau(\alpha)=(\tau_1(\alpha),\dots,\tau_k(\alpha))$ of $s$-noncrossing partitions associated to $\alpha$ is defined recursively as follows. By definition, $\tau_0$ is the partition into singleton blocks, and $\tau_\ell(\alpha)$ is obtained by merging the block of $i$ with the block of $j$ in~$\tau_{\ell-1}(\alpha)$ for every maximal increasing path $i^\ell\rightarrow j$ starting at $i^\ell$ in $\alpha$.
\end{definition}

\begin{notation}
    Given a $k$-multichain  $\mathbf{x}=(x_1, \dots , x_k)$ of $s$-noncrossing partitions, let $B_{x_i}(a)$ denote the block containing the element $a$ in the partition $x_i$. When the multichain $\mathbf{x}$ is clear from context, we simplify this notation to~$B_{i}(a)$.
\end{notation}

\begin{example}\label{ex_tau}
We continue Example~\ref{example_paths}. The image of the $ks$-noncrossing partition $\alpha$ under the map $\tau$ is illustrated in~\Cref{Fig_tau}. For instance, there is a maximal increasing path $1^1\rightarrow 4$, using $(1^1,2)$, $(2^2,4)$ which implies that $1,4$ are merged in~$\tau_1(\alpha)$ (red partition), similarly for $2,3$ and $5,8$. Furthermore, there are maximal increasing paths $1^2\rightarrow 8$, $2^2\rightarrow 4$ and $6^2\rightarrow 7$, which imply that the blocks of $1$ and~$8$, blocks of $2$ and $4$, and blocks of $6$ and $7$ are merged together in $\tau_2(\alpha)$. Finally, the maximal increasing path $6^3\rightarrow 8$ produces a merging of blocks of $6$ and~$8$ in $\tau_3(\alpha)$. 
     \begin{figure}[h]
    \centering
    \includegraphics[width=1\textwidth]{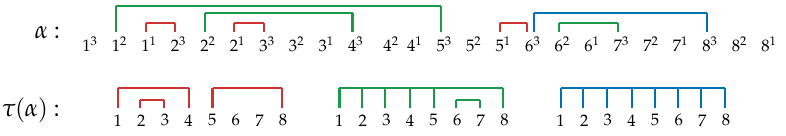} 
    \caption{A $ks$-noncrossing partition $\alpha$ and the $k$-multichain $\tau(\alpha)$ of $s$-noncrossing partitions for $s=(1,1,1,1,1,1,1,1)$ and~$k=3$.}
    \label{Fig_tau}
    \end{figure}
\end{example}

\subsection{The maximal paths arc diagram}
In what follows, we provide an alternative description of the image of $\tau$ in terms of a labeled arc diagram (Proposition~\ref{arc_diagram_restriction}).

\subsubsection{Definition and properties of the maximal paths arc diagram}

\begin{definition}\label{def:alternative_char_tau}
Let $\alpha$ be a $k s$-noncrossing partition. The \defn{maximal paths arc diagram} $\mathcal{A}^\text{path}(\alpha)$ is the labeled graph with vertex set $[s]$ containing an edge (called an \defn{arc}) labeled $i$ between two vertices $a,b \in [s]$ if there exists a maximal increasing path~$a^i \rightarrow b$ in $\alpha$. 
Arcs sharing the same left vertex are drawn from bottom to top in increasing order of their distance $\dist{a}{b} = b - a$. We write $\arcc{a}{b}{i}$ to denote an arc from $a$ to~$b$ with label $i$, or simply $a \smallfrown b$ when omitting the label. Two arcs~$\arcc{a}{c}{}$ and $\arcc{b}{d}{}$ are \defn{crossing} if $a < b < c < d$.
\end{definition}

\begin{example}\label{ex:max_paths_arc_diagram}
The maximal paths arc diagram $\mathcal{A}^\text{path}(\alpha)$ for the $ks$-noncrossing partition $\alpha$ from Example~\ref{ex_tau} is illustrated in \Cref{Fig_max_paths_arc_diagram}. 
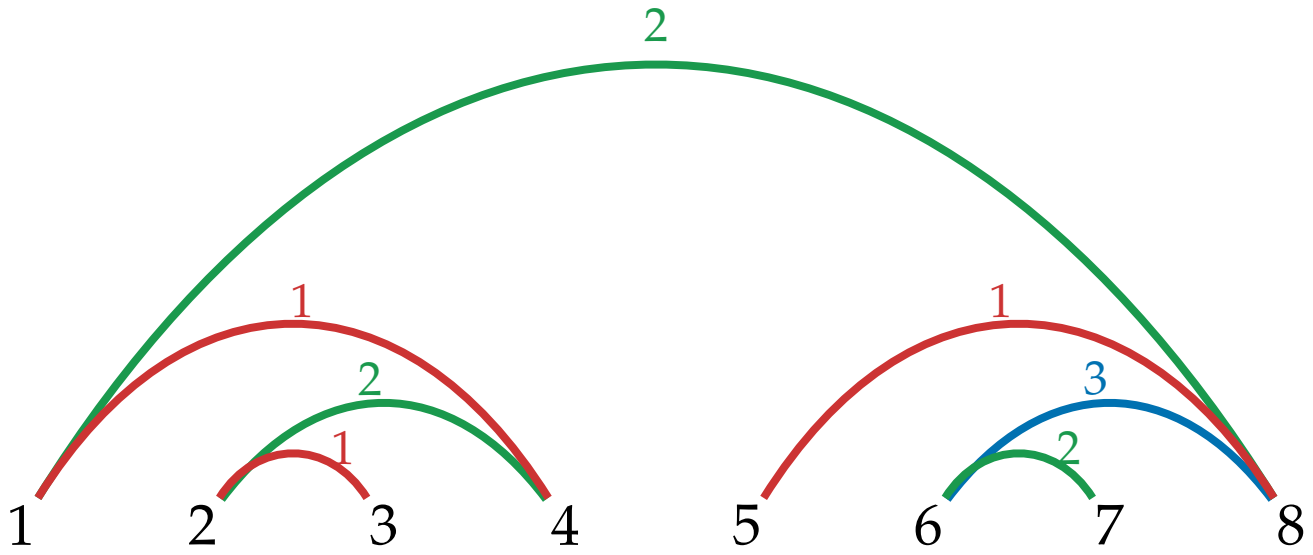
\begin{figure}
    \begin{center}
    \definecolor{red}{rgb}{0.8, 0.2, 0.2}
\definecolor{col2}{rgb}{0.1, 0.6, 0.3}
\definecolor{col2}{named}{col2}
\definecolor{blue}{rgb}{0, 0.445, 0.695}

\scalebox{0.6}{%
    \begin{tikzpicture}[yscale=1.9, baseline=(current bounding box.center)]
        \foreach \x [count=\i] in {0, 2, 4, 6, 8, 10, 12, 14} {
            \node[scale=1.8, anchor=center] at (\x,0) {\i};
        }

        \draw[-, line width=2.5pt, blue, shorten <=10pt, shorten >=10pt] (10,0) to[bend left=35] (14,0);

        \draw[-, line width=2.5pt, col2, shorten <=10pt, shorten >=10pt] (2,0) to[bend left=35] (6,0);        
        \draw[-, line width=2.5pt, col2, shorten <=10pt, shorten >=10pt] (10,0) to[bend left=40] (12,0);
        \draw[-, line width=2.5pt, col2, shorten <=10pt, shorten >=10pt] (0,0) to[bend left=40] (14,0);

        \draw[-, line width=2.5pt, red, shorten <=10pt, shorten >=10pt] (2,0) to[bend left=40] (4,0);
        \draw[-, line width=2.5pt, red, shorten <=10pt, shorten >=10pt] (0,0) to[bend left=40] (6,0);
        \draw[-, line width=2.5pt, red, shorten <=10pt, shorten >=10pt] (8,0) to[bend left=40] (14,0);

        \node[color=red, scale=1.5] at (3.55,.45) {$1$};
        \node[color=red, scale=1.5] at (10.8,1.3) {$1$};
        \node[color=red, scale=1.5] at (3.1,1.3) {$1$};
        
        \node[color=col2, scale=1.5] at (3.85,.85) {$2$};
        \node[color=col2, scale=1.5] at (11.55,.45) {$2$};
        \node[color=col2, scale=1.5] at (7,2.9) {$2$};
        
        \node[color=blue, scale=1.5] at (11.85,.85) {$3$};

    \end{tikzpicture}%
}
    \end{center}
    \caption{Maximal paths arc diagram $\mathcal{A}^\text{path}(\alpha)$ for $\alpha$ in \Cref{Fig_tau}.}
    \label{Fig_max_paths_arc_diagram}
\end{figure}
\end{example}

\begin{lemma}\label{lem_onlyonearc_path}
    For any $ks$-noncrossing partition $\alpha$, there is at most one arc in $\mathcal{A}^\text{path}(\alpha)$ between two vertices $a,b \in [s]$.
\end{lemma}

\begin{proof}
Let $\arcc{a}{b}{i}$ and $\arcc{a}{b}{j}$, with $i < j$, be two distinct arcs between the same vertices~$a,b \in [s]$. By definition, there exist maximal increasing paths $a^i \rightarrow b$ and~$a^j \rightarrow b$ in $\alpha$. Since $a^j$ lies to the left of $a^i$ in $[k s]$, Lemma~\ref{nested_property_1} implies that the path $a^j \rightarrow b$ is a suffix of $a^i \rightarrow b$, which yields a path in $\alpha$ from $a^j$ to $a^i$.

However, since $i < j\leq k$, the element $a^i$ is not a first column index of $[ks]$. Thus, the path entering $a^i$ requires an edge in $\alpha$ ending at $a^i$, which contradicts the assumption that $\alpha$ satisfies the first column property~\eqref{first_column_property}.
\end{proof}

\begin{lemma}\label{A_path_nc}
    The arcs of $\mathcal{A}^\text{path}(\alpha)$ are noncrossing.
\end{lemma}
\begin{proof}
    Suppose toward a contradiction that $\arcc{a}{c}{i}$ and $\arcc{b}{d}{j}$ are two crossing arcs in~$\mathcal{A}^\text{path}(\alpha)$ with $a < b < c < d$. This implies the existence of maximal increasing paths $a^i \rightarrow c$ and~$b^j \rightarrow d$. Since $b^j$ lies between $a^i$ and $c$, by Lemma~\ref{crossing_lemma}, the maximal increasing path $b^j \rightarrow d$ can reach at most $c-1$. This contradicts~$d > c$.
\end{proof}

\begin{lemma}\label{A_path_no_consecutive_arcs}
    The maximal paths arc diagram $\mathcal{A}^\text{path}(\alpha)$ contains no consecutive arcs $a \smallfrown b$ and $b \smallfrown c$.
\end{lemma}
\begin{proof}
    Assume for contradiction that there exist arcs $\arcc{a}{b}{i}$ and $\arcc{b}{c}{j}$. By definition, these correspond to maximal increasing paths $a^i \rightarrow b$ and $b^j \rightarrow c$ in~$\alpha$. Concatenating these paths yields a new increasing path $a^i \rightarrow c$. This establishes an increasing path from $a^i$ to $c$, which contradicts the maximality of the path~$a^i \rightarrow b$.
\end{proof}

\begin{lemma}\label{A_path_forest}
    The graph $\mathcal{A}^\text{path}(\alpha)$ is a forest (i.e. it contains no cycles).
\end{lemma}
\begin{proof}
    Any cycle in $\mathcal{A}^\text{path}(\alpha)$ would necessarily contain either two arcs between two vertices, two consecutive arcs, or a crossing. These possibilities are ruled out by Lemmas~\ref{lem_onlyonearc_path}, \ref{A_path_no_consecutive_arcs}, and~\ref{A_path_nc}, respectively.
\end{proof}

\begin{lemma}\label{A_path_increasing}
In the maximal path arc diagram $\mathcal{A}^\text{path}(\alpha)$, the labels of the outgoing arcs strictly increase from bottom to top.
\begin{figure}[h]
    \begin{center}
    \begin{subfigure}[t]{0.35\textwidth}
    \centering
    \begin{tikzpicture}[yscale=0.5, xscale=0.5, baseline=0]
        \node[circle, fill=black, inner sep=1.5pt] (nb) at (0,0) {};
        \node[circle, fill=black, inner sep=1.5pt] (nc) at (3,0) {};
        \node[circle, fill=black, inner sep=1.5pt] (nd) at (5,0) {};
        \node[circle, fill=black, inner sep=1.5pt] (ne) at (7,0) {};
        \node[scale=2] at (8,1.5) {\color{black}{$\uparrow$}};
        \node[scale=1] at (3,1) {\color{black}{$i$}};
        \node[scale=1] at (4.4,1.5) {\color{black}{$j$}};
        \node[scale=1] at (5.8,2.2) {\color{black}{$k$}};

        \draw[-, line width=1.5pt, black, shorten <=2pt, shorten >=2pt] (nb) to[bend left=80] (nc);
        \draw[-, line width=1.5pt, black, shorten <=2pt, shorten >=2pt] (nb) to[bend left=75] (nd);
        \draw[-, line width=1.5pt, black, shorten <=2pt, shorten >=2pt] (nb) to[bend left=80] (ne);
    \end{tikzpicture}
    \caption{Outgoing arcs: \\strictly increase bottom to top}
\end{subfigure}\hspace{1cm}
\begin{subfigure}[t]{0.35\textwidth}
    \centering
    \begin{tikzpicture}[yscale=0.5, xscale=0.5, baseline=0]
        \node[circle, fill=black, inner sep=1.5pt] (nb) at (0,0) {};
        \node[circle, fill=black, inner sep=1.5pt] (nc) at (3,0) {};
        \node[circle, fill=black, inner sep=1.5pt] (nd) at (6,0) {};

        \draw[-, line width=1.5pt, black, shorten <=2pt, shorten >=2pt] (nb) to[bend left=80] (nc);
        \draw[-, line width=1.5pt, black, shorten <=2pt, shorten >=2pt] (nc) to[bend left=75] (nd);
    \end{tikzpicture}
    \caption{Not allowed}
\end{subfigure}
    \end{center}
    \caption{The local structure of outgoing edges in the maximal path arc diagram $\mathcal{A}^\text{path}(\alpha)$. The up-arrow illustrates the increasing order of the labels ($i < j < k$) from bottom to top.}
    \label{Fig_paths_arc_strucure}
\end{figure}
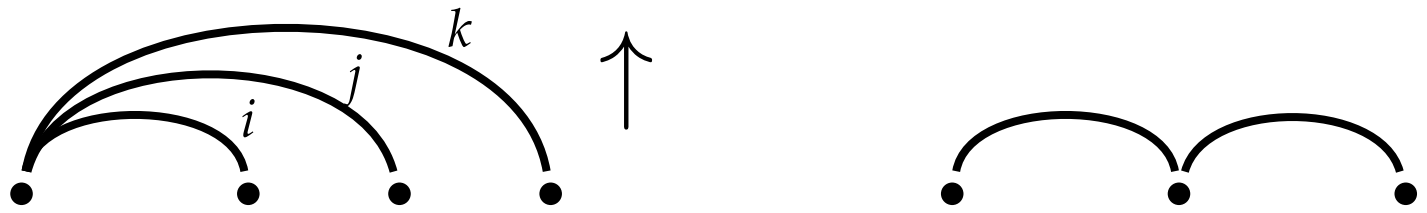
\end{lemma}
\begin{proof}
Suppose there are two arcs $\arcc{a}{b}{j}$ and $\arcc{a}{c}{i}$ with $a<b<c$ and $i< j$. Then there exist maximal increasing paths $a^j \rightarrow b$ and $a^i \rightarrow c$. Since $i\leq j$, $a^i$ lies between $a^j$ and $b$. By Lemma~\ref{crossing_lemma}, the maximal path $a^i \rightarrow c$ reaches at most $b-1$. This contradicts $c>b$. If $i=j$, the existence of the path $a^i\rightarrow c$ directly contradicts the maximality of $a^j \rightarrow b$.
\end{proof}

Finally, we describe the edges (Lemma~\ref{correspondence_arcs_edges}) and maximal restricted paths (Corollary~\ref{correspondence_arcs_mrp}) of~$\alpha$ via the maximal paths arc diagram $\mathcal{A}^\text{path}(\alpha)$.

\begin{lemma}[Edges of $\alpha$]\label{correspondence_arcs_edges}
Label the arcs in the maximal paths arc diagram $\mathcal{A}^\text{path}(\alpha)$ terminating at~$b\in[s]$, by $\arcc{a_1}{b}{i_1}, \arcc{a_2}{b}{i_2},\dots , \arcc{a_{m}}{b}{i_m}$ with $a_1<a_2<\dots <a_{m}<a_{m+1}=b$. Then for~$\ell\in [m]$, the maximal increasing path $a_\ell^{i_\ell} \rightarrow b$ in $\alpha$ is given by $$\mathcal{P}(a_\ell^{i_\ell},a_{\ell+1}) =(a_\ell^{i_\ell},a_{\ell+1}), (a_{\ell+1}^{i_{\ell+1}},a_{\ell+2}), \dots, (a_{m}^{i_{m}},b).$$
In particular, the arcs in $\mathcal{A}^\text{path}(\alpha)$ are in bijective correspondence with the edges in~$\alpha$:
$$a^{i_\ell}_\ell \smallfrown b \longleftrightarrow (a^{i_\ell}_\ell, a_{\ell+1}).$$
\end{lemma}

\begin{figure}[h]
   \begin{center}
    \definecolor{red}{rgb}{0.8, 0.2, 0.2}
\definecolor{col2}{rgb}{0.1, 0.6, 0.3}
\definecolor{col2}{named}{col2}
\definecolor{blue}{rgb}{0, 0.445, 0.695}

\scalebox{0.6}{%
    \begin{tikzpicture}[yscale=1.8, baseline=(current bounding box.center)]

\node[scale=1.8, anchor=center] at (0,-.3) {$a_1$};
\node[scale=1.8, anchor=center] at (3,0-.3) {$a_2$};
\node[scale=1.8, anchor=center] at (6,0-.3) {$a_3$};
\node[scale=1.8, anchor=center] at (9,0-.3) {$a_4$};
\node[scale=1.8, anchor=center] at (11,0-.3) {$\dots$};
\node[scale=1.8, anchor=center] at (12, -.3) {$b$};

        \draw[-, line width=2.5pt, black, shorten <=0pt, shorten >=0pt] (0,0) to[bend left=35] (12,0);
        \draw[-, line width=2.5pt, black, shorten <=0pt, shorten >=0pt] (3,0) to[bend left=35] (12,0);
        \draw[-, line width=2.5pt, black, shorten <=0pt, shorten >=0pt] (6,0) to[bend left=35] (12,0);
        \draw[-, line width=2.5pt, black, shorten <=0pt, shorten >=0pt] (9,0) to[bend left=35] (12,0);
        \draw[-, line width=2.5pt, black, shorten <=0pt, shorten >=0pt] (11,0) to[bend left=35] (12,0);

        \node[color=black, scale=1.5] at (5.5,2.3) {$i_1$};
        \node[color=black, scale=1.5] at (6.5,1.7) {$i_2$};
        \node[color=black, scale=1.5] at (7.5,1.1) {$i_3$};
        \node[color=black, scale=1.5] at (8.9,.4) {$i_4$};


\draw [color=black, line width=2] (0,1-3.5)--(0,1.5-3.5)--(3,1.5-3.5)--(3,1-3.5);
\draw [color=black, line width=2] (3.3,1-3.5)--(3.3,1.5-3.5)--(6,1.5-3.5)--(6,1-3.5);
\draw [color=black, line width=2] (6.3,1-3.5)--(6.3,1.5-3.5)--(9,1.5-3.5)--(9,1-3.5);
\node[color=black, scale=1.5] at (10,0-2.3) {$\dots$};
\draw [color=black, line width=2] (10.8,1-3.5)--(10.8,1.5-3.5)--(12,1.5-3.5)--(12,1-3.5);

\node[scale=1.8, anchor=center] at (0,-3+.1) {$a_1$};
\node[scale=1.8, anchor=center] at (3,0-3+.1) {$a_2$};
\node[scale=1.8, anchor=center] at (6,0-3+.1) {$a_3$};
\node[scale=1.8, anchor=center] at (9,0-3+.1) {$a_4$};
\node[scale=1.8, anchor=center] at (11,0-3+.1) {$\dots$};
\node[scale=1.8, anchor=center] at (12, -3+.1) {$b$};

\node[scale=1.8, anchor=center] at (1.5,-1.8) {$i_1$};
\node[scale=1.8, anchor=center] at (4.7,-1.8) {$i_2$};
\node[scale=1.8, anchor=center] at (7.7,-1.8) {$i_3$};
\node[scale=1.8, anchor=center] at (11.5,-1.8) {$i_{m}$};

    \end{tikzpicture}   
}
    \end{center}
    \caption{Each arc $\arcc{a_1}{b}{i_1}, \dots, \arcc{a_m}{b}{i_m}$ ending at $b$, corresponds to an edge in the path $a^i_1\rightarrow b$.}
    \label{Fig_descr_max_restr_paths}
\end{figure}
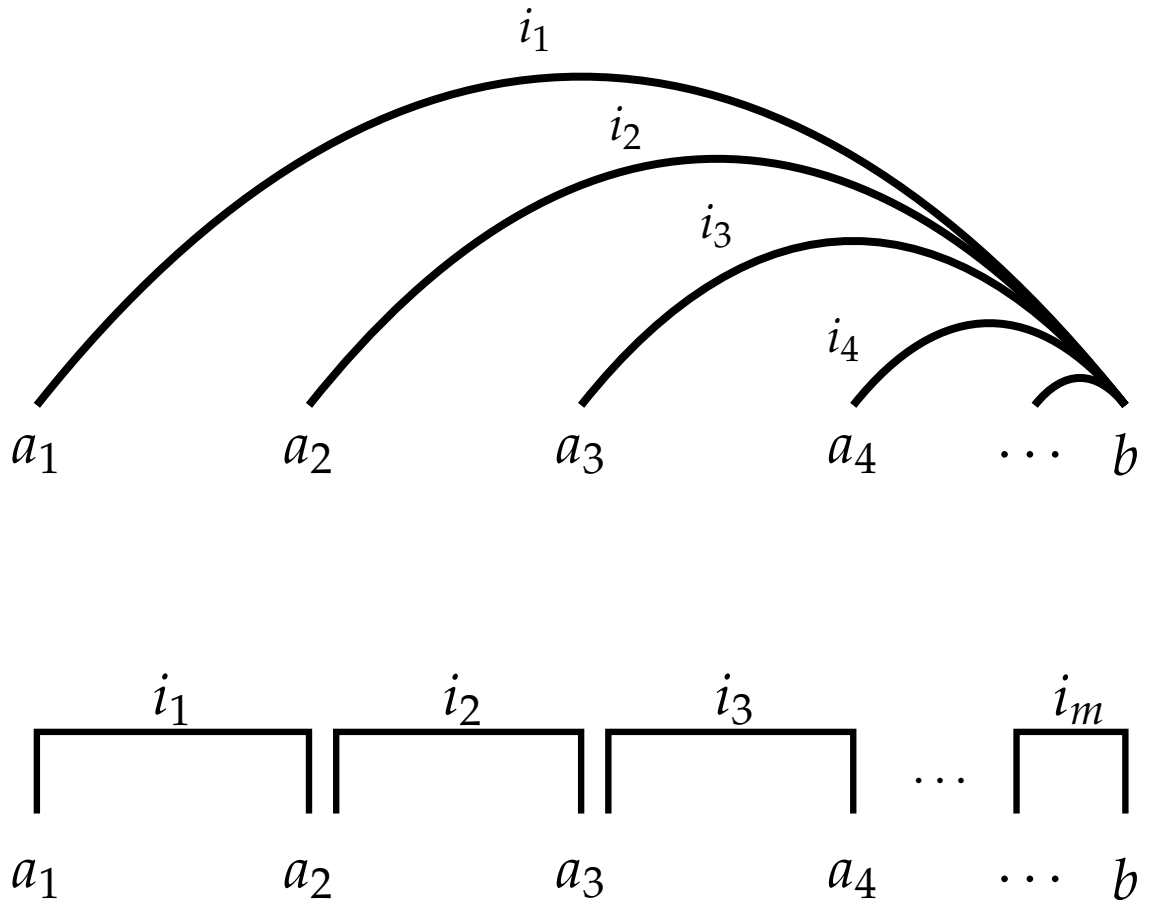

\begin{proof}
Consider the maximal increasing paths in $\alpha$ corresponding to the arcs
$\arcc{a_1}{b}{i_1}, \arcc{a_2}{b}{i_2},\dots,\arcc{a_m}{b}{i_m}$
in $\mathcal{A}^\text{path}(\alpha)$. By Lemma~\ref{nested_property_1}, any two increasing paths ending at the same vertex~$b$ are nested, in the sense that one is a suffix of the other. Hence, for each $\ell\in\{1,\dots,m-1\}$, the maximal increasing path from $a_\ell^{i_\ell}$ to~$b$ contains the maximal increasing path from $a_{\ell+1}^{i_{\ell+1}}$ to~$b$ as a suffix. In particular, there is an increasing path from $a_\ell^{i_\ell}$ to $a_{\ell+1}$.

We claim that this path consists of a single edge $(a_\ell^{i_\ell},a_{\ell+1})$. Indeed, if the path contained an intermediate vertex $a'$ with $a_\ell<a'<a_{\ell+1}$, then there would be a maximal increasing path from $a'$ to~$b$, giving rise to an arc $\arcc{a'}{b}{}$ in $\mathcal{A}^\text{path}(\alpha)$, a contradiction. Therefore, the maximal increasing path corresponding to the arc $\arcc{a_\ell}{b}{i_\ell}$ begins with the edge $(a_\ell^{i_\ell},a_{\ell+1})$, followed by the maximal increasing path from $a_{\ell+1}^{i_{\ell+1}}$ to~$b$. Iterating this argument yields the desired result. This is illustrated in~\Cref{Fig_descr_max_restr_paths}.

\end{proof}

\begin{corollary}\label{A_paths_char_ks_ncp}
Two $ks$-noncrossing partitions $\alpha$ and $\alpha'$ are equal if and only if their maximal increasing paths arc diagrams coincide: 
\[
\alpha=\alpha' \quad
\Leftrightarrow \quad
\mathcal{A}^\text{path}(\alpha) = \mathcal{A}^\text{path}(\alpha').
\]
\end{corollary}
\begin{proof}
    If the $ks$-noncrossing partitions are equal, then their maximal increasing path arc diagrams coincide by Definition~\ref{def:alternative_char_tau}. Conversely, the edges of a $ks$-noncrossing partition are determined from its maximal increasing path arc diagram by Lemma~\ref{correspondence_arcs_edges}. Therefore, if two maximal increasing path arc diagrams coincide then the corresponding partitions are equal.
\end{proof}

\begin{corollary}[Maximal restricted paths of $\alpha$]\label{correspondence_arcs_mrp}
Label the arcs in the maximal paths arc diagram $\mathcal{A}^\text{path}(\alpha)$ terminating at~$b\in[s]$, by $\arcc{a_1}{b}{i_1}, \arcc{a_2}{b}{i_2},\dots , \arcc{a_{m}}{b}{i_m}$ with $a_1<a_2<\dots <a_{m}<a_{m+1}=b$. Then the maximal restricted path $\widetilde{\mathcal{P}}(a_\ell^{i_\ell},a_{\ell+1})$ in $\alpha$ terminates at $b_0$, where $b_0$ is the smallest $a_{\ell'}$ with $\ell'>\ell$ such that there is an arc $\arcc{a_{\ell'}}{b}{i_{\ell'}}$ with $i_{\ell'}\le i_\ell$. If no such element exists, then $b_0=b$.
\begin{figure}[h]
   \begin{center}
   \definecolor{red}{rgb}{0.8, 0.2, 0.2}
\definecolor{col2}{rgb}{0.1, 0.6, 0.3}
\definecolor{col2}{named}{col2}
\definecolor{blue}{rgb}{0, 0.445, 0.695}

\scalebox{0.6}{%
    \begin{tikzpicture}[yscale=2, baseline=(current bounding box.center)]

\node[scale=1.8, anchor=base] at (0,-.3) {$a_1$};
\node[scale=1.8, anchor=base] at (3,-.3) {$a_2$};

\node[scale=1.8, anchor=base] at (6.7,0-.3) {$a_{\ell'}=b_0$};
\node[scale=1.8, anchor=base] at (12, -.3) {$b$};

        \draw[-, line width=2.5pt, black, shorten <=0pt, shorten >=0pt] (0,0) to[bend left=35] (12,0);
        \draw[-, line width=2.5pt, black, shorten <=0pt, shorten >=0pt] (3,0) to[bend left=35] (12,0);
        \draw[-, line width=2.5pt, orange, shorten <=0pt, shorten >=0pt] (6,0) to[bend left=35] (12,0);
        \draw[-, line width=2.5pt, black, shorten <=0pt, shorten >=0pt] (9,0) to[bend left=35] (12,0);
        \draw[-, line width=2.5pt, orange, shorten <=0pt, shorten >=0pt] (11,0) to[bend left=35] (12,0);

        \node[color=black, scale=1.5] at (5.5,2.3) {$i_1$};

        \node[color=orange, scale=1.5] at (7.5,1.1) {$\leq i_1$};
        \node[color=orange, scale=1.5] at (10.4,.2) {$\leq i_1$};

        \node[circle, fill=orange, inner sep=2pt] at (6,0) {};

    \end{tikzpicture}%
}
    \end{center}
    \caption{The maximal restricted path $\widetilde{\mathcal{P}}(a_1^{i_1},a_2)$ in $\alpha$ terminates at $b_0$, which is the leftmost endpoint among all arcs in $\mathcal{A}^\text{path}(\alpha)$ terminating at $b$ with label at most $i_1$ (highlighted in orange).}
    \label{Fig_descr_max_restr_paths_orange1}
\end{figure}
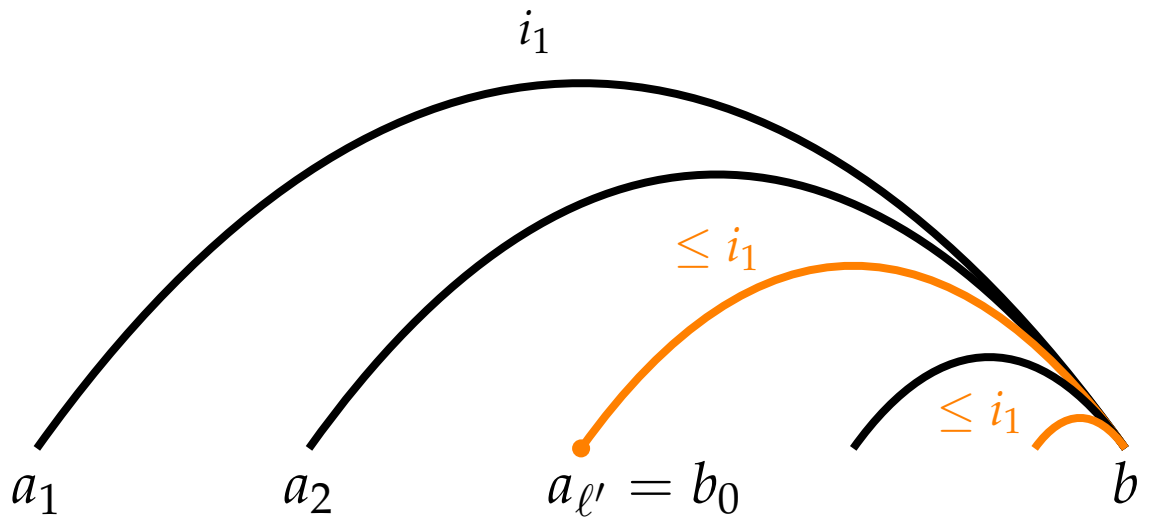
\end{corollary}
\begin{proof}
    By Lemma~\ref{correspondence_arcs_edges}, the maximal increasing path $a_\ell^{i_\ell} \rightarrow b$ in $\alpha$ is given by $\mathcal{P}(a_\ell^{i_\ell},a_{\ell +1}) =(a_\ell^{i_\ell},a_{\ell +1}), (a_{\ell +1}^{i_{\ell +1}},a_{\ell +2}), \dots, (a_{m}^{i_{m}},b).$ The claim then follows directly from Defintion~\ref{def_path} of the maximal restricted path $\widetilde{\mathcal{P}}(a_\ell^{i_\ell},a_{\ell +1})$.
\end{proof}

\begin{lemma}\label{char_arcs_mrp}
Two $ks$-noncrossing partitions $\alpha$ and $\alpha'$ have the same set of maximal restricted paths if and only if their maximal paths arc diagrams coincide, i.e., $\mathcal{A}^\text{path}(\alpha) = \mathcal{A}^\text{path}(\alpha')$.
\end{lemma}

\begin{proof}
By Corollary~\ref{correspondence_arcs_mrp}, the maximal path arc diagram uniquely determines the set of maximal restricted paths in $\alpha$. This proves the backward implication.

Conversely, consider a maximal increasing path
\[
\mathcal{P}(a_1^{i_1},a_2)
= (a_1^{i_1},a_2), (a_2^{i_2},a_3), \dots, (a_m^{i_m},b).
\]
Suppose that this path extends beyond the maximal restricted path
$\widetilde{\mathcal{P}}(a_1^{i_1},a_2)$. Then the path contains an edge
$(a_\ell^{i_\ell},a_{\ell+1})$ with $i_\ell\leq i_1$. Taking $\ell$ to be the smallest index with this property then the maximal restricted path $\widetilde{\mathcal{P}}(a_1^{i_1},a_2)$ terminates at~$a_\ell$.

Moreover, by maximality, the maximal increasing path
$\mathcal{P}(a_\ell^{i_\ell},a_{\ell+1})$ is a subpath of
$\mathcal{P}(a_1^{i_1},a_2)$ and has the same endpoint~$b$. Consequently,
$\mathcal{P}(a_1^{i_1},a_2)$ is the concatenation of
$\widetilde{\mathcal{P}}(a_1^{i_1},a_2)$ and
$\mathcal{P}(a_\ell^{i_\ell},a_{\ell+1})$.

Iterating this argument for $\mathcal{P}(a_\ell^{i_\ell},a_{\ell+1})$, we conclude that every maximal increasing path in $\alpha$ can be expressed as a concatenation of maximal restricted paths. Thus, the set of maximal restricted paths uniquely determines all maximal increasing paths and, hence, the maximal path arc diagram. This proves the forward implication.
\end{proof}

Note that the arcs in $\mathcal{A}^\text{path}(\alpha)$ capture only the
initial and final vertices of the maximal increasing paths in $\alpha$,
without recording their local structure. On the other hand, the proof of
Lemma~\ref{char_arcs_mrp} relies on the fact that maximal increasing paths
can be obtained by concatenating maximal restricted paths. However, to
recover the arcs in $\mathcal{A}^\text{path}(\alpha)$, it is not necessary
to know the local structure of the maximal restricted paths; their initial
and final vertices suffice. This observation motivates the following
definition. 

\begin{definition}\label{def_maxRestrictedPath_ArcDiagram}
Let $\alpha$ be a $k s$-noncrossing partition. The \defn{maximal restricted paths arc diagram} $\widetilde{\mathcal{A}}^\text{path}(\alpha)$ is the labeled graph with vertex set $[s]$ containing an edge (called an \defn{arc}) labeled $i$ between two vertices $a,b \in [s]$ if there exists a maximal \emph{restricted} increasing path~$a^i \rightarrow b$ in $\alpha$. 
\end{definition}

\begin{example}\label{ex:max_restricted_paths_arc_diagram}
The maximal restricted paths arc diagram $\widetilde{\mathcal{A}}^\text{path}(\alpha)$ for the $ks$--non\-crossing partition $\alpha$ from Example~\ref{ex_tau} is illustrated in \Cref{Fig_max_restricted_paths_arc_diagram}. 
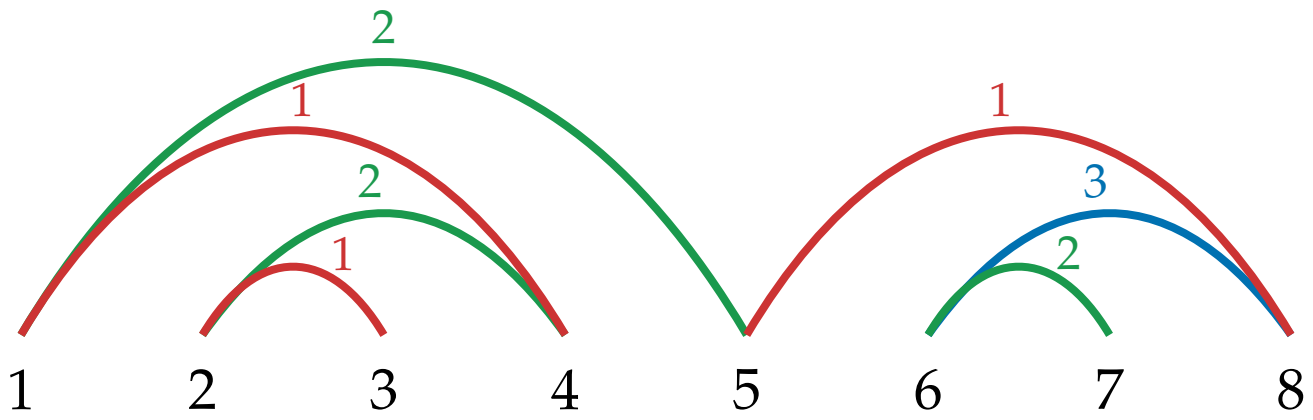
\begin{figure}
    \begin{center}
    \definecolor{red}{rgb}{0.8, 0.2, 0.2}
\definecolor{col2}{rgb}{0.1, 0.6, 0.3}
\definecolor{col2}{named}{col2}
\definecolor{blue}{rgb}{0, 0.445, 0.695}

\scalebox{0.6}{%
    \begin{tikzpicture}[yscale=2, baseline=(current bounding box.center)]
        \foreach \x [count=\i] in {0, 2, 4, 6, 8, 10, 12, 14} {
            \node[scale=1.8, anchor=center] at (\x,0-.3) {\i};
        }

        \draw[-, line width=2.5pt, blue, shorten <=0pt, shorten >=0pt] (10,0) to[bend left=35] (14,0);

        \draw[-, line width=2.5pt, col2, shorten <=0pt, shorten >=0pt] (2,0) to[bend left=35] (6,0);        
        \draw[-, line width=2.5pt, col2, shorten <=0pt, shorten >=0pt] (10,0) to[bend left=40] (12,0);
        \draw[-, line width=2.5pt, col2, shorten <=0pt, shorten >=0pt] (0,0) to[bend left=40] (8,0);

        \draw[-, line width=2.5pt, red, shorten <=0pt, shorten >=0pt] (2,0) to[bend left=40] (4,0);
        \draw[-, line width=2.5pt, red, shorten <=0pt, shorten >=0pt] (0,0) to[bend left=40] (6,0);
        \draw[-, line width=2.5pt, red, shorten <=0pt, shorten >=0pt] (8,0) to[bend left=40] (14,0);

        \node[color=red, scale=1.5] at (3.55,.45) {$1$};
        \node[color=red, scale=1.5] at (10.8,1.3) {$1$};
        \node[color=red, scale=1.5] at (3.1,1.3) {$1$};
        
        \node[color=col2, scale=1.5] at (3.85,.85) {$2$};
        \node[color=col2, scale=1.5] at (11.55,.45) {$2$};
        \node[color=col2, scale=1.5] at (4,1.7) {$2$};
        
        \node[color=blue, scale=1.5] at (11.85,.85) {$3$};

    \end{tikzpicture}%
}
    \end{center}
    \caption{Maximal restricted paths arc diagram $\widetilde{\mathcal{A}}^\text{path}(\alpha)$ for $\alpha$ in \Cref{Fig_tau}.}
    \label{Fig_max_restricted_paths_arc_diagram}
\end{figure}
\end{example}

\begin{corollary}\label{cor_alpha_restrictedArcDiagram}
Two $ks$-noncrossing partitions $\alpha$ and $\alpha'$ are equal if and
only if their maximal restricted paths arc diagrams coincide: 
\[
\alpha=\alpha' \quad
\Leftrightarrow \quad
\widetilde{\mathcal{A}}^\text{path}(\alpha)=\widetilde{\mathcal{A}}^\text{path}(\alpha').
\]
\end{corollary}
\begin{proof}
If the $ks$-noncrossing partitions are equal, then their maximal restricted path arc diagrams coincide by Definition~\ref{def_maxRestrictedPath_ArcDiagram}.

Conversely, as in the proof of Lemma~\ref{char_arcs_mrp}, we can
reconstruct $\mathcal{A}^\text{path}(\alpha)$ from
$\widetilde{\mathcal{A}}^\text{path}(\alpha)$ by using the fact that
maximal increasing paths can be obtained by concatenating maximal
restricted paths. Since the arcs record only the initial and final
vertices of these paths, their local structure is irrelevant for this
reconstruction. Hence, if
$\widetilde{\mathcal{A}}^\text{path}(\alpha)
=\widetilde{\mathcal{A}}^\text{path}(\alpha')$, then
$\mathcal{A}^\text{path}(\alpha)
=\mathcal{A}^\text{path}(\alpha')$.
It follows from Corollary~\ref{A_paths_char_ks_ncp} that
$\alpha=\alpha'$, as desired.
\end{proof}

The diagram $\widetilde{\mathcal{A}}^\text{path}(\alpha)$ plays a key role in the Proof of \Cref{first_maintheorem} in~\Cref{sec_proof_firstmaintheorem}.

\subsubsection{The map $\tau$ in terms of the maximal paths arc diagram}

\begin{proposition}\label{arc_diagram_restriction}
For each $\ell \in [k]$, $\tau_\ell(\alpha)$ is the partition of $[s]$ in which elements $a, b \in [s]$ belong to the same block if and only if they lie in the same connected component of~$\mathcal{A}^\text{path}_{\le \ell}(\alpha)$, the restriction of~$\mathcal{A}^\text{path}(\alpha)$ to arcs with labels at most $\ell$.
\end{proposition}
\begin{proof}
    For $\ell = 1$, this holds by Definition~\ref{definition_tau}. More generally, $\mathcal{A}^\text{path}_{\le \ell}(\alpha)$ groups vertices connected by maximal increasing paths with labels at most $\ell$. Since each of these paths corresponds to a merging step in the definition of $\tau$, the blocks of~$\tau_\ell(\alpha)$ are precisely the connected components of $\mathcal{A}^\text{path}_{\le \ell}(\alpha)$.
\end{proof}

\begin{corollary}\label{lem_tau_welldefined}
The map $\tau$ is well-defined. That is, for every~$ks$-noncrossing partition~$\alpha$, each component $\tau_i(\alpha)$ is an~$s$-noncrossing partition, and the~$k$-tuple $(\tau_1(\alpha), \dots, \tau_k(\alpha))$ satisfies the refinement order
\[ \tau_1(\alpha) \leq \tau_2(\alpha) \leq \dots \leq \tau_k(\alpha). \]
\label{nested_tau_lemma}
\end{corollary}
\begin{proof}
Let $\alpha$ be a $ks$-noncrossing partition and fix $\ell \in [k]$. By Proposition~\ref{arc_diagram_restriction}, the partition $\tau_\ell(\alpha)$ is exactly the partition of $[s]$, whose blocks are the connected components of $\mathcal{A}_{\leq \ell}(\alpha)$, which is noncrossing by~Lemma~\ref{A_path_nc}.

In order to show that $\tau_\ell(\alpha)$ is a $s$-noncrossing partition, by Definition~\ref{def_s_ncp} it is left to show that for every block every non-minimal element is a first column index. Therefore, suppose toward a contradiction that there exists a nonfirst column index $c \in [s]$ that is not minimal within its block in $\tau_\ell(\alpha)$, i.e., $c \neq \min B_{\tau_\ell}(c)$.
According to the rule of $\tau$ given in Definition~\ref{definition_tau}, $c$ is also not equal to the minimum of its block in $\tau_k$, i.e., $c \neq \min B_{\tau_k}(c)$. Now, let $a \in B_{\tau_k}(c)$ be such that $a < c$. By Proposition~\ref{arc_diagram_restriction}, $a$ and $c$ belong to the same connected component of the maximal paths arc diagram $\mathcal{A}(\alpha)$. In other words, there is a path from $c$ to $a$ following the arcs of $\mathcal{A}(\alpha)$.

However, no arcs can enter at $c$; otherwise, $\alpha$ would have an edge entering at $c$, which contradicts the fact that $\alpha$ is a $ks$-noncrossing partition, since $c$ is a nonfirst column index. Therefore, since the arcs are noncrossing, the path from $c$ to $a$ must start with the highest-labeled arc originating at $c$, say $c \smallfrown d$.
Next, there cannot be an arc starting at $d$ that extends further to the right. Otherwise, this contradicts Lemma~\ref{A_path_no_consecutive_arcs}. Thus, the next arc in the path connecting $c$ to $a$ after $c \smallfrown d$ must start at $d$ and go to the left of $c$, say to $b < c$, see \Cref{Fig_proof_tau_min}.
\begin{figure}
    \begin{center}
    \begin{tikzpicture}[scale=0.5]

    \node[anchor=south west,scale=1.2] (nb) at (0,0) {\color{black}{$b$}};
    \node[anchor=south west,scale=1.2] (nc) at (3,0) {\color{black}{$c$}};
    \node[anchor=south west,scale=1.2] (nd) at (6,0) {\color{black}{$d$}};

    \draw[-, line width=1.5pt, black, shorten <=1pt, shorten >=0pt] (nc) to[bend left=70] (nd);
    \draw[-, line width=1.5pt, black, shorten <=0pt, shorten >=0pt] (nb) to[bend left=70] (nd);

\end{tikzpicture}
    \end{center}
    \caption{The first two steps of the path from $c$ to $a$ in $\mathcal{A}(\alpha)$ in the proof of Corollary~\ref{lem_tau_welldefined}: a rightward arc $c \smallfrown d$ followed by a leftward arc $b \smallfrown d$ for $b < c$.}
    \label{Fig_proof_tau_min}
\end{figure}
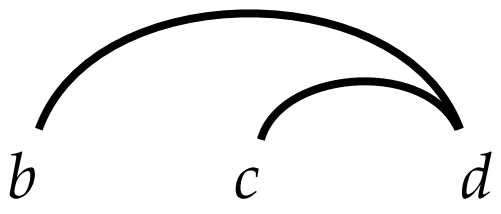

Consequently, we have two arcs, $c \smallfrown d$ and $b \smallfrown d$, ending at $d$. This implies that there are two maximal paths in $\alpha$ ending at $d^k$. By Lemma~\ref{nested_property_1}, the maximal path corresponding to $c \smallfrown d$ must be a suffix of the maximal path corresponding to $b \smallfrown d$.
Thus, there must be an edge in $\alpha$ entering at $c^k$, which implies that~$c^k \neq \min B_\alpha(c)$. Since $c$ is a nonfirst column index in $[s]$,~$c^k$ is also a nonfirst column index in $[ks]$. This contradicts $\alpha$ being a $ks$-noncrossing partition.
This finishes the proof that every non-minimal element of $\tau_{\ell}(\alpha)$ is a first column index. 

Finally, since each $\tau_\ell$ is obtained by merging blocks from $\tau_{\ell-1}$, we deduce that the~$k$-tuple $(\tau_1(\alpha), \dots, \tau_k(\alpha))$ satisfies the refinement order
\[ \tau_1(\alpha) \leq \tau_2(\alpha) \leq \dots \leq \tau_k(\alpha). \]
\end{proof}

\subsection{From \texorpdfstring{$k$}-multichains to \texorpdfstring{$ks$}-noncrossing partitions}

We now define the inverse map $\theta$, which sends a $k$-multichain
 $\mathbf{x}=(x_1, \dots , x_k)$ of $s$-noncrossing partitions to a $ks$-noncrossing partition:
\[
\theta \colon \{k\text{-multichains in } \NCs{s}\}
\longrightarrow \{ks\text{-noncrossing partitions}\}.
\]
We denote by $x_0$ the partition of $[s]$ into singleton blocks.

\begin{definition}\label{definition_pairs}
Let $\mathbf{x}=(x_1, \dots , x_k)$ be a $k$-multichain of $s$-noncrossing partitions. Let $B$ be a block of $x_i$ formed by the union of $r$ blocks of $x_{i-1}$, denoted by $B = B^1 \cup \dots \cup B^r$. For each $1 \leq \ell \leq r$ such that the set $\{e \in B : e > \max B^\ell\}$ is nonempty, we consider the pair
\[
(\min B^\ell,
\min \{e \in B : e > \max B^\ell\})^i.
\]
Note that this set is empty if and only if $B^\ell$ is the unique
sub-block containing $\max B$. Hence, the block $B$ determines exactly
$r-1$ such pairs. For each $1 \leq i \leq k$, we define
$A_i(\mathbf{x})$ as the union of these sets of pairs over all blocks
$B$ of $x_i$.
\end{definition}

\begin{remark}\label{remark_pairs_same_block}
Note that if $(a,c)^i \in A_i$, then $a$ is in the block of $c$ in~$x_{i}$.
\end{remark}

\begin{lemma}\label{lemma_pairs_u_char}
    A $k$-multichain  $\mathbf{x}=(x_1, \dots , x_k)$ of $s$-noncrossing partitions is uniquely determined by the collection of sets of pairs $A_i=A_i(\mathbf{x})$, $1\leq i\leq k$.
\end{lemma}
\begin{proof}
The partition $x_0$ is the unique partition consisting of singleton blocks. Each pair in $A_i(\mathbf{x})$ identifies two blocks of $x_{i-1}$ that merge to form a block of $x_i$. By induction on $i$, the entire multichain is uniquely reconstructed from these sets.
\end{proof}

\begin{definition}
 For each pair $(a,c)^i \in A_i(\mathbf{x})$, we define its cut as the edge 
$$\texttt{cut}(a,c)^i := (a^i,c_0),$$ 
where $c_0$ is the minimal element such that there exists a sequence of edges
$$(c_0^{j_1}, c_1), \allowbreak (c_1^{j_2}, c_2), \allowbreak \dots, \allowbreak (c_m^{j_m}, c)$$ with $j_1, \dots, j_m > i$. If no such edges exist, we set $\texttt{cut}(a,c)^i:=(a^i,c)$.
\end{definition}

\begin{definition}\label{definition_theta}
    The partition $\theta(\mathbf{x})$ is defined as the $ks$-noncrossing partition whose edge set consists of the edges~$(a^i, c_0)$ for all cutted pairs $(a^i, c_0)=\texttt{cut}(a, c)^i$ derived from $(a,c)^i \in A_i(\mathbf{x})$ for $1 \leq i \leq k$.
\end{definition}

\begin{example}
    Let $\mathbf{x}$ be the $3$-multichain of $s$-noncrossing partitions in~\Cref{Fig_theta}. we get $A_1=\{(1,4)^1, (2,3)^1, \allowbreak (5,8)^1\}$, $A_2=\{(1,5)^2, (2,4)^2, (6,7)^2\}$, $A_3=\{(6,8)^3\}$. By applying the $\texttt{cut}$, we obtain $\texttt{cut}(1,4)^1=(1^1,2)$ and $\texttt{cut}(5,8)^1=(5^1,6)$. The other pairs do not change. Therefore, $\theta(\mathbf{x})$ is the $ks$-noncrossing partition corresponding to the edge-decomposition $\{(1^1,2), (2^1,3), (5^1,6), (1^2, 5), (2^2, 4), (6^2,7), \allowbreak (6^3,8)\}$, illustrated in~\Cref{Fig_theta}.
     \begin{figure}[h]
    \centering
    \includegraphics[width=1\textwidth]{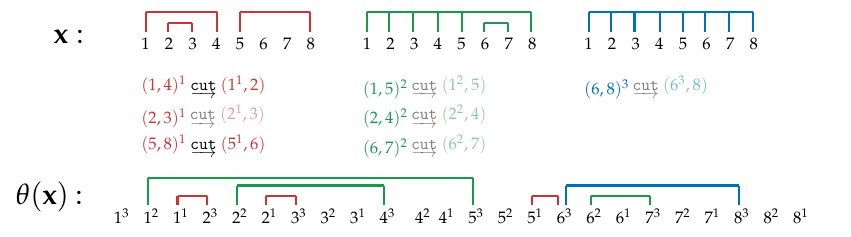} 
    \caption{A $k$-multichain $\mathbf{x}$ of $s$-noncrossing partitions and the $ks$-noncrossing partition $\theta(\mathbf{x})$ for $s=(1,1,1,1,1,1,1,1)$ and~$k=3$.}
    \label{Fig_theta}
    \end{figure}
\end{example}

\subsection{The merging arc diagram}
In this subsection, we provide an alternative description of $\theta$ in terms of another labeled arc diagram.

\subsubsection{Definition and properties of the merging arc diagram}

\begin{definition}\label{def_merging_arc_diagram}
    Let  $\mathbf{x}=(x_1, \dots , x_k)$ be a $k$-multichain of $s$-noncrossing partitions. The \defn{merging arc diagram} $\mathcal{A}^\text{merge}(\mathbf{x})$, is the labeled graph with vertex set $[s]$ containing an edge with label $i$ between $ a,b\in[s]$, if there exists a pair $(a,b)^i\in A_i$. Arcs sharing the same left vertex are drawn from bottom to top in increasing order of their distance $\dist{a}{b} = b - a$. As before, we write $\arcc{a}{b}{i}$ to denote an arc from~$a$ to~$b$ with label $i$, or simply $a \smallfrown b$ when omitting the label. Two arcs~$\arcc{a}{c}{}$ and $\arcc{b}{d}{}$ are crossing if $a < b < c < d$.
\end{definition}

\begin{example}
    The merging arc diagram $\mathcal{A}^\text{merge}(\mathbf{x})$ for the $k$-multichain $\mathbf{x}$ in \Cref{Fig_theta} is illustrated in \Cref{Fig_merging_arc_diagram}.
    \begin{figure}
    \begin{center}
    \definecolor{red}{rgb}{0.8, 0.2, 0.2}
\definecolor{col2}{rgb}{0.1, 0.6, 0.3}
\definecolor{col2}{named}{col2}
\definecolor{blue}{rgb}{0, 0.445, 0.695}

\scalebox{0.6}{%
    \begin{tikzpicture}[yscale=2, baseline=(current bounding box.center)]
        \foreach \x [count=\i] in {0, 2, 4, 6, 8, 10, 12, 14} {
            \node[scale=1.8, anchor=center] at (\x,0-.3) {\i};
        }

        \draw[-, line width=2.5pt, blue, shorten <=0pt, shorten >=0pt] (10,0) to[bend left=35] (14,0);

        \draw[-, line width=2.5pt, col2, shorten <=0pt, shorten >=0pt] (2,0) to[bend left=35] (6,0);        
        \draw[-, line width=2.5pt, col2, shorten <=0pt, shorten >=0pt] (10,0) to[bend left=40] (12,0);
        \draw[-, line width=2.5pt, col2, shorten <=0pt, shorten >=0pt] (0,0) to[bend left=40] (8,0);

        \draw[-, line width=2.5pt, red, shorten <=0pt, shorten >=0pt] (2,0) to[bend left=40] (4,0);
        \draw[-, line width=2.5pt, red, shorten <=0pt, shorten >=0pt] (0,0) to[bend left=40] (6,0);
        \draw[-, line width=2.5pt, red, shorten <=0pt, shorten >=0pt] (8,0) to[bend left=40] (14,0);

        \node[color=red, scale=1.5] at (3.55,.45) {$1$};
        \node[color=red, scale=1.5] at (10.8,1.3) {$1$};
        \node[color=red, scale=1.5] at (3.1,1.3) {$1$};
        
        \node[color=col2, scale=1.5] at (3.85,.85) {$2$};
        \node[color=col2, scale=1.5] at (11.55,.45) {$2$};
        \node[color=col2, scale=1.5] at (4,1.7) {$2$};
        
        \node[color=blue, scale=1.5] at (11.85,.85) {$3$};

    \end{tikzpicture}%
}
    \end{center}
    \caption{Merging arc diagram $\mathcal{A}^\text{merge}(\mathbf{x})$ for $\mathbf{x}$ in \Cref{Fig_theta}.}
    \label{Fig_merging_arc_diagram}
\end{figure}
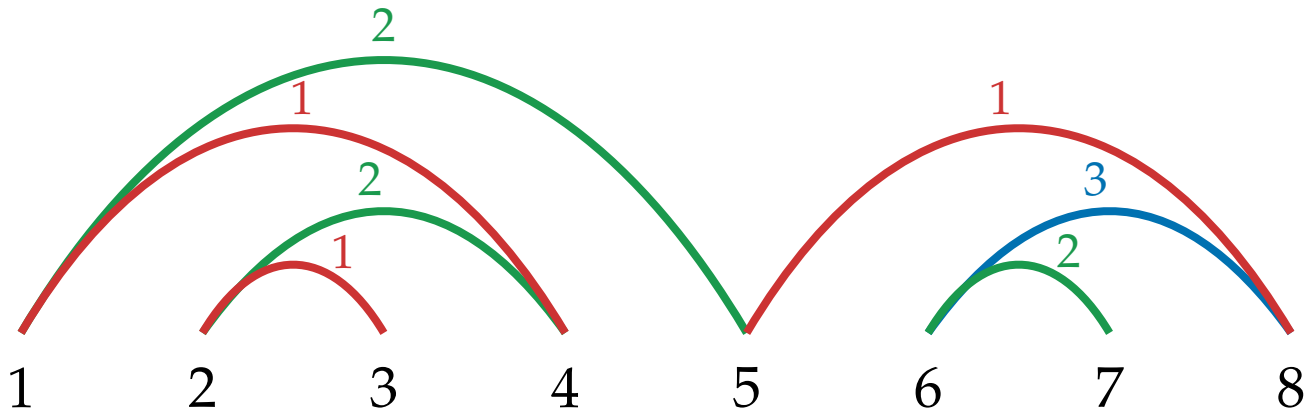
\end{example}

\begin{corollary}\label{restricted_paths_corollary}
Two $k$-multichains of $s$-noncrossing partitions $\mathbf{x}$ and $\mathbf{x}'$ are equal if and only if their merging arc diagrams coincide:
\[
\mathbf{x} = \mathbf{x}' \quad 
\Leftrightarrow \quad
\mathcal{A}^\text{merge}(\mathbf{x}) = \mathcal{A}^\text{merge}(\mathbf{x}').
\]
\end{corollary}
\begin{proof}
    By Lemma~\ref{lemma_pairs_u_char}, each multichain is uniquely defined by its set of pairs. Since these pairs are exactly the arcs in the merging arc diagram, the result follows directly.
\end{proof}

We can recover the $k$-multichain from the merging arc diagram as follows.

\begin{proposition}\label{A_merge_restriction}
    For each $\ell \in [k]$, $x_\ell$ is the partition of $[s]$ in which elements $a, b \in [s]$ belong to the same block if and only if they lie in the same connected component of~$\mathcal{A}^\text{merge}_{\le \ell}(\mathbf{x})$, the restriction of~$\mathcal{A}^\text{merge}(\mathbf{x})$ to arcs with labels at most $\ell$.
\end{proposition}
\begin{proof}
    The base case $\ell=0$ holds because the partition $x_0$ consists of singleton blocks and~$\mathcal{A}^\text{merge}_{\le 0}(\mathbf{x})$ has no arcs.
    More generally, $\mathcal{A}^{\mathrm{merge}}_{\le \ell}(\mathbf{x})$ groups vertices via arcs with labels at most $\ell$. Since each such arc corresponds to a merging step in the $k$-multichain $\mathbf{x}$, the blocks of $x_\ell$ are precisely the connected components of~$\mathcal{A}^{\mathrm{merge}}_{\le \ell}(\mathbf{x})$.
\end{proof}

\begin{lemma}
    For any $k$-multichain of $s$-noncrossing partitions  $\mathbf{x}=(x_1, \dots , x_k)$, there is at most one arc in $\mathcal{A}^\text{merge}(\mathbf{x})$ between two vertices $a,c \in [s]$.
\end{lemma}
\begin{proof}
    Let $\arcc{a}{c}{i}$ and $\arcc{a}{c}{j}$, with $i < j$, be two distinct arcs between the same vertices~$a,c \in [s]$. 
    By Definition~\ref{def_merging_arc_diagram}, there exist pairs $(a,c)^i \in A_i$ and $(a,c)^j \in A_j$. Since $(a,c)^i \in A_i$, Remark~\ref{remark_pairs_same_block} implies that $a$ is in the block of $c$ in $x_i$, $a \in B_i(c)$. On the other hand, since $(a,c)^j \in A_j$, Definition~\ref{definition_pairs} dictates that $c > \max B_i(a)$. Because $c \in B_i(a)$, this forces the inequality $c > c$, which is a contradiction.
\end{proof}

\begin{lemma}\label{lemma_arc_merge_noncrossing}
    The arcs of $\mathcal{A}^\text{merge}(\mathbf{x})$ are noncrossing.
\end{lemma}

\begin{proof}
We prove that, for every \(j\), the restriction \(\mathcal{A}^{\text{merge}}_{\leq j}(\mathbf{x})\) of the merging arc diagram contains no crossings. The proof proceeds by strong induction on \(j\). 
By~Proposition~\ref{A_merge_restriction}, the connected components of
$\mathcal{A}^\text{merge}_{\leq 1}(\mathbf{x})$ correspond precisely to
the $s$-noncrossing partition $x_1$. Hence, the claim holds for $j=1$.
Now let~$j>1$, and assume inductively that
$\mathcal{A}^\text{merge}_{\leq j-1}(\mathbf{x})$ contains no crossing
arcs. Suppose, for a contradiction, that
$\mathcal{A}^\text{merge}_{\leq j}(\mathbf{x})$ contains two crossing
arcs $\arcc{a}{c}{ }$ and $\arcc{b}{d}{ }$, where~$a<b<c<d$. At least
one of these arcs must have label $j$; otherwise, both arcs would
belong to $\mathcal{A}^\text{merge}_{\leq j-1}(\mathbf{x)}$, contradicting
the inductive hypothesis. According to the labels of two crossing arcs, three cases arise, as illustrated in~\Cref{Fig_merge_arc_ncp_three_cases}:
\begin{enumerate}[label=\arabic*.]
    \item The arcs $\arcc{a}{c}{i}$ and $\arcc{b}{d}{j}$ cross, where $i<j$.\label{A_merge_crossing_case1}
    \item The arcs $\arcc{a}{c}{j}$ and $\arcc{b}{d}{i}$ cross, where $i<j$.\label{A_merge_crossing_case2}
    \item The arcs $\arcc{a}{c}{j}$ and $\arcc{b}{d}{j}$ cross.\label{A_merge_crossing_case3}
\end{enumerate}
\begin{figure}
    \begin{center}
    \begin{subfigure}[t]{0.3\textwidth}
    \centering
    \begin{tikzpicture}[yscale=0.7, xscale=0.5]
    \node (na) at (0,0) {};
    \node (nb) at (2,0) {};
    \node (nc) at (4,0) {};
    \node (nd) at (6,0) {};

    \node[scale=1, anchor=base] at (2,1.5) {\color{gray}{$i<j$}};
    \node[scale=1, anchor=base] at (4,1.5) {\color{black}{$j$}};
    \draw[-, line width=1.5pt, gray, shorten <=0pt, shorten >=0pt] (na) to[bend left=80] (nc);
    \draw[-, line width=1.5pt, black, shorten <=0pt, shorten >=0pt] (nb) to[bend left=75] (nd);
    
    \node[color=gray, scale=1.5, anchor=base] at (0,-0.5) {$a$};
    \node[color=black, scale=1.5, anchor=base] at (2,-0.5) {$b$};
    \node[color=gray, scale=1.5, anchor=base] at (4,-0.5) {$c$};
    \node[color=black, scale=1.5, anchor=base] at (6,-0.5) {$d$};
    \end{tikzpicture}
    \vfill
    \caption{Case~\ref{A_merge_crossing_case1}}

\end{subfigure}\hfill
\begin{subfigure}[t]{0.3\textwidth}
    \centering
        \begin{tikzpicture}[yscale=0.7, xscale=0.5]
    \node (na) at (0,0) {};
    \node (nb) at (2,0) {};
    \node (nc) at (4,0) {};
    \node (nd) at (6,0) {};

    \node[scale=1, anchor=base] at (2,1.5) {\color{black}{$j$}};
    \node[scale=1, anchor=base] at (4,1.5) {\color{gray}{$i<j$}};
    \draw[-, line width=1.5pt, black, shorten <=0pt, shorten >=0pt] (na) to[bend left=80] (nc);
    \draw[-, line width=1.5pt, gray, shorten <=0pt, shorten >=0pt] (nb) to[bend left=75] (nd);
    
    \node[color=black, scale=1.5, anchor=base] at (0,-0.5) {$a$};
    \node[color=gray, scale=1.5, anchor=base] at (2,-0.5) {$b$};
    \node[color=black, scale=1.5, anchor=base] at (4,-0.5) {$c$};
    \node[color=gray, scale=1.5, anchor=base] at (6,-0.5) {$d$};
    \end{tikzpicture}
    \vfill
    \caption{Case~\ref{A_merge_crossing_case2}}
\end{subfigure}\hfill
\begin{subfigure}[t]{0.3\textwidth}
    \centering
        \begin{tikzpicture}[yscale=0.7, xscale=0.5]
    \node (na) at (0,0) {};
    \node (nb) at (2,0) {};
    \node (nc) at (4,0) {};
    \node (nd) at (6,0) {};

    \node[scale=1, anchor=base] at (2,1.5) {\color{black}{$j$}};
    \node[scale=1, anchor=base] at (4,1.5) {\color{black}{$j$}};
    \draw[-, line width=1.5pt, black, shorten <=0pt, shorten >=0pt] (na) to[bend left=80] (nc);
    \draw[-, line width=1.5pt, black, shorten <=0pt, shorten >=0pt] (nb) to[bend left=75] (nd);
    
    \node[color=black, scale=1.5, anchor=base] at (0,-0.5) {$a$};
    \node[color=black, scale=1.5, anchor=base] at (2,-0.5) {$b$};
    \node[color=black, scale=1.5, anchor=base] at (4,-0.5) {$c$};
    \node[color=black, scale=1.5, anchor=base] at (6,-0.5) {$d$};
    \end{tikzpicture}
    \vfill
        \caption{Case~\ref{A_merge_crossing_case3}}
    \label{fig:arc_left}
\end{subfigure}
    \end{center}
    \caption{The three possible label configurations of crossing arcs in $\mathcal{A}^\text{merge}_{\leq j}(\mathbf{x})$ for the inductive step in the proof of Lemma~\ref{lemma_arc_merge_noncrossing}.}
    \label{Fig_merge_arc_ncp_three_cases}
\end{figure}
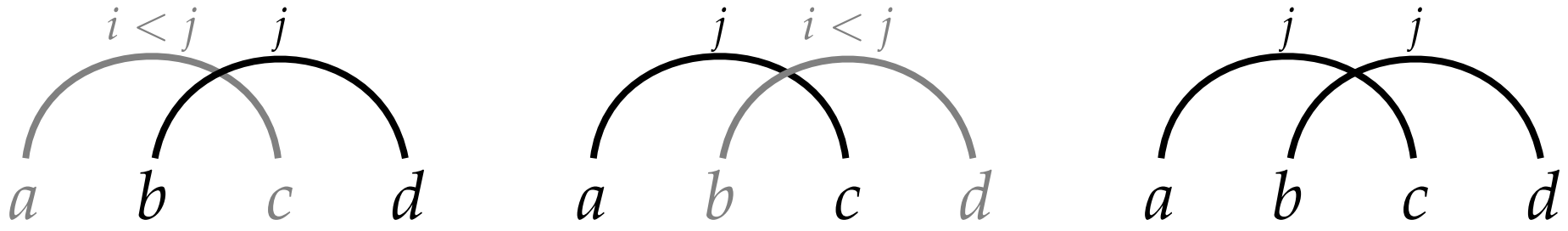
Note that the connected components of $\mathcal{A}^\text{merge}_{\leq j}(\mathbf{x})$
are precisely the blocks of the $s$-noncrossing partition $x_j$. 
Since $a,c$ and $b,d$ belong to the same block of $x_j$, respectively,
and $x_j$ is noncrossing, all four elements must belong to the same
block. Hence, $a,b,c,d$ lie in the same connected component of
$\mathcal{A}^\text{merge}_{\leq j}(\mathbf{x})$.

\textbf{Case \ref{A_merge_crossing_case1}}
Suppose that $\arcc{a}{c}{i}$ and $\arcc{b}{d}{j}$ cross, where $i<j$.
By Remark~\ref{remark_pairs_same_block}, we have $a\in B_i(c)$ and hence
$a\in B_{j-1}(c)$. Consequently,
$B_{j-1}(a)=B_{j-1}(c)$.
We first observe that $b\notin B_{j-1}(c)$. Indeed, otherwise
$b\in B_{j-1}(a)$, so $a,b\in B_{j-1}(b)$. This contradicts
$b=\min B_{j-1}(b)$, since $a<b$.

We next show that $\max B_{j-1}(b)<c$. Suppose, to the contrary, that
there exists~$b'\in B_{j-1}(b)$ with $b'> c$. Then $b$ and $b'$
belong to the same connected component of
$\mathcal{A}^\text{merge}_{\leq j-1}(\mathbf{x})$. Since this diagram
contains the arc $\arcc{a}{c}{i}$ and has no crossing arcs (by induction hypothesis), any path
connecting $b$ to $b'$ must pass through either $a$ or $c$. Hence,
$b$ belongs to the same connected component as $a$ and $c$, contradicting
$b\notin B_{j-1}(c)=B_{j-1}(a)$. Therefore,
$\max B_{j-1}(b)<c$.
Now, Definition~\ref{definition_pairs} gives $d=\min\bigl\{e\in B_j(b):e>\max B_{j-1}(b)\bigr\}$. Since $c\in B_j(b)$ and $c>\max B_{j-1}(b)$, it follows that $d\leq c$,
contradicting $c<d$. This completes the proof of
Case~\ref{A_merge_crossing_case1}

\textbf{Case \ref{A_merge_crossing_case2}}
Suppose that $\arcc{a}{c}{j}$ and $\arcc{b}{d}{i}$ cross, where $i<j$.
By Remark~\ref{remark_pairs_same_block}, we have $b\in B_i(d)$ and hence
$b\in B_{j-1}(d)$. Consequently,
$B_{j-1}(b)=B_{j-1}(d)$.
Similarly to above, we first show that
$b\notin B_{j-1}(a)$, but the argument differs. Suppose, to the contrary, that
$b\in B_{j-1}(a)$. Then $a\in B_{j-1}(b)=B_{j-1}(d)$, which implies~$d\in B_{j-1}(a)$. Since $(a,c)^j\in A_j(\mathbf{x})$,
Definition~\ref{definition_pairs} gives
$c>\max B_{j-1}(a)$. In particular,~$c>d$, contradicting $c<d$.
Therefore, $b\notin B_{j-1}(a)$.

We next show that $\max B_{j-1}(a)<b$. Suppose, to the contrary, that
there exists~$a'\in B_{j-1}(a)$ with $a'>b$. By Definition~\ref{definition_pairs}, we have
$c>\max B_{j-1}(a)\geq a'$, and hence $a<b<a'<d$.
Since $a'\in B_{j-1}(a)$ and $b\in B_{j-1}(d)$, the noncrossing property of $x_{j-1}$ implies that all $a,b,a',d$ must belong to the same block, contradicting $b\notin B_{j-1}(a)$. 
Therefore, $\max B_{j-1}(a)<b$ and by Definition~\ref{definition_pairs}, we have $c=\min\bigl\{e\in B_j(a):e>\max B_{j-1}(a)\bigr\}$. Since $b\in B_j(a)$ and $b>\max B_{j-1}(a)$, it follows that $c\leq b$, contradicting $b<c$. This completes the proof of Case~\ref{A_merge_crossing_case2}

\textbf{Case \ref{A_merge_crossing_case3}}
Suppose that $\arcc{a}{c}{j}$ and $\arcc{b}{d}{j}$ cross.
Since $a$ and $b$ are the minimal elements of their respective
blocks in $x_{j-1}$, we have
$B_{j-1}(a) \neq B_{j-1}(b)$.
Moreover, there exists an element
$a' \in B_{j-1}(a)$ such that $b < a' < c$.
Indeed, if no such element existed, then
$b > \max B_{j-1}(a)$ and $b \in B_j(a)$.
This would contradict the minimality of $c$ in
Definition~\ref{definition_pairs}. By the same argument, there exists an element~$b' \in B_{j-1}(b)$ such that $c < b' < d$.
Consequently, since $a < b < a' < c < b'$, the blocks
$B_{j-1}(a)$ and $B_{j-1}(b)$ cross in $x_{j-1}$.
This contradicts the assumption that~$x_{j-1}$ is noncrossing. This completes the proof of Case~\ref{A_merge_crossing_case3}
\end{proof}

\begin{lemma}\label{merge_increasing_properties}
In the merging arc diagram $\mathcal{A}^\text{merge}(\mathbf{x})$, the labels satisfy the following:
    \begin{enumerate}[label=(\Alph*)]
        \item The labels of ingoing arcs strictly increase from top to bottom. \label{label_merge_top_to_bottom}
        \item The labels of outgoing arcs  strictly increase from bottom to top. \label{label_merge_bottom_to_top}
        \item The labels of consecutive arcs  sharing a node weakly increase from right to left. \label{label_merge_right_to_left}
    \end{enumerate}
    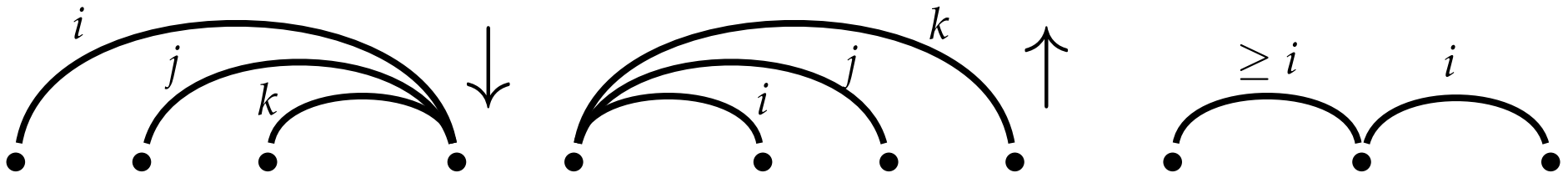
\begin{figure}[h]
    \begin{center}
    \begin{subfigure}[t]{0.3\textwidth}
    \centering
    \begin{tikzpicture}[yscale=0.5, xscale=0.5]
        \node[circle, fill=black, inner sep=1.5pt] (nb) at (0,0) {};
        \node[circle, fill=black, inner sep=1.5pt] (nc) at (2,0) {};
        \node[circle, fill=black, inner sep=1.5pt] (nd) at (4,0) {};
        \node[circle, fill=black, inner sep=1.5pt] (ne) at (7,0) {};
        \node[scale=2] at (7.5,1.5) {\color{black}{$\downarrow$}};
        \node[scale=1] at (4,1) {\color{black}{$k$}};
        \node[scale=1] at (2.5,1.5) {\color{black}{$j$}};
        \node[scale=1] at (1,2.2) {\color{black}{$i$}};

        \draw[-, line width=1.5pt, black, shorten <=2pt, shorten >=2pt] (ne) to[bend right=80] (nb);
        \draw[-, line width=1.5pt, black, shorten <=2pt, shorten >=2pt] (ne) to[bend right=75] (nc);
        \draw[-, line width=1.5pt, black, shorten <=2pt, shorten >=2pt] (ne) to[bend right=80] (nd);
    \end{tikzpicture}
    \vfill
    \caption{Ingoing arcs: \\strictly increase top to bottom}
\end{subfigure}\hfill
\begin{subfigure}[t]{0.3\textwidth}
    \centering
    \begin{tikzpicture}[yscale=0.5, xscale=0.5]
        \node[circle, fill=black, inner sep=1.5pt] (nb) at (0,0) {};
        \node[circle, fill=black, inner sep=1.5pt] (nc) at (3,0) {};
        \node[circle, fill=black, inner sep=1.5pt] (nd) at (5,0) {};
        \node[circle, fill=black, inner sep=1.5pt] (ne) at (7,0) {};
        \node[scale=2] at (7.5,1.5) {\color{black}{$\uparrow$}};
        \node[scale=1] at (3,1) {\color{black}{$i$}};
        \node[scale=1] at (4.4,1.5) {\color{black}{$j$}};
        \node[scale=1] at (5.8,2.2) {\color{black}{$k$}};

        \draw[-, line width=1.5pt, black, shorten <=2pt, shorten >=2pt] (nb) to[bend left=80] (nc);
        \draw[-, line width=1.5pt, black, shorten <=2pt, shorten >=2pt] (nb) to[bend left=75] (nd);
        \draw[-, line width=1.5pt, black, shorten <=2pt, shorten >=2pt] (nb) to[bend left=80] (ne);
    \end{tikzpicture}
    \vfill
    \caption{Outgoing arcs: \\strictly increase bottom to top}

\end{subfigure}\hfill
\begin{subfigure}[t]{0.3\textwidth}
    \centering
    \begin{tikzpicture}[yscale=0.5, xscale=0.5]
        \node[circle, fill=black, inner sep=1.5pt] (nb) at (0,0) {};
        \node[circle, fill=black, inner sep=1.5pt] (nc) at (3,0) {};
        \node[circle, fill=black, inner sep=1.5pt] (nd) at (6,0) {};
        \node[scale=1] at (2-.5,1.6) {\color{black}{$\geq i$}};
        \node[scale=1] at (4.4,1.6) {\color{black}{$i$}};

        \draw[-, line width=1.5pt, black, shorten <=2pt, shorten >=2pt] (nb) to[bend left=80] (nc);
        \draw[-, line width=1.5pt, black, shorten <=2pt, shorten >=2pt] (nc) to[bend left=75] (nd);
    \end{tikzpicture}
    \vfill
    \caption{Consecutive arcs: \\weakly increase from right to left}

\end{subfigure}
    \end{center}
    \caption{The local structure of outgoing edges in the merging arc diagram $\mathcal{A}^\text{merge}(\mathbf{x})$. The arrows illustrates the increasing order of the labels ($i < j < k$).}
    \label{Fig_merge_arc_strucure}
\end{figure}
\end{lemma}
These local properties are illustrated in \Cref{Fig_merge_arc_strucure}, where the arrows illustrate the strict increasing order of the labels.
\begin{proof}
    \ref{label_merge_top_to_bottom}: 
    Suppose toward a contradiction that $\mathcal{A}^\text{merge}(\mathbf{x})$ contains two arcs $\arcc{a}{c}{j}$ and $\arcc{b}{c}{i}$ with $a<b<c$ and $i< j$. 
    We first show that $a\notin B_{j-1}(b)$. Suppose, for a contradiction, that $a\in B_{j-1}(b)$, so that $B_{j-1}(a)=B_{j-1}(b)$. Since $(b,c)^i\in A_i(\mathbf{x})$, Remark~\ref{remark_pairs_same_block} implies that $c\in B_i(b)$, and hence $c\in B_{j-1}(b)=B_{j-1}(a)$. However, since $(a,c)^j\in A_j(\mathbf{x})$, Definition~\ref{definition_pairs} implies that $c>\max B_{j-1}(a)$, a contradiction. Thus, $a\notin B_{j-1}(b)$.
    
    We next show that there is no $a'\in B_{j-1}(a)$ with $a'>b$. Suppose, to the contrary, that such an element $a'$ exists. Then there are arcs of label at most $j-1$ in $\mathcal{A}^{\mathrm{merge}}(\mathbf{x})$ connecting $a$ and $a'$. By Lemma~\ref{lemma_arc_merge_noncrossing}, all arcs in $\mathcal{A}^{\mathrm{merge}}(\mathbf{x})$ are noncrossing. Hence, these arcs must pass through either $b$ or $c$, contradicting $b,c\notin B_{j-1}(a)$.
    
    It follows that $\max B_{j-1}(a)<b$. Moreover, since $(b,c)^i\in A_i(\mathbf{x})$, we have $b\in B_i(c)\subseteq B_j(c)$. As $(a,c)^j\in A_j(\mathbf{x})$, it follows that $B_j(c)=B_j(a)$. Hence, $b\in\{e\in B_j(a)\mid e>\max B_{j-1}(a)\}$. This contradicts Definition~\ref{definition_pairs}, which asserts that~ $c=\min\{e\in B_j(a)\mid e>\max B_{j-1}(a)\}$, since $b<c$. This completes the proof in the case $i<j$.

Suppose now that $i=j$. Since $a$ and $b$ are by Definition~\ref{definition_pairs} the minimal elements of their respective blocks in $x_{j-1}$, we have $B_{j-1}(a)\neq B_{j-1}(b)$. We distinguish two cases according to the relative positions of $b$ and $\max B_{j-1}(a)$. First, suppose that $\max B_{j-1}(a)>b$, and set $a'=\max B_{j-1}(a)$. Since $a$ and $b$ are not in the same block in $x_{j-1}$ we have $\max B_{j-1}(b)<a'$, otherwise there is a crossing in~$x_{j-1}$. As $(a,c)^j,(b,c)^j\in A_j(\mathbf{x})$, it follows by Remark~\ref{remark_pairs_same_block} that $B_j(a)=B_j(b)$. Hence, $a'\in\{e\in B_j(b)\mid e>\max B_{j-1}(b)\}$. Moreover, since $(a,c)^j\in A_j(\mathbf{x})$, we have $a'<c$, contradicting $c=\min\{e\in B_j(b)\mid e>\max B_{j-1}(b)\}$ by Definition~\ref{definition_pairs}.

Therefore, $\max B_{j-1}(a)<b$. Since $(a,c)^j,(b,c)^j\in A_j(\mathbf{x})$, we have $b\in B_j(c)=B_j(a)$. Hence, $b\in\{e\in B_j(a)\mid e>\max B_{j-1}(a)\}$. However, by Definition~\ref{definition_pairs} and the fact that $(a,c)^j\in A_j(\mathbf{x})$, we have $c=\min\{e\in B_j(a)\mid e>\max B_{j-1}(a)\}$, which contradicts $b<c$.

    \ref{label_merge_bottom_to_top}: 
    Suppose toward a contradiction that $\mathcal{A}^\text{merge}(\mathbf{x})$ contains two arcs $\arcc{a}{b}{j}$ and~$\arcc{a}{c}{i}$ with $a<b<c$ and $i< j$. By Definition~\ref{definition_pairs}, $b=\min \{ e \in B_{j}(a) : e > \max B_{j-1}(a) \}$. In particular, $b>\max B_{j-1}(a)$. On the other hand, since~$(a,c)^i\in A_i$, Proposition~\ref{A_merge_restriction} implies that $c\in B_i(a)$, and hence $c\in B_{j-1}(a)$. Therefore, this forces~$b > c$, contradicting $b < c$. If $i=j$ by Definition~\ref{definition_pairs}, $\min \{ e \in B_{j}(a) : e > \max B_{j-1}(a) \} = b<c=\min \{ e \in B_{j}(a) : e > \max B_{j-1}(a) \}$ must hold. Which is a contradiction.

    \ref{label_merge_right_to_left}: 
    Suppose toward a contradiction that $\mathcal{A}^\text{merge}(\mathbf{x})$ contains two arcs $\arcc{a}{b}{i}$ and~$\arcc{b}{c}{j}$ with $a<b<c$ and $i< j$. By Proposition~\ref{A_merge_restriction}, $a\in B_{i}(b)$ and so $a\in B_{j-1}(b)$. On the other hand, since $(b,c)^j\in A_j$, $b$ must be the minimal element within its block in $x_{j-1}$, so $b=\min B_{j-1}(b)$. Because~$a < b$, this contradicts $a\in B_{j-1}(b)$.
\end{proof}

We denote a sequence of consecutive arcs $\arcc{c_0}{c_1}{}, \arcc{c_1}{c_2}{},\dots,\arcc{c_{m-1}}{c_m}{}$ in the merging arc diagram $\mathcal{A}^\text{merge}(\mathbf{x})$ by $c_0\smallfrown c_1 \smallfrown \dots \smallfrown c_m$.

\begin{lemma}\label{lemma_circle_not_allowed}
    Let $\arcc{a}{c}{}$ be an arc in the merging arc diagram $\mathcal{A}^\text{merge}(\mathbf{x})$. Then no sequence of consecutive arcs below $\arcc{a}{c}{}$ of the form $a\smallfrown c_0\smallfrown c_1 \smallfrown \dots \smallfrown c_m=c$ can exist.
\end{lemma}
\begin{proof}
    Let $\arcc{a}{c}{ }$ be an arc in the merging arc diagram $\mathcal{A}^\text{merge}(\mathbf{x})$ with label $i$.
    Suppose toward a contradiciton, that there exists a sequence of consecutive arcs $a\smallfrown c_0\smallfrown c_1 \smallfrown \dots \smallfrown c_m=c$ below $\arcc{a}{c}{ }$. This is illustrated in~\Cref{Fig_merge_arc_circle_not_allowed}.
    By Lemma~\ref{merge_increasing_properties}~\ref{label_merge_top_to_bottom}, the arc $\arcc{c_{m-1}}{c_m}{}$ has label at least $i+1$. Applying Lemma~\ref{merge_increasing_properties}~\ref{label_merge_right_to_left} to the consecutive arcs, the arc $\arcc{a}{c_0}{}$ must also have label at least $i+1$. Since $\arcc{a}{c}{}$ and $\arcc{a}{c_0}{}$ are both outgoing arcs at $a$ and
$c_0<c$, Lemma~\ref{merge_increasing_properties}~\ref{label_merge_bottom_to_top} implies that $\arcc{a}{c}{}$ has label at least $i+2$, contradicting our
assumption that its label is $i$.
\end{proof}
        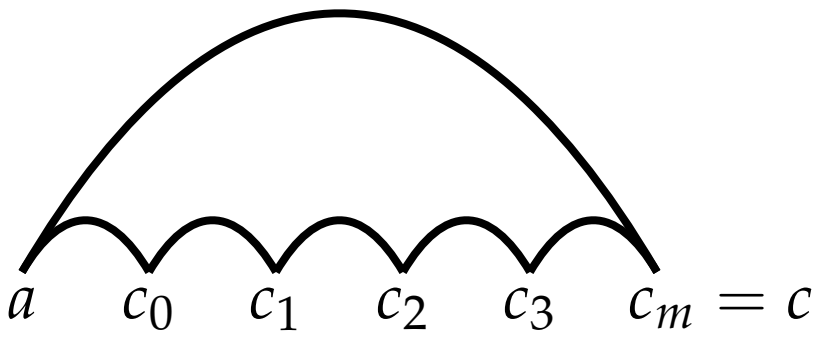
\begin{figure}[h]
    \begin{center}
    \definecolor{red}{rgb}{0.8, 0.2, 0.2}
\definecolor{col2}{rgb}{0.1, 0.6, 0.3}
\definecolor{col2}{named}{col2}
\definecolor{blue}{rgb}{0, 0.445, 0.695}

\scalebox{0.6}{%
    \begin{tikzpicture}[yscale=1.7, xscale=0.7, baseline=(current bounding box.center)]

\node[scale=2, anchor=base] at (2,-0.3) {$a$};
\node[scale=2, anchor=base] at (4,-0.3) {$c_0$};
\node[scale=2, anchor=base] at (6,-0.3) {$c_1$};
\node[scale=2, anchor=base] at (8,-0.3) {$c_2$};
\node[scale=2, anchor=base] at (10,-0.3) {$c_3$};
\node[scale=2, anchor=base] at (13,-0.3) {$c_m=c$};


        \draw[-, line width=2.5pt, black, shorten <=0pt, shorten >=0pt] (2,0) to[bend left=35] (12,0);

        \draw[-, line width=2.5pt, black, shorten <=0pt, shorten >=0pt] (2,0) to[bend left=35] (4,0);
        \draw[-, line width=2.5pt, black, shorten <=0pt, shorten >=0pt] (4,0) to[bend left=35] (6,0);
        \draw[-, line width=2.5pt, black, shorten <=0pt, shorten >=0pt] (10,0) to[bend left=35] (12,0);
        \draw[-, line width=2.5pt, black, shorten <=0pt, shorten >=0pt] (8,0) to[bend left=35] (10,0);
        \draw[-, line width=2.5pt, black, shorten <=0pt, shorten >=0pt] (6,0) to[bend left=35] (8,0);

    \end{tikzpicture}%
}
    \end{center}
    \caption{For an arc $\arcc{a}{c}{}$ in the merging arc diagram $\mathcal{A}^\text{merge}(\mathbf{x})$, no sequence of consecutive arcs of the form $a\smallfrown c_0\smallfrown c_1 \smallfrown \dots \smallfrown c_m=c$ can exist.}
    \label{Fig_merge_arc_circle_not_allowed}
\end{figure}

\subsubsection{The map $\theta$ in terms of the merging arc diagram}\label{section::theta_merging_arc_diagram}

For a $k$-multichain  $\mathbf{x}=(x_1, \dots , x_k)$ of $s$-noncrossing partitions, the edges of $\theta(\mathbf{x})$ are of the form $(a^i,c_0)=\texttt{cut}(a,c)^i$ for $(a,c)^i \in A_i$. These cutted pairs can be visualized in the merging arc diagram $\mathcal{A}^\text{merge}(\mathbf{x})$ as follows.

\begin{figure}[h]
   \begin{center}
    \definecolor{red}{rgb}{0.8, 0.2, 0.2}
\definecolor{col2}{rgb}{0.1, 0.6, 0.3}
\definecolor{col2}{named}{col2}
\definecolor{blue}{rgb}{0, 0.445, 0.695}

\scalebox{0.6}{%
    \begin{tikzpicture}[yscale=1.4, baseline=(current bounding box.center)]

\node[scale=2, anchor=center] at (2,0-.3) {$a$};
\node[scale=2, anchor=center] at (6,0-.3) {$c_0$};
\node[scale=2, anchor=center] at (8,0-.3) {$c_1$};
\node[scale=2, anchor=center] at (10,0-.3) {$c_2$};
\node[scale=2, anchor=center] at (12,0-.3) {$c_3$};
\node[scale=1.5, anchor=center] at (8,2.3) {$i$};
\node[scale=2, anchor=center] at (15,0-.3) {$c_m=c$};

\node[scale=1.5, anchor=center] at (7,.6) {$i_0$};
\node[scale=1.5, anchor=center] at (9,.6) {$i_1$};
\node[scale=1.5, anchor=center] at (11,.6) {$i_2$};
\node[scale=1.5, anchor=center] at (12.5,.6) {$i_3$};

        \draw[-, line width=2.5pt, black, shorten <=0pt, shorten >=0pt] (2,0) to[bend left=35] (14,0);
        \draw[-, line width=2.5pt, black, shorten <=0pt, shorten >=0pt] (12,0) to[bend left=35] (14,0);
        \draw[-, line width=2.5pt, black, shorten <=0pt, shorten >=0pt] (10,0) to[bend left=35] (12,0);
        \draw[-, line width=2.5pt, black, shorten <=0pt, shorten >=0pt] (8,0) to[bend left=35] (10,0);
        \draw[-, line width=2.5pt, black, shorten <=0pt, shorten >=0pt] (6,0) to[bend left=35] (8,0);

    \end{tikzpicture}%
}
    \end{center}
    \caption{The edges of $\theta(\mathbf{x})$ visualized in the merging arc diagram $\mathcal{A}^\text{merge}(\mathbf{x})$: the edge corresponding to an arc $\arcc{a}{c}{i}$ is~$\texttt{cut}(a,c)^i=(a^i,c_0)$, where $c_0$ is chosen as small as possible.}
    \label{Fig_merge_cut}
\end{figure}
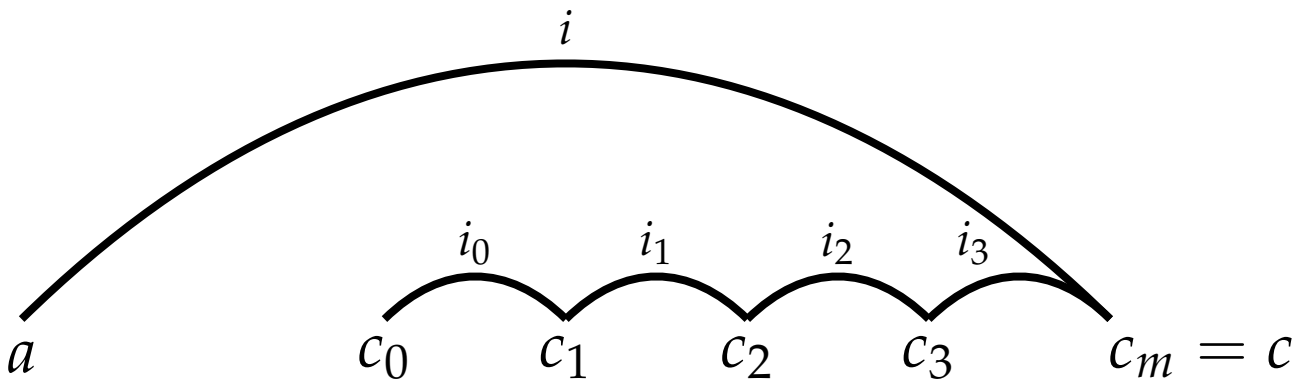

\begin{lemma}[Edges of $\theta(\mathbf{x})$]\label{lemma_box}
    For a pair $(a,c)^i\in A_i(\mathbf{x})$, or equivalently an arc $\arcc{a}{c}{i}$ in $\mathcal{A}^\text{merge}(\mathbf{x})$, let
    $c_0$ be the minimal element $a<c_0\leq c$ such that there is a sequence of consecutive arcs $c_0 \mathbin{\stackon[-1.5pt]{$\smallfrown$}{$\scriptstyle $}} c_1 \mathbin{\stackon[-1.5pt]{$\smallfrown$}{$\scriptstyle $}} \dots \mathbin{\stackon[-1.5pt]{$\smallfrown$}{$\scriptstyle $}} c_m=c$
    below the arc $\arcc{a}{c}{i}$. 
    Then
    \[
    \text{\normalfont\texttt{cut}}(a,c)^i=(a^i,c_0).
    \]
\end{lemma}

\begin{proof}
Consider a (possibly empty) sequence of consecutive arcs
\[
c_0 \mathbin{\stackon[-1.5pt]{$\smallfrown$}{$\scriptstyle i_0$}} c_1
\mathbin{\stackon[-1.5pt]{$\smallfrown$}{$\scriptstyle i_1$}} \dots
\mathbin{\stackon[-1.5pt]{$\smallfrown$}{$\scriptstyle i_{m-1}$}} c_m=c
\]
lying below the arc $\arcc{a}{c}{i}$, as illustrated in~\Cref{Fig_merge_cut}.
By Lemma~\ref{merge_increasing_properties}~\ref{label_merge_top_to_bottom}
and~\ref{merge_increasing_properties}~\ref{label_merge_right_to_left},
the labels along this sequence satisfy
$i_0 \geq i_1 \geq \dots \geq i_{m-1}>i$.

The cut of the pair $(a,c)^i$ is the edge
$\texttt{cut}(a,c)^i=(a^i,c_0)$, where $c_0\in[s]$ is the smallest
element satisfying $a<c_0\leq c$ such that $c_0$ is connected to $c$
in $\mathcal{A}^\text{merge}(\mathbf{x})$ by a sequence of consecutive
arcs
\[
c_0 \mathbin{\stackon[-1.5pt]{$\smallfrown$}{$\scriptstyle i_0$}} c_1
\mathbin{\stackon[-1.5pt]{$\smallfrown$}{$\scriptstyle i_1$}} \dots
\mathbin{\stackon[-1.5pt]{$\smallfrown$}{$\scriptstyle i_{m-1}$}} c_m=c
\]
whose labels are all strictly greater than $i$.

By Lemma~\ref{merge_increasing_properties}~\ref{label_merge_top_to_bottom},
the final arc in this sequence, which ends at $c$, must lie below
$\arcc{a}{c}{i}$. The noncrossing property from
Lemma~\ref{lemma_arc_merge_noncrossing}, together with
Lemma~\ref{lemma_circle_not_allowed}, then implies that every arc in
the sequence lies below $\arcc{a}{c}{i}$. Hence, the situation described
in~\Cref{Fig_merge_cut} applies, with $c_0$ chosen as small as possible.
The result follows.
\end{proof}

\begin{lemma}\label{lem_theta_welldefined}
The map $\theta$ is well-defined. That is, for every~$k$-multichain $\mathbf{x}=(x_1, \dots , x_k)$ of $s$-noncrossing partitions, the set of edges $(a^i,c_0)=\text{\normalfont\texttt{cut}}(a,c)^i$ for $(a,c)^i\in A_i(\mathbf{x})$ is the set of edges of a $ks$-noncrossing partition, denoted $\theta(\mathbf{x})$.
\end{lemma}
\begin{proof}
The first step is to show that the set of $(a^i,b_0)=\texttt{cut}(a,b)^i$ for $(a,b)^i\in A_i(\mathbf{x})$ are indeed edges. More precisely, edges must connect consecutive elements in a block, so we need to show that neither of the following two configurations, illustrated in~\Cref{Fig_proof_theta_indeed_edges}, can occur:
\begin{enumerate}[label=(A\arabic*)]
\item Two distinct edges share the same starting point $a^i$. \label{theta_wd_edges1}
\item Two distinct edges share the same ending point $c_0$. \label{theta_wd_edges2}
\end{enumerate}
\begin{figure}[h]
   \begin{center}
\begin{subfigure}[t]{0.3\textwidth}
    \centering
        \begin{tikzpicture}[scale=0.35]
    \node[scale=2, anchor=base] at (0,0) {$a^i$};
    \node[scale=2, anchor=base] at (4,0) {$c_0$};
    \node[scale=2, anchor=base] at (8,0) {$d_0$};
    \draw [color=black, line width=1.7] (0,2)--(0,4)--(8,4)--(8,2);
    \draw [color=black, line width=1.7] (0.5,2)--(0.5,3)--(4,3)--(4,2);

    \end{tikzpicture}%
    \vfill
    \caption*{Two edges sharing the same starting point $a^i$.}
\end{subfigure}\hspace{2cm}
\begin{subfigure}[t]{0.3\textwidth}
    \centering
        \begin{tikzpicture}[scale=0.35]
    \node[scale=2, anchor=base] at (0,0) {$a^i$};
    \node[scale=2, anchor=base] at (4,0) {$b^j$};
    \node[scale=2, anchor=base] at (8,0) {$c_0$};
    \draw [color=black, line width=1.7] (0,2)--(0,4)--(8,4)--(8,2);
    \draw [color=black, line width=1.7] (7.5,2)--(7.5,3)--(4,3)--(4,2);

    \end{tikzpicture}%
    \vfill
    \caption*{Two edges sharing the same ending point $c_0$.}
\end{subfigure}
    \end{center}
    \caption{Configurations to exclude in the proof of Lemma~\ref{lem_theta_welldefined} to show $\theta$ defines edges of a $ks$-noncrossing partition.}
    \label{Fig_proof_theta_indeed_edges}
\end{figure}

In case \ref{theta_wd_edges1}, let $(a,c)^i \in A_i$ and $(a^i,c_0)=\texttt{cut}(a,c)^i$. The element $c_0$ is unique by definition. One problem might occur if there existed another pair $(a,d)^i\in A_i$. But without loss of generality, we can assume $c<d$, and Lemma~\ref{merge_increasing_properties}~\ref{label_merge_bottom_to_top} would then imply $i<i$ which is a contradiction. Thus the first case cannot occur.

In case \ref{theta_wd_edges2}, we use the description of the cutted pairs in term of the merging arc diagram $\mathcal{A}^\text{merge}(\mathbf{x})$ as in Lemma~\ref{lemma_box}.
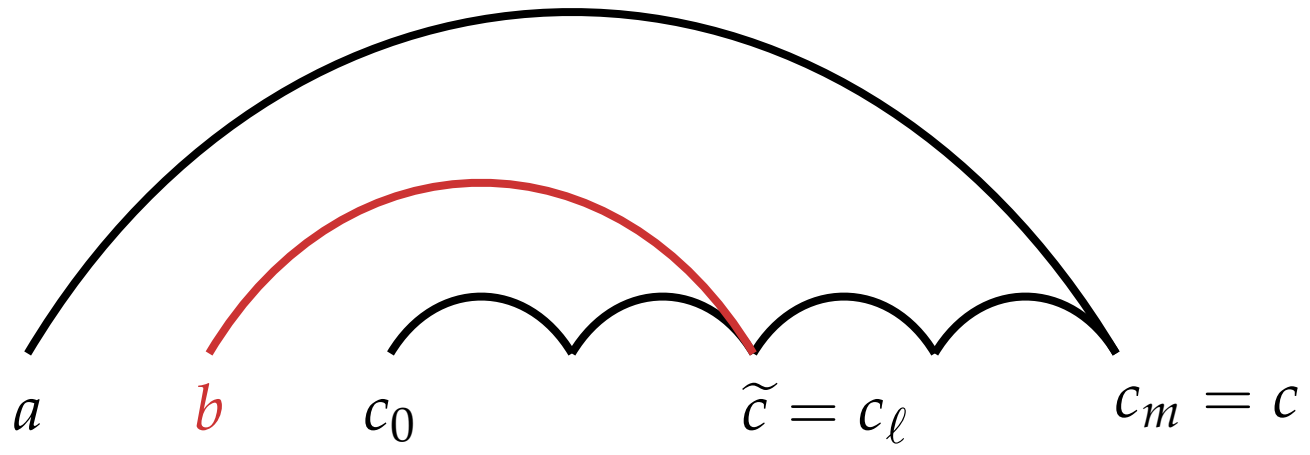
\begin{figure}[h]
   \begin{center}
\definecolor{red}{rgb}{0.8, 0.2, 0.2}
\definecolor{col2}{rgb}{0.1, 0.6, 0.3}
\definecolor{col2}{named}{col2}
\definecolor{blue}{rgb}{0, 0.445, 0.695}

\scalebox{0.6}{%
    \begin{tikzpicture}[yscale=1.4, baseline=(current bounding box.center)]

\node[scale=2, anchor=base] at (2,0-.6) {$a$};
\node[scale=2, anchor=base, color= red] at (4,0-.6) {$b$};
\node[scale=2, anchor=base] at (6,0-.6) {$c_0$};
\node[scale=2, anchor=base] at (10.8,0-.6) {$\widetilde{c}=c_\ell$};

\node[scale=2, anchor=base] at (15,0-.5) {$c_m=c$};

        \draw[-, line width=2.5pt, black, shorten <=0pt, shorten >=0pt] (2,0) to[bend left=50] (14,0);
        \draw[-, line width=2.5pt, black, shorten <=0pt, shorten >=0pt] (12,0) to[bend left=50] (14,0);
        \draw[-, line width=2.5pt, black, shorten <=0pt, shorten >=0pt] (10,0) to[bend left=50] (12,0);
        \draw[-, line width=2.5pt, black, shorten <=0pt, shorten >=0pt] (8,0) to[bend left=50] (10,0);
        \draw[-, line width=2.5pt, black, shorten <=0pt, shorten >=0pt] (6,0) to[bend left=50] (8,0);

        \draw[-, line width=2.5pt, red, shorten <=0pt, shorten >=0pt] (4,0) to[bend left=50] (10,0);
        
    \end{tikzpicture}%
}
    \end{center}
    \caption{Illustration for the proof of Lemma~\ref{lem_theta_welldefined}. Consider the cutted pairs in the merging arc diagram $\mathcal{A}^\text{merge}(\mathbf{x})$ to show \ref{theta_wd_edges2} cannot occur.}
    \label{Fig_proof_theta_indeed_edges2}
\end{figure}
Let $(a,c)^i\in A_i(\mathbf{x})$ and $(b,\widetilde{c})^j\in A_j(\mathbf{x})$ be such that $\texttt{cut}(a,c)^i=(a^i,c_0)$ and $\texttt{cut}(b,\widetilde{c})^j=(b^j,c_0)$. Now, let $c_0,\dots,c_m$ be as in Lemma~\ref{lemma_box} for the pair $(a,c)^i$. The sequence of consecutive arcs $c_0 \smallfrown c_1 \smallfrown\dots \smallfrown c_m=c$, together with $\arcc{a}{c}{}$, connects $a$ and $c_0$, with $c_0$ the minimum possible, as shown in~\Cref{Fig_proof_theta_indeed_edges2}. Similarly, since $\texttt{cut}(b,\widetilde{c})^j = (b^j,c_0)$, there is a sequence of arcs in $\mathcal{A}^\text{merge}(\mathbf{x})$ connecting $b$ and $c_0$. Since $b$ lies between $a$ and $c_0$, $\widetilde{c}$ must be one of the $c_i$'s, say $\widetilde{c}=c_\ell$. Otherwise, the arc $\arcc{b}{\widetilde{c}}{}$ would create a crossing, contradicting Lemma~\ref{lemma_arc_merge_noncrossing}. But then $b\smallfrown c_\ell \smallfrown \dots \smallfrown c_m$ satisfies the condition of Lemma~\ref{lemma_box} and~$b<c_0$ contradicting the minimality of $c_0$.
Thus the second case cannot occur, finishing the first step of the proof. 

The second step is to prove that no two edges of $\theta(\mathbf{x})$ cross. Suppose, for a contradiction, that the edges $(a^j,c_0)$ and $(b^i,d_0)$ of $\theta(\mathbf{x})$ cross. Let~$(a,c)^j\in A_j(\mathbf{x})$ and $(b,d)^i\in A_i(\mathbf{x})$ such that
$$
(a^j,c_0)=\texttt{cut}(a,c)^j
\qquad\text{and}\qquad
(b^i,d_0)=\texttt{cut}(b,d)^i.
$$
Let $c_0,\dots,c_m=c$ be as in Lemma~\ref{lemma_box} for the pair $(a,c)^j$. Since the edges $(a^j,c_0)$ and $(b^i,d_0)$ cross, one of the following two cases must occur:
\begin{enumerate}[label=(B\arabic*)]
    \item $a<b<c_0<d_0$. \label{theta_ncp_case1}
    \item $a=b$, $i<j$, and $c_0<d_0$. \label{theta_ncp_case2}
\end{enumerate}
\begin{figure}[h]
   \begin{center}
\definecolor{red}{rgb}{0.8, 0.2, 0.2}
\definecolor{col2}{rgb}{0.1, 0.6, 0.3}
\definecolor{blue}{rgb}{0, 0.445, 0.695}

\begin{subfigure}[t]{0.3\textwidth}
    \centering
    \makebox[\linewidth][c]{%
    \scalebox{0.4}{%
    \begin{tikzpicture}[yscale=1.4, baseline=(current bounding box.center)]

        \node[scale=2, anchor=base] at (2,-0.6) {$a$};
        \node[scale=2, anchor=base, color=red] at (4,-0.6) {$b$};
        \node[scale=2, anchor=base] at (6,-0.6) {$c_0$};
        \node[scale=2, anchor=base] at (8,-0.6) {$c_1$};
        \node[scale=2, anchor=base] at (10.8,-0.6) {$c_\ell=d$};
        \node[scale=2, anchor=base] at (14,-0.6) {$c$};

        \draw[line width=2.5pt, black]
            (2,0) to[bend left=50] (14,0);
        \draw[line width=2.5pt, black]
            (12,0) to[bend left=50] (14,0);
        \draw[line width=2.5pt, black]
            (10,0) to[bend left=50] (12,0);
        \draw[line width=2.5pt, black]
            (8,0) to[bend left=50] (10,0);
        \draw[line width=2.5pt, black]
            (6,0) to[bend left=50] (8,0);

        \draw[line width=2.5pt, red]
            (4,0) to[bend left=50] (10,0);

    \end{tikzpicture}%
    }}%
    \caption*{Case~\ref{theta_ncp_case1}: Contradiction to the minimality of \(c_0\).}
\end{subfigure}
\hspace{2cm}
\begin{subfigure}[t]{0.3\textwidth}
    \centering
    \makebox[\linewidth][c]{%
    \scalebox{0.4}{%
    \begin{tikzpicture}[yscale=1.4, baseline=(current bounding box.center)]

        \node[scale=2, anchor=base] at (2.5,-0.6) {$a=b$};
        \node[scale=2, anchor=base] at (6,-0.6) {$c_0$};
        \node[scale=2, anchor=base] at (8,-0.6) {$c_1$};
        \node[scale=2, anchor=base] at (10.8,-0.6) {$c_\ell=d$};
        \node[scale=2, anchor=base] at (14,-0.6) {$c$};

        \node[scale=2, anchor=base, color=red] at (6,1.9) {$i$};
        \node[scale=2, anchor=base] at (8,3) {$j$};

        \draw[line width=2.5pt, black]
            (2,0) to[bend left=50] (14,0);
        \draw[line width=2.5pt, black]
            (12,0) to[bend left=50] (14,0);
        \draw[line width=2.5pt, black]
            (10,0) to[bend left=50] (12,0);
        \draw[line width=2.5pt, black]
            (8,0) to[bend left=50] (10,0);
        \draw[line width=2.5pt, black]
            (6,0) to[bend left=50] (8,0);

        \draw[line width=2.5pt, red]
            (2,0) to[bend left=50] (10,0);

    \end{tikzpicture}%
    }}%
    \caption*{Case~\ref{theta_ncp_case2}: Contradiction to
    Lemma~\ref{lemma_circle_not_allowed}.}
\end{subfigure}
    \end{center}
    \caption{Illustration for the proof of Lemma~\ref{lem_theta_welldefined}, showing that no crossing can occur in $\theta(\mathbf{x})$.}
    \label{Fig_proof_theta_ncp1}
\end{figure}

In case \ref{theta_ncp_case1}, $c_0<d_0\leq d$ so we necessarily have $d=c_\ell$ for some $\ell \in \{ 0,\dots,m\}$. Otherwise, the arc $\arcc{b}{d}{}$ would produce a crossing in $\mathcal{A}^\text{merge}(\mathbf{x})$. But then, this contradicts the minimality of $c_0$ in Lemma~\ref{lemma_box}, because $b<c_0$. This is illustrated in \Cref{Fig_proof_theta_ncp1} (left).

In case \ref{theta_ncp_case2}, $c_0<d_0\leq d$ and the arc~$\arcc{b}{d}{i}=\arcc{a}{d}{i}$ must lie below the arc $\arcc{a}{c}{j}$ by Lemma~\ref{merge_increasing_properties}~\ref{label_merge_bottom_to_top}, since $i<j$. Therefore, $d=c_\ell$ for some $\ell \in \{0,\dots,m\}$. Otherwise, $\arcc{b}{d}{i}$ would produce a crossing. But then the arcs $\arcc{a}{c}{}$ and $b\smallfrown d = c_\ell \smallfrown c_{\ell+1} \smallfrown \dots \smallfrown c_m$ contradict Lemma~\ref{lemma_circle_not_allowed}.
This finishes the second step of the proof.


The third step is to show the first column property \eqref{first_column_property}. Suppose $\theta(\mathbf{x})$ contains a block with a non-minimal element $c^j$ that is not a first column index of $[ks]$. Since each edge in the image of $\theta$ is the cut of a pair, it must be of the form $(a^i,c^k)$. Therefore, $c^j=c^k$ holds and by Lemma~\ref{lemma_scaled_first_column_index}, $c$ is also not a first column index of~$[s]$. However, since the edge $(a^i,c^k)$ is in the image of $\theta$, then 
$(a,c)^i\in A_i(\mathbf{x})$
and 
$a,c$ belong to the same connected component in $\mathcal{A}_{\leq k}^\text{merge}(\mathbf{x})$. Hence, by Proposition~\ref{A_merge_restriction}, they are in the same block of $x_k$, which contradicts the fact that $x_k$ satisfies \eqref{first_column_property}.
\end{proof}

\subsection{Proof of \texorpdfstring{\Cref{first_maintheorem}}{first\_maintheorem}}\label{sec_proof_firstmaintheorem}
We now show that $\tau$ and $\theta$ are inverse to each other.
\begin{proposition}\label{bijection_part_A}
    If $\mathbf{x}$ is a $k$-multichain of $s$-noncrossing partitions and $\alpha = \theta(\mathbf{x})$, then 
    $$\widetilde{\mathcal{A}}^\text{path}(\alpha)=
    \mathcal{A}^\text{merge}(\mathbf{x}).$$
\end{proposition}
\begin{proof}
We show that $\arcc{a}{c}{i}$ is an arc in $\mathcal{A}^\text{merge}(\mathbf{x})$ if an only if it is an arc in $\widetilde{\mathcal{A}}^\text{path}(\alpha)$.

For the forward direction, let $\arcc{a}{c}{i}$ be an arc in $\mathcal{A}^\text{merge}(\mathbf{x})$ with $(a^i,c_0)=\texttt{cut}(a,c)^i$. We are going to show that the maximal restricted path $\widetilde{\mathcal{P}}(a^i,c_0)$ in $\alpha$ starts at $a^i$ and ends at $c$, or in other words, that $\arcc{a}{c}{i}$ is an arc in $\widetilde{\mathcal{A}}^\text{path}(\alpha)$. 

The first step is to show that there exists a path in $\alpha = \theta(\mathbf{x})$ from $a$ to $c$ whose first edge is $(a^i,c_0)$, with all subsequent edges using colors greater than~$i$.
We proceed by induction on the distance between $a$ and $c$, i.e., $\dist{a}{c} = c - a$. For the base case $\dist{a}{c} = 1$, there is exactly one edge in $\alpha$ between $a$ and $c = a+1$, namely $\texttt{cut}(a,c)^i = (a^i, c)$.

For the inductive step, consider the merging arc diagram $\mathcal{A}^\text{merge}(\mathbf{x})$ and let $\arcc{a}{c}{i}$ be an arc with $\dist{a}{c} = n+1$. Let $c_0 \mathbin{\stackon[-1.5pt]{$\smallfrown$}{$\scriptstyle j_0$}} c_1 \mathbin{\stackon[-1.5pt]{$\smallfrown$}{$\scriptstyle j_1$}} \dots \mathbin{\stackon[-1.5pt]{$\smallfrown$}{$\scriptstyle j_{m-1}$}} c_m=c$ be the sequence of consecutive arcs below $\arcc{a}{c}{i}$ from Lemma~\ref{lemma_box}, where $c_0$ is chosen to be minimal between $a$ and $c$, see \Cref{Fig_decr_cut}. 
If the sequence is empty ($c_0=c$) then $\texttt{cut}(a,c)^i = (a^i,c)$, and the claim holds because we have a path from $a$ to $c$ consisting of a single edge.
If the sequence is not empty, Lemma~\ref{merge_increasing_properties} implies that all its labels are strictly greater than $i$: 
\[
j_0\geq \dots \geq j_{m-1}>i.
\] 

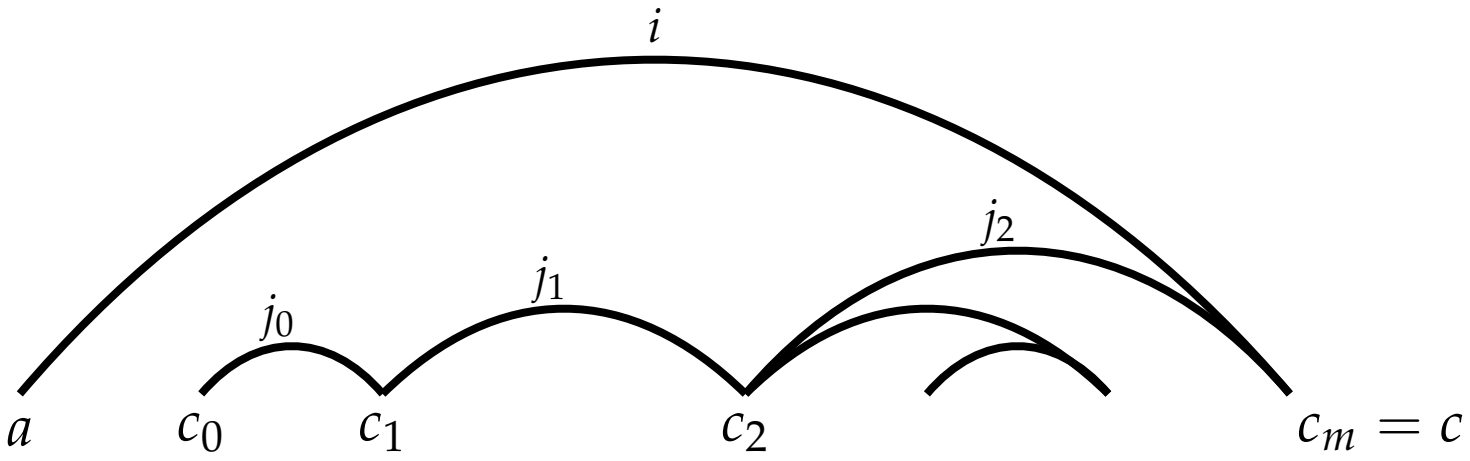
\begin{figure}[h]
   \begin{center}
    \definecolor{red}{rgb}{0.8, 0.2, 0.2}
\definecolor{col2}{rgb}{0.1, 0.6, 0.3}
\definecolor{col2}{named}{col2}
\definecolor{blue}{rgb}{0, 0.445, 0.695}

\scalebox{0.6}{%
    \begin{tikzpicture}[yscale=1.4, baseline=(current bounding box.center)]

\node[scale=1.8, anchor=center] at (0,-.3) {$a$};
\node[scale=1.8, anchor=center] at (2,0-.3) {$c_0$};
\node[scale=1.8, anchor=center] at (4,0-.3) {$c_1$};
\node[scale=1.8, anchor=center] at (6,0-.3) { };
\node[scale=1.8, anchor=center] at (8,0-.3) {$c_2$};
\node[scale=1.8, anchor=center] at (10,0-.3) { };
\node[scale=1.8, anchor=center] at (12,0-.3) { };
\node[scale=1.8, anchor=center] at (15, -.3) {$c_m=c$};

        \draw[-, line width=2.5pt, black, shorten <=0pt, shorten >=0pt] (8,0) to[bend left=35] (12,0);

        \draw[-, line width=2.5pt, black, shorten <=0pt, shorten >=0pt] (4,0) to[bend left=35] (8,0);        
        \draw[-, line width=2.5pt, black, shorten <=0pt, shorten >=0pt] (10,0) to[bend left=40] (12,0);
        \draw[-, line width=2.5pt, black, shorten <=0pt, shorten >=0pt] (0,0) to[bend left=40] (14,0);

        \draw[-, line width=2.5pt, black, shorten <=0pt, shorten >=0pt] (8,0) to[bend left=40] (14,0);
        \draw[-, line width=2.5pt, black, shorten <=0pt, shorten >=0pt] (2,0) to[bend left=40] (4,0);

        \node[color=black, scale=1.5] at (10.8,1.35) {$j_2$};

        \node[color=black, scale=1.5] at (5.85,.9) {$j_1$};
        \node[color=black, scale=1.5] at (2.85,.6) {$j_0$};
        \node[color=black, scale=1.5] at (7,2.9) {$i$};

    \end{tikzpicture}%
}
    \end{center}
    \caption{Illustration of the inductive step in the proof of Proposition~\ref{bijection_part_A}: For $\dist{a}{c}=n+1$ each arc in a non-empty sequence $c_0 \smallfrown \dots \smallfrown c_m=c$ of $\mathcal{A}^\text{merge}(\mathbf{x})$ has distance $\dist{c_\ell}{c_{\ell+1}} \leq n$.}
    \label{Fig_decr_cut}
\end{figure}
Moreover, the distance between consecutive elements in the sequence is strictly smaller than~$\dist{a}{c}$, i.e., $\dist{c_\ell}{c_{\ell+1}} \leq n$ for $\ell \in \{0,\dots ,m-1\}$. Therefore, for each arc $\arcc{c_\ell}{c_{\ell+1}}{j_\ell}$, the induction hypothesis yields a path from $c_\ell$ to $c_{\ell+1}$ starting with an edge $(c_\ell^{j_\ell}, c_{\ell+1}')$ with all subsequent edges using colors greater than $j_\ell$ (and thus greater than $i$). Concatenating the edge $(a^i,c_0)$ and all these paths yields the desired path from $a$ to $c$.

The second step is to show that the maximal restricted path $\widetilde{\mathcal{P}}(a^i,c_0)$ in $\alpha = \theta(\mathbf{x})$ ends at~$c$. By Lemma~\ref{merge_increasing_properties}, any arc $\arcc{c}{d}{j}$ of $\mathcal{A}^\text{merge}(\mathbf{x})$ starting at~$c$ has label at most~$i$, see \Cref{Fig_max_restr_path_ends}. 
Therefore, by Lemma~\ref{lemma_box}, the edges of $\alpha = \theta(\mathbf{x})$ starting at~$c$ also have labels at most~$i$.
Consequently, the path $\widetilde{\mathcal{P}}(a^i,c_0)$ cannot be extended beyond~$c$ using colors strictly greater than $i$. Hence, the maximal restricted path~$\widetilde{\mathcal{P}}(a^i,c_0)$ terminates at $c$. This finishes the forward direction of the proof.

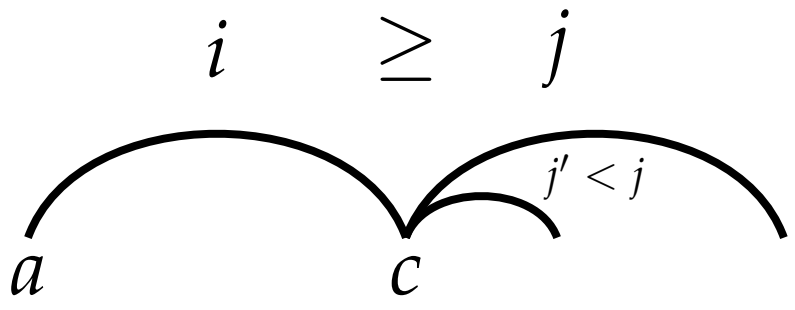
\begin{figure}[h]
   \begin{center}
        \begin{tikzpicture}[yscale=0.5, xscale=0.5]

\node[scale=1.5, anchor=center] at (0,0-.5) {$a$};
\node[scale=1.5, anchor=center] at (5,0-.5) {$c$};
\node[scale=1.5, anchor=center] at (2.5,2.5) {$i$};
\node[scale=1.5, anchor=center] at (5,2.5) {$\geq$};
\node[scale=1.5, anchor=center] at (7,2.5) {$j$};
\node[scale=.8, anchor=center] at (7.5,.8) {$j'<j$};

        \draw[-, line width=1.5pt, black, shorten <=0pt, shorten >=0pt] (0,0) to[bend left=70] (5,0);
        \draw[-, line width=1.5pt, black, shorten <=0pt, shorten >=0pt] (5,0) to[bend left=70] (10,0);
        \draw[-, line width=1.5pt, black, shorten <=0pt, shorten >=0pt] (5,0) to[bend left=70] (7,0);

    \end{tikzpicture}
    \end{center}
    \caption{Illustration for proof of Proposition~\ref{bijection_part_A}. The maximal restricted path $\widetilde{\mathcal{P}}(a^i,c_0)$ terminates at $c$, as all arcs $\arcc{c}{d}{j}$ starting at $c$ have labels less than $i$.}
    \label{Fig_max_restr_path_ends}
\end{figure}

For the backward direction, let $\arcc{a}{c}{i}$ be an arc in $\widetilde{\mathcal{A}}^\text{path}(\alpha)$. Then there is a maximal restricted path $\mathcal{\widetilde{P}}(a^i,c_0)$ from $a^i$ ending at $c$, starting with an edge $(a^i,c_0)$ in $\alpha$. Since $\alpha=\theta(\mathbf{x})$, this edge is of the the form $(a^i,c_0)=\texttt{cut}(a,d)^i$ for a pair $(a,d)^i\in A_i(\mathbf{x})$. By the part above, the pair $(a,d)^i$ corresponds to a maximal restricted path in $\alpha$, starting at $\texttt{cut}(a,d)^i = (a^i,c_0)$ ending at $d$. Hence $c=d$. This shows $\arcc{a}{c}{i}$ is an arc in $\mathcal{A}^\text{merge}(\mathbf{x})$.

\end{proof}

\begin{proposition}\label{bijection_part_B}
    If $\alpha$ is a $ks$-noncrossing partition and $\mathbf{x} = \tau(\alpha)$, then 
    $$\mathcal{A}^\text{merge}(\mathbf{x})=
    \widetilde{\mathcal{A}}^\text{path}(\alpha).$$
\end{proposition}

\begin{proof}
We show that $\arcc{a}{c_0}{i}$ is an arc in $\widetilde{\mathcal{A}}^\text{path}(\alpha)$ if and only if it is an arc in $\mathcal{A}^\text{merge}(\mathbf{x})$.

For the forward direction, let $\arcc{a}{c_0}{i}$ be an arc in $\widetilde{\mathcal{A}}^\text{path}(\alpha)$. We use the maximal increasing paths arc diagram $\mathcal{A}^\text{path}(\alpha)$, to 
show that $(a,c_0)^i\in A_i(\mathbf{x})$. 
This is achieved by verifying Definition~\ref{definition_pairs}, which is equivalent to establishing the following properties:
\begin{enumerate}[label=(A\arabic*)]
    \item $\min B_{i -1}(a)=a$; \label{bijection_part_B_1}
    \item $\max B_{i-1}(a)<c_0$;\label{bijection_part_B_2}
    \item $\min \{e \in B_i(a) : \max B_{i-1}(a)<e\}=c_0$.\label{bijection_part_B_3}
\end{enumerate}

\textbf{\ref{bijection_part_B_1}}: 
Suppose towards a contradiction that $a$ is not minimal within its block in~$x_{i-1}$, and let $\widetilde{a}=\min B_{i -1}(a)<a$. By Proposition~\ref{arc_diagram_restriction}, $\widetilde{a}$ and~$a$ belong to the same connected component of $\mathcal{A}_{\leq i-1}^\text{path}(\alpha)$. Furthermore, Lemma~\ref{A_path_no_consecutive_arcs} shows that $\widetilde{\mathcal{A}}^\text{path}(\alpha)$ has no consecutive arcs.
Consequently, no arc terminates at $a$, and $a$ and $\widetilde{a}$ must be connected via a "zig-zag" configuration, as illustrated in \Cref{Fig_zigzag}. Let the maximal increasing path starting at $a^i$ end at $c>c_0$. Since the arc $\arcc{a}{c}{i}$ exists and all arcs are noncrossing by Lemma~\ref{A_path_nc}, then $a$ must be connected to $\widetilde{a}$ using an arc $\arcc{a}{d}{j}$ for some~$d>c$. However, by Lemma~\ref{A_path_increasing}, every arc starting at $a$ that lies above $\arcc{a}{c}{i}$ has a label of at least $i+1$, forcing $j\geq i+1$. This contradicts the assumption that~$a$ and~$\widetilde{a}$ are in the same connected component of $\mathcal{A}_{\leq i-1}^\text{path}(\alpha)$.
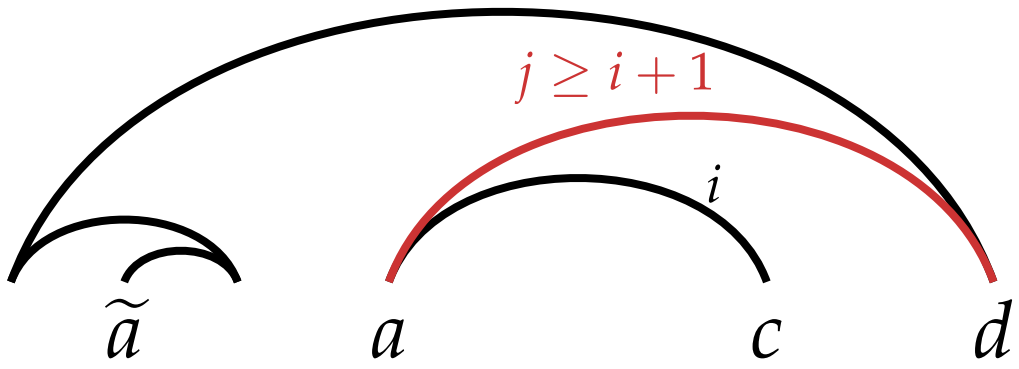
\begin{figure}[h]
   \begin{center}
    \definecolor{red}{rgb}{0.8, 0.2, 0.2}
\definecolor{col2}{rgb}{0.1, 0.6, 0.3}
\definecolor{col2}{named}{col2}
\definecolor{blue}{rgb}{0, 0.445, 0.695}

\begin{tikzpicture}[yscale=0.5, xscale=0.5]

\node[scale=1.5, anchor=base] at (0,0-1.0) {$a$};
\node[scale=1.5, anchor=base] at (5,0-1.0) {$c$};
\node[scale=1.5, anchor=base] at (8,0-1.0) {$d$};
\node[scale=1.5, anchor=base] at (-3.5,0-1.0) {$\widetilde{a}$};

        \draw[-, line width=1.5pt, black, shorten <=0pt, shorten >=0pt] (0,0) to[bend left=70] (5,0);
        \draw[-, line width=1.5pt, black, shorten <=0pt, shorten >=0pt] (-5,0) to[bend left=70] (8,0);
        \draw[-, line width=1.5pt, black, shorten <=0pt, shorten >=0pt] (-5,0) to[bend left=70] (-2,0);
        \draw[-, line width=1.5pt, black, shorten <=0pt, shorten >=0pt] (-2,0) to[bend right=70] (-3.5,0);
        \draw[-, line width=1.5pt, red, shorten <=0pt, shorten >=0pt] (0,0) to[bend left=70] (8,0);

        \node[color=black, scale=1] at (4.3,1.3) {$i$};
        \node[color=red, scale=1] at (3.0,2.7) {$j \geq i+1$};

    \end{tikzpicture}
    \end{center}
    \caption{Illustration for the proof of Proposition~\ref{bijection_part_B} \ref{bijection_part_B_1}. The elements $a$ and $\widetilde{a}$ must be connected via a "zig-zag" in $\mathcal{A}_{\leq i-1}^\text{path}(\alpha)$. But every arc starting at $a$ that lies above $\arcc{a}{c}{i}$ has label $j\geq i+1$.}
    \label{Fig_zigzag}
\end{figure}

\textbf{\ref{bijection_part_B_2}}: 
By Lemma~\ref{correspondence_arcs_mrp}, $c_0 \in [s]$ is the minimal element between $a$ and $c$ such that $\mathcal{A}^\text{path}(\alpha)$ contains an arc $\arcc{c_0}{c}{i_0}$ with label $i_0 \leq i$, as illustrated in \Cref{Fig_zigzag2}. 
By Proposition~\ref{arc_diagram_restriction}, every element of $B_{i-1}(a)$ must belong to the same connected component as $a$ in $\mathcal{A}_{\leq i-1}^\text{path}(\alpha)$. 
In particular, there exist a sequence of arcs of label at most $i-1$ connecting $a$ to any~$\widetilde{a} \in B_{i-1}(a)$. 
However, by Lemmas~\ref{A_path_no_consecutive_arcs} and~\ref{A_path_increasing}, every arc starting at $a$ whose label is at most $i-1$ must lie below the arc $\arcc{a}{c}{i}$. 
Consequently, the right endpoint of any such arc cannot exceed $c_0-1$; otherwise, a crossing or a pair of consecutive arcs would occur, contradicting Lemma~\ref{A_path_nc} or Lemma~\ref{A_path_no_consecutive_arcs}, respectively. 
Since $a$ and $\widetilde{a}$ must be connected via a noncrossing "zig-zag", no element of $B_{i-1}(a)$ can exceed $c_0-1$.
\begin{figure}[h]
   \begin{center}
    \scalebox{0.6}{%
    \begin{tikzpicture}[yscale=2, baseline=(current bounding box.center)]

\node[scale=1.8, anchor=base] at (0,-.3) {$a$};

\node[scale=1.8, anchor=base, orange] at (6,0-.3) {$c_0$};
\node[scale=1.8, anchor=base, black] at (3,0-.3) {$B_{i-1}(a)$};
\node[scale=1.8, anchor=base] at (12, -.3) {$c$};

        \draw[-, line width=2.5pt, black, shorten <=0pt, shorten >=0pt] (0,0) to[bend left=35] (12,0);
        \draw[-, line width=2.5pt, orange, shorten <=0pt, shorten >=0pt] (6,0) to[bend left=35] (12,0);
        \draw[-, line width=2.5pt, black, shorten <=0pt, shorten >=0pt] (9,0) to[bend left=35] (12,0);
        \draw[-, line width=2.5pt, orange, shorten <=0pt, shorten >=0pt] (11,0) to[bend left=35] (12,0);

        \draw[-, line width=2.5pt, black, shorten <=0pt, shorten >=0pt] (0,0) to[bend left=35] (5,0);
        \draw[-, line width=2.5pt, black, shorten <=0pt, shorten >=0pt] (1,0) to[bend left=35] (5,0);
        \draw[-, line width=2.5pt, black, shorten <=0pt, shorten >=0pt] (1,0) to[bend left=35] (4,0);
        \draw[-, line width=2.5pt, black, shorten <=0pt, shorten >=0pt] (2,0) to[bend left=35] (4,0);
        \draw[-, line width=2.5pt, black, shorten <=0pt, shorten >=0pt] (2,0) to[bend left=35] (3,0);

        \node[color=black, scale=1.5] at (5.5,2.3) {$i$};

        \node[color=orange, scale=1.5] at (7.5,1.1) {$i_0 \leq i$};
        \node[color=orange, scale=1.5] at (10.4,.2) {$\leq i$};

        \node[circle, fill=orange, inner sep=2pt] at (6,0) {};

    \end{tikzpicture}%
}


    \end{center}
    \caption{Illustration for the proof of Proposition~\ref{bijection_part_B} \ref{bijection_part_B_2}. The maximum of $B_{i-1}(a)$ cannot exceed $c_0-1$ in $\mathcal{A}^\text{path}(\alpha)$.}
    \label{Fig_zigzag2}
\end{figure}
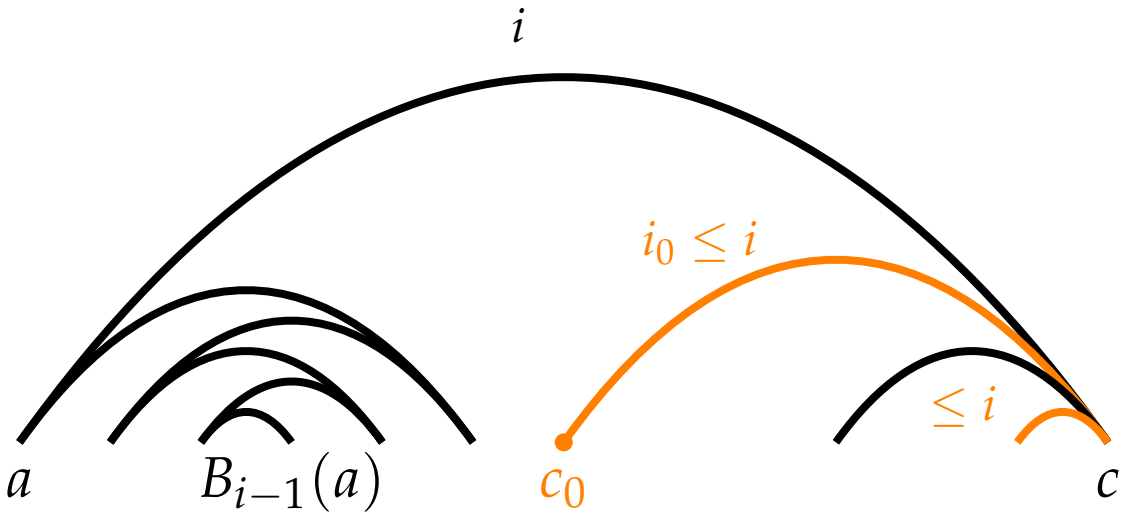

\textbf{\ref{bijection_part_B_3}}: 
Since the arcs $\arcc{a}{c}{i}$ and $\arcc{c_0}{c}{i_0}$ with $i_0\leq i$ exist in $\mathcal{A}^\text{path}(\alpha)$, the vertices $a$ and $c_0$ lie in the same connected component of $\mathcal{A}^\text{path}_{\leq i}(\alpha)$. Hence, Proposition~\ref{arc_diagram_restriction} implies that $c_0\in B_i(a)$. Finally, assume towards a contradiction that there exists an element $\widetilde{a} \in B_i(a)$, $\max B_{i-1}(a) < \widetilde{a}$ and $\widetilde{a}<c_0$.

Since each arc starting at $a$ below $\arcc{a}{c}{i}$ has label at most $i-1$ and there are no consecutive arcs (Lemma~\ref{A_path_no_consecutive_arcs}) nor crossings (Lemma~\ref{A_path_nc}), there is no arc between~$\widetilde{a}$ and an element in~$B_{i-1}(a)$.
Hence, the only way we can connect $\widetilde{a}$ to $a$, without producing crossings nor consecutive arcs, is through an element $\widetilde{a}' \leq \widetilde{a}$ connected to $c$ via an arc $\arcc{\widetilde{a}'}{c}{i'}$ with label $i' \leq i$.
But $\widetilde{a}<c_0$, contradicting that 
$c_0$ is the minimal element between $a$ and $c$ containing an arc $\arcc{c_0}{c}{i_0}$ with label $i_0 \leq i$.

We have shown that $(a,c_0)^i\in A_i(\mathbf{x})$. Therefore, if $\arcc{a}{c_0}{i}$ is an arc in $\widetilde{\mathcal{A}}^\text{path}(\alpha)$ then $\arcc{a}{c_0}{i}$ is an arc in $\mathcal{A}^\text{merge}(\mathbf{x})$, finishing the proof of the forward direction.

Conversely, we show that $\widetilde{\mathcal{A}}^\text{path}(\alpha)$ and $\mathcal{A}^\text{merge}(\mathbf{x})$ have the same number of arcs of each color $i$. Together with the forward direction, this establishes the backward direction.

The number of arcs of color $i$ in $\mathcal{A}^\text{merge}(\mathbf{x})$ is $|A_i(\mathbf{x})|$, which equals the difference between the numbers of blocks of $x_{i-1}$ and $x_i$. By Proposition~\ref{arc_diagram_restriction}, this is precisely the difference between the numbers of connected components of $\mathcal{A}^\text{path}_{\le i-1}(\alpha)$ and~$\mathcal{A}^\text{path}_{\le i}(\alpha)$.
By Lemma~\ref{A_path_forest}, the graph $\mathcal{A}^\text{path}_{\le i}(\alpha)$ is a forest. Consequently, adding the arcs of color $i$ to $\mathcal{A}^\text{path}_{\le i-1}(\alpha)$ decreases the number of connected components by one for each added arc. Thus, the number of arcs of color $i$ in $\mathcal{A}^\text{path}_{\le i}(\alpha)$ is equal to the difference between the numbers of connected components of $\mathcal{A}^\text{path}_{\le i-1}(\alpha)$ and $\mathcal{A}^\text{path}_{\le i}(\alpha)$.
Finally, by definition, the number of arcs of color $i$ is the same in $\mathcal{A}^\text{path}(\alpha)$ and $\widetilde{\mathcal{A}}^\text{path}(\alpha)$, since both equal the number of edges of color $i$ in $\alpha$. Hence, $\mathcal{A}^\text{merge}(\mathbf{x})$ and $\widetilde{\mathcal{A}}^\text{path}(\alpha)$ have the same number of arcs of color $i$, as desired.  
\end{proof}

\begin{proposition}\label{tau_theta_inverse}
    The maps $\tau$ and $\theta$ are mutual inverses:
    $$\tau \circ \theta = \textnormal{id}_\mathbf{x}, \qquad \qquad \theta \circ \tau = \textnormal{id}_\alpha,$$
    where $\textnormal{id}_\mathbf{x}$ is the identity map on the set of $k$-multichains of $s$-noncrossing partitions, and $\textnormal{id}_\alpha$ is the identity map on the set of $ks$-noncrossing partitions.
\end{proposition}

    \begin{proof}
    Let $\mathbf{x}_1$ be a $k$-multichain of $s$-noncrossing partitions, and set
$\alpha=\theta(\mathbf{x}_1)$ and $\mathbf{x}_2=\tau(\alpha)$. Then
    $$
    \mathcal{A}^\text{merge}(\mathbf{x}_2)
    \overset{\text{Prop.~\ref{bijection_part_B}}}{=} 
    \widetilde{\mathcal{A}}^\text{path}(\alpha) 
    \overset{\text{Prop.~\ref{bijection_part_A}}}{=} 
    \mathcal{A}^\text{merge}(\mathbf{x}_1)
    .
    $$ 
    By Corollary~\ref{restricted_paths_corollary}, it follows that $\mathbf{x}_2 = \mathbf{x}_1$, and hence $\tau \circ \theta = \textnormal{id}_\mathbf{x}$.
    
    Furthermore, let $\alpha_1$ be a $ks$-noncrossing partition, and set $\mathbf{x}=\tau(\alpha_1)$ and $\alpha_2=\theta(\mathbf{x})$. Then    
     $$
     \widetilde{\mathcal{A}}^\text{path}(\alpha_2) 
     \overset{\text{Prop.~\ref{bijection_part_A}}}{=} 
     \mathcal{A}^\text{merge}(\mathbf{x})
     \overset{\text{Prop.~\ref{bijection_part_B}}}{=}
     \widetilde{\mathcal{A}}^\text{path}(\alpha_1)
     .$$ 
    By Corollary~\ref{cor_alpha_restrictedArcDiagram}, it follows that $\alpha_2=\alpha_1$, and hence $\theta\circ\tau=\mathrm{id}_{\alpha}$.
    
    Therefore, $\tau$ and~$\theta$ are mutual inverses.
    \end{proof}
    
\begin{proof}[Proof of \Cref{first_maintheorem}]
    By Proposition~\ref{tau_theta_inverse}, the map $\theta$ is a bijection from the set of $k$-multichains of $s$-noncrossing partitions to the set of $ks$-noncrossing partitions, whose inverse  is the map $\tau$. Therefore, both sets have the same cardinality. 
\end{proof}

\section{M\"obius function of \texorpdfstring{$s$-}-noncrossing partitions}\label{section::moebius}
In this section, we prove \Cref{second_maintheorem}~\eqref{second_maintheorem1} by showing that the sum of the M\"obius function values $\mu(\hat{0}, \alpha)$ over all maximal $s$-noncrossing partitions $\alpha \in \mathbb{\hat{1}}$ equals the number of lattice paths weakly above $\nu^\downarrow \coloneqq E^{s_1-1}NE^{s_2} \dots NE^{s_n}$. To achieve this, we establish that $\NCs{s}$ is a graded poset and construct a surjective map from~$\nu^\downarrow$-Dyck paths to maximal $s$-noncrossing partitions.

\subsection{Appearance of classical noncrossing partitions}\label{sec::appearance_classical_nc}

For a finite poset $(P,\leq)$, a \defn{chain} in $P$ is a sequence $x_0<x_1<\dots<x_\ell$ of elements of $P$. Its \defn{length} is defined to be $\ell$. A chain is called \defn{maximal} if it is not properly contained in any other chain.
A poset $P$ is called \defn{graded} of \defn{rank} $r$ if all its maximal chains have the same length $r$. In this case, we write $\rank{P}=r$. Moreover, there is a unique \defn{rank function} $\operatorname{rank}:P\rightarrow\mathbb{N}$ satisfying $\rank{x}=0$ for every minimal element $x\in P$ and $\rank{y}=\rank{x}+1$ whenever $x\prec y$ (that is, whenever $y$ covers $x$). Equivalently, $\rank{x}$ is the length of any maximal chain ending at $x$.

\begin{theorem}[\cite{Kreweras1965}]\label{ncp_graded}
    The lattice of noncrossing partitions $\NC{n}$ is graded of rank $n-1$, with rank function 
    $\rank{x} = n - \text{(number of blocks in $x$})$ for $x \in \NC{n}$.
\end{theorem}

Recall that the \emph{Cartesian product} of two posets $P_1$ and $P_2$, denoted by $P_1 \times P_2$, is the poset on the set $P_1 \times P_2 = \{(x,y) \mid x \in P_1,\ y \in P_2\}$, equipped with the componentwise order defined by $(x_1,y_1) \leq (x_2,y_2) $ if and only if $ x_1 \leq_{P_1} x_2 \text{ and } y_1 \leq_{P_2} y_2$. More generally, the Cartesian product of $\ell$ posets $P_1,\ldots,P_\ell$ is denoted by~$\prod_{i=1}^{\ell} P_i=P_1\times \dots \times P_\ell$.

\begin{proposition}[\cite{Stanley2012}]\label{prod_graded}
Let $P_1, \dots, P_\ell$ be graded posets of ranks $r_1\dots,r_\ell$. Then their Cartesian product is a graded poset of rank $r_1+\dots+r_\ell$, and the rank of an element $(x_1, \dots, x_\ell)\in P_1 \times \cdots \times P_\ell$ is given by $$\rank{x_1, \dots, x_\ell} = \sum_{i=1}^\ell \rank{x_i}.$$
\end{proposition}

\begin{lemma}\label{lemma_classical_ncp}
    Let $\alpha \in \NCs{s}$ be an $s$-noncrossing partition with block sizes $b_1, \dots, b_\ell$.
    The subposet $\NCm{\leq \alpha}{s}$ induced by the elements below~$\alpha$ decomposes as a product of classical noncrossing partition lattices
    \begin{equation*}
        \NCm{\leq \alpha}{s} \cong \prod_{i=1}^{\ell} \NC{b_i}.
    \end{equation*}
    More precisely, a block of $\alpha$ of size $b_i$ corresponds to $\{1, \dots, b_i\}$, and each block of a partition $\beta \in \NCm{\leq \alpha}{s}$ corresponds to the respective subset of $\{1, \dots, b_i\}$.
\end{lemma}
\begin{proof}
    Since every element~$\beta \in \NCm{\leq \alpha}{s}$ refines $\alpha$, each block of $\beta$ is obtained by partitioning a block of $\alpha$ into smaller blocks in an $s$-noncrossing manner. 
    By the first column property~\eqref{first_column_property}, every non-minimal element of a block of $\alpha$ is a first column index of $[s]$.
     Moreover, splitting a block of $\alpha$ cannot introduce new non-minimal elements: every non-minimal element of a block in the resulting subpartition is already non-minimal in the original block. Hence, the first column property~\eqref{first_column_property} is inherited by every subpartition of $\alpha$. Consequently, for every subpartition of $\alpha$, the $s$-noncrossing condition is equivalent to the usual noncrossing condition. This proves the claim.
\end{proof}

Recall that a lower ideal of a poset $P$ is a subset $I\subseteq P$ that is downward closed: whenever $y\in I$ and $x\leq y$, we have $x\in I$. 

\begin{corollary}
    The poset $\NCs{s}$ of $s$-noncrossing partitions is a lower ideal in the classical lattice of noncrossing partitions $\NC{|s|}$.
\end{corollary}

\begin{proof}
    Every $s$-noncrossing partition is a classical noncrossing partition in $\NC{|s|}$, so we can think of $\NCs{s}$ as a subset of $\NC{|s|}$. Moreover, as discussed in the proof of Lemma~\ref{lemma_classical_ncp}, any partition $\beta$ refining an $s$-noncrossing partition $\alpha$ is $s$-noncrossing if and only if it is classically noncrossing, since it automatically inherits the first column property. Thus, every classical noncrossing partition below an element of~$\NCs{s}$ also belongs to $\NCs{s}$.
\end{proof}

\begin{corollary}\label{cor_Moebius}
     Let $\alpha \in \NCs{s}$ be an $s$-noncrossing partition with block sizes $b_1, \dots, b_\ell$. Then, the M\"obious function of $\alpha$ is
    \[
    \mu_{\NCs{s}}(\hat{0},\alpha)
    = (-1)^{|s|-\ell} \prod_{i=1}^{\ell} C_{b_i-1}.
    \]
\end{corollary}
\begin{proof}
    The formula follows directly from Lemma~\ref{lemma_classical_ncp}, using multiplicativity of the M\"obious function \cite{Stanley2012} and the formula to compute it for classical noncrossing partitions in Corollary~\ref{kreweras2}~\eqref{kreweras2_item1}.
\end{proof}

Note that an $s$-noncrossing partition is \defn{maximal} in $\NCs{s}$ if no distinct blocks can be merged to form another $s$-noncrossing partition.

\begin{proposition}\label{prop_sNC_graded}
    For a finite sequence of positive integers $s = (s_1,\dots, s_n)$, the poset of $s$-noncrossing partitions $\NCs{s}$ is graded of rank $n-1$, with rank function 
    $$\rank{\alpha}=|s| - (\text{number of blocks in $\alpha$}),$$ 
    for $\alpha\in \NCs{s}$. Furthermore:
   \begin{enumerate}
        \item It has a minimal element given by the partition $\hat{0}$ consisting of singleton blocks. \label{prop_min}
        \item All its maximal elements have exactly $|s|-n+1$ blocks. \label{prop_max} 
    \end{enumerate}    
\end{proposition}
\begin{proof}
    We start by proving properties \eqref{prop_min} and \eqref{prop_max}.
 
    \eqref{prop_min}: This follows directly from Definition~\ref{def_s_ncp}, since the partition $\hat{0}$ consisting of singleton blocks refines every $s$-noncrossing partition.

    \eqref{prop_max}: Let $\alpha$ be a maximal element of $\NCs{s}$, so that no two blocks of $\alpha$ can be merged without violating the $s$-noncrossing conditions.
    Let $f_1,\dots,f_n$ denote the first column indices of $[s]$, with $f_1=1$. By the first column property~\eqref{first_column_property}, each block of $\alpha$ contains at most one element of $[s]\setminus\{f_2,\dots,f_n\}$, and every such element must belong to some block. Hence, $\alpha$ has at least
    \[
    |[s]\setminus\{f_2,\dots,f_n\}|=|s|-n+1
    \]
    blocks.
    We now show that equality must hold. Suppose, to the contrary, that $\alpha$ has more than $|s|-n+1$ blocks. Then there must be a block $B\subseteq\{f_2,\dots,f_n\}$. However, such a block can be merged with another block without violating the $s$-noncrossing conditions, contradicting the maximality of $\alpha$.

    We now proceed to prove that $\NCs{s}$ is graded and to describe its rank function.

    Let $\alpha \in \NCs{s}$ be an $s$-noncrossing partition with block sizes $b_1, \dots, b_\ell$. We show that every maximal chain in $\NCm{\leq \alpha}{s}$ has the same length. 
    Indeed, by Lemma~\ref{lemma_classical_ncp}, $\NCm{\leq \alpha}{s}$ decomposes as a product of classical noncrossing partition lattices 
    $$\NCm{\leq \alpha}{s} \cong \prod_{i=1}^{\ell} \NC{b_i}.$$ 
    By Propostion~\ref{prod_graded}, $\NCm{\leq \alpha}{s}$ is a graded poset of rank 
    \[
        \sum_{i=1}^{\ell} (b_i - 1) = \left( \sum_{i=1}^{\ell} b_i \right) - \ell = |s| - (\text{number of blocks in $\alpha$}).
    \]    
    Therefore, every maximal chain ending at $\alpha$ has exactly this length, and so
    $$\rank{\alpha}=|s| - (\text{number of blocks in $\alpha$}).$$ 
    Combining this with property~\eqref{prop_max}, implies that $\NCs{s}$ is graded of rank $n-1$. 
\end{proof}

\begin{notation}\label{notation_NC_B}
Throughout the remainder of this paper, we denote by $\NC{B}$ the lattice of noncrossing partitions whose nodes are relabeled by a set $B$. In particular, for an~$s$-noncrossing partition $\alpha$ we have
\[
    \NCm{\leq \alpha}{s} = \prod_{B\in \alpha} \NC{B}
\]
where $B$ runs over the blocks of $\alpha$.
\end{notation}

\subsection{Description of the map \texorpdfstring{$\varphi$}-} \label{section_max_ncp}
\begin{figure}[htb]
       \begin{center}
    \begin{tikzpicture}[scale=0.5]
        \draw [color=gray, dotted, line width=1] (0,0)--(0,2)--(3,2);
        \draw [color=gray, dotted, line width=1] (0,1)--(2,1)--(2,2);
        \draw [color=gray, dotted, line width=1] (1,1)--(1,2);
         \draw [color=black, line width=2] (0,0)--(0,2)--(3,2);
        \node[scale=0.8, circle, draw] (n1) at (0,2.9) {\color{black}{$1$}};
        \node[scale=0.8, circle, draw] (n1) at (1,2.9) {\color{black}{$2$}};
        \node[scale=.9] (n1) at (2,2.9) {\color{black}{$3$}};
        \node[scale=0.8, circle, draw] (n1) at (3,2.9) {\color{black}{$4$}};
        \draw [color=black, line width=2] (0,3.4)--(0,4.3)--(1,4.3)--(1,3.4);
        \draw [color=black, line width=2] (1,4.3)--(3,4.3)--(3,3.4);    
        \node[scale=1] (n1) at (1.5,-1.3) {\color{black}{$a=(1,1)$}};
\end{tikzpicture}
\hspace{1cm}
\begin{tikzpicture}[scale=0.5]
        \draw [color=gray, dotted, line width=1] (0,0)--(0,2)--(3,2);
        \draw [color=gray, dotted, line width=1] (0,1)--(2,1)--(2,2);
        \draw [color=gray, dotted, line width=1] (1,1)--(1,2);
         \draw [color=black, line width=2] (0,0)--(0,1)--(1,1)--(1,2)--(3,2);    
        \node[scale=0.8, circle, draw] (n1) at (0,2.9) {\color{black}{$1$}};
        \node[scale=0.8, circle, draw] (n1) at (1,2.9) {\color{black}{$2$}};
        \node[scale=.9] (n1) at (2,2.9) {\color{black}{$3$}};
        \node[scale=0.8, circle, draw] (n1) at (3,2.9) {\color{black}{$4$}};
        \draw [color=black, line width=2] (0,3.4)--(0,4.3)--(1,4.3)--(1,3.4);
        \draw [color=black, line width=2] (1,4.3)--(3,4.3)--(3,3.4);
        \node[scale=1] (n1) at (1.5,-1.3) {\color{black}{$a=(1,2)$}};
\end{tikzpicture}
\hspace{1cm}
\begin{tikzpicture}[scale=0.5]
        \draw [color=gray, dotted, line width=1] (0,0)--(0,2)--(3,2);
        \draw [color=gray, dotted, line width=1] (0,1)--(2,1)--(2,2);
        \draw [color=gray, dotted, line width=1] (1,1)--(1,2);
         \draw [color=black, line width=2] (0,0)--(0,1)--(2,1)--(2,2)--(3,2);
        \node[scale=0.8, circle, draw] (n1) at (0,2.9) {\color{black}{$1$}};
        \node[scale=0.8, circle, draw] (n1) at (1,2.9) {\color{black}{$2$}};
            \node[scale=.9] (n1) at (2,2.9) {\color{black}{$3$}};
        \node[scale=0.8, circle, draw] (n1) at (3,2.9) {\color{black}{$4$}};
        \draw [color=black, line width=2] (0,3.4)--(0,4.3)--(1,4.3)--(1,3.4);
        \draw [color=black, line width=2] (2,3.4)--(2,4.3)--(3,4.3)--(3,3.4);
        \node[scale=1] (n1) at (1.5,-1.5) {\color{black}{$a=(1,3)$}};
\end{tikzpicture}
    \end{center}
    \caption{The map $\varphi$ applied to all $\nu^{\downarrow}$-paths for $s=(1,2,1)$.}
    \label{fig_map_varphi_121}
\end{figure}
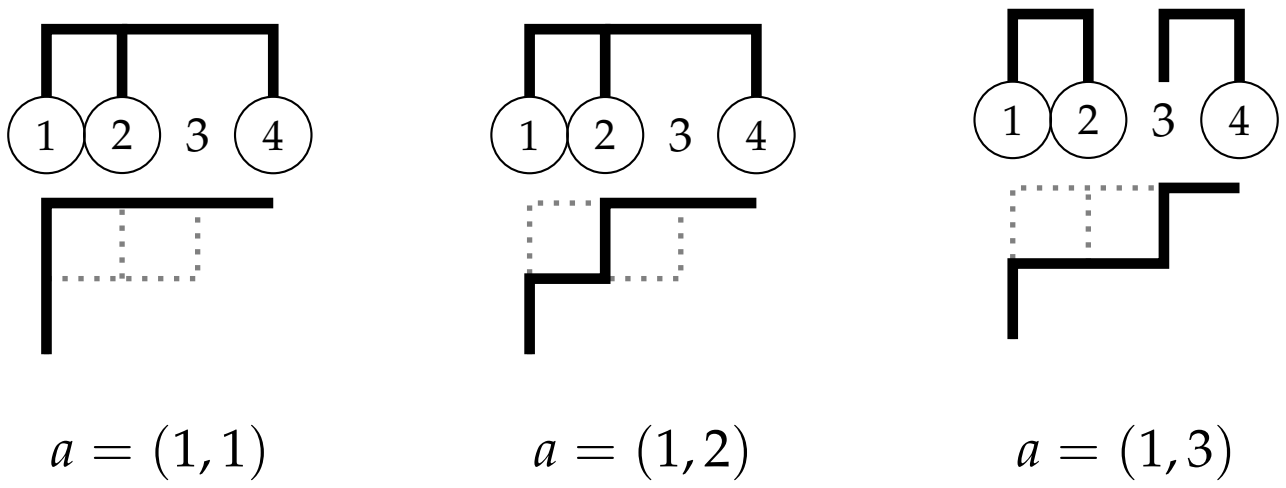

For $s=(s_1, \dots, s_n)$, consider the northeast paths 
\[
\nu = \nu(s) \coloneqq NE^{s_1} \dots NE^{s_n},
\qquad 
\nu^{\downarrow} = \nu^{\downarrow}(s) \coloneqq E^{s_1-1} \dots NE^{s_n}.
\]
Our next goal is to construct a surjective map
\[
    \varphi \colon \{\nu^\downarrow\text{-Dyck paths\}}
    \longrightarrow
    \{\text{maximal $s$-noncrossing partitions}\}
\]
such that, for every maximal $s$-noncrossing partition $\alpha$ with block sizes $b_1,\dots,b_r$, the fiber over $\alpha$ has cardinality
\begin{equation}\label{eq_fiber_size}
        |\varphi^{-1}(\alpha)|
    = \prod_{i=1}^{r} C_{b_i-1}.
\end{equation}
Summing these fiber cardinalities over all maximal $s$-noncrossing partitions will yield a proof for~\Cref{second_maintheorem}~\eqref{second_maintheorem1}.
An example of the map $\varphi$ applied to all $\nu^{\downarrow}$-Dyck paths for $s=(1,2,1)$ is illustrated in~\Cref{fig_map_varphi_121}.

\begin{figure}[h]
    \centering
    \includegraphics[width=.8\textwidth]{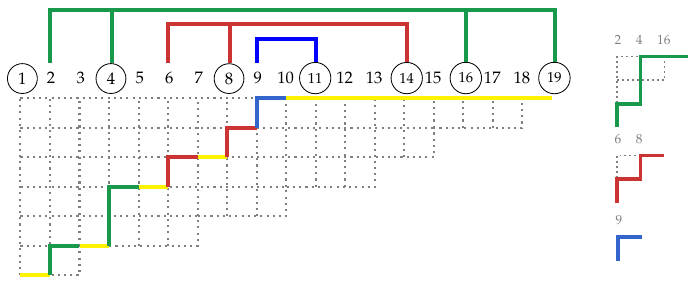} 
    \caption{Left: The maximal $s$-noncrossing partition $\varphi(a)$ for the $\nu^\downarrow$-Dyck path $a=(2,4,4,6,8,9)$, for $s=(3,4,3,3,2,3,1)$. Right: $\texttt{split}(a)$ into Dyck paths $a_{B_1}=(2,4,4)$, $a_{B_2}=(6,8)$, and $a_{B_3}=(9)$; $a_{B}=()$ is the empty Dyck path for the other blocks.}
    \label{Fig_split}
\end{figure}

The map $\varphi$ is defined as follows.
We enumerate the vertical lines of the Ferrers diagram above the path $\nu^\downarrow$ from left to right with the numbers $1,\dots,|s|$. Then we identify each $\nu^\downarrow$-Dyck path with a sequence $a=(a_1,\dots,a_{n-1})$, such that the $i$th north step appears in vertical line $a_i$.
To construct $\varphi(a)$, we begin with the partition into singleton blocks and, for $i = n-1, \dots, 1$, successively merge blocks according to the following rule. A first column index is called \defn{free} if it is the minimal element of its block. Then we merge the block containing $a_i$ with the block containing the smallest free first column index $c_i > a_i$. This is illustrated in~\Cref{Fig_split}.


\begin{example}\label{ex_map_varphi}
Let $s=(3,4,3,3,2,3,1)$ and $\nu^\downarrow=\nu^\downarrow(s)$. Consider the $\nu^\downarrow$-Dyck path encoded by
$a=(a_1,\dots,a_6)=(2,4,4,6,8,9)$, which is illustrated in~\Cref{Fig_split}.
To construct $\varphi(a)$, we proceed as follows. First, the index $a_6=9$ is merged with the smallest available free first column index $f>9$, namely $f=11$. Next, since $a_5=8$, the index~$8$ is merged with $14$. Then, the index $a_4=6$ is merged with the block containing~$8$, resulting in the block $\{6,8,14\}$. Finally, the remaining entries $a_3=4$, $a_2=4$, and $a_1=2$ give rise to the block $\{2,4,16,19\}$. The resulting partition is illustrated in~\Cref{Fig_split}.
\end{example}

We will now prove that the map $\varphi$ is well-defined and surjective, for which we use the following straight forward lemma.

\begin{lemma}\label{lem_nudown_paths}
    $a=(a_1,\dots,a_{n-1})$ is a $\nu^\downarrow$-Dyck path if and only if 
    \[
    a_i \leq s_1+\dots+s_i.
    \]
\end{lemma}

\begin{lemma}\label{lemma_varphi_welldefined}
    The map $\varphi$ is well-defined.
\end{lemma}

\begin{proof}
    We first show that the merging operation prescribed in the definition of $\varphi$ can always be carried out.
    Let $a=(a_1,\dots,a_{n-1})$ be a $\nu^\downarrow$-Dyck path. By Lemma~\ref{lem_nudown_paths} 
    \[
    a_i \leq s_1+\dots+s_i.
    \]
    Since the first column indices are those of the form $s_1+\dots+s_j+1$ for $j\leq n-1$ (or 1), then the number of first column indices bigger than $a_i$ is at least $n-i$.

    At the stage when $a_i$ is processed, exactly $n-1-i$
    first column indices have already been used in previous
    mergings. Hence, the number of free first column indices greater than
    $a_i$ is at least
    \[
        n-i-(n-1-i)=1.
    \]
    Since there is at least one available first column index greater than
    $a_i$, then the merging operation can always be performed.

    Furthermore, by construction, the resulting partition~$\varphi(a)$ is an $s$-noncrossing partition with precisely~$|s| - n + 1$ blocks. Thus, by Proposition~\ref{prop_sNC_graded}, $\varphi(a)$ is a maximal $s$-noncrossing partition.
\end{proof}

\begin{lemma}\label{lem_path_a_alpha}
    Let $\alpha$ be a maximal $s$-noncrossing partition, and let
    $a^\alpha=(a_1,\dots,a_{n-1})$ be the sequence of non-maximal
    elements of its blocks, listed in increasing order. Then
    $a^\alpha$ is a $\nu^\downarrow$-Dyck path.
\end{lemma}

\begin{proof}
    Let $\alpha$ be a maximal $s$-noncrossing partition with blocks
    $B_1,\dots,B_\ell$. Since $\alpha$ is maximal, we have
    $\ell=|s|-n+1$, and the set
    \[
        [s]\setminus\{\max B_1,\dots,\max B_\ell\}
    \]
    has $n-1$ elements. Listing these elements in increasing order
    gives $a^\alpha=(a_1,\dots,a_{n-1})$. 

    Since $\alpha$ is maximal, no first column index different than 1 can be  a minimal element of its block; otherwise, two
    blocks could be merged while preserving the $s$-noncrossing
    property. Hence, the non-minimal elements of the blocks of
    $\alpha$ are precisely
    \[
        f_1,\dots,f_{n-1},
        \qquad
        f_i=s_1+\dots+s_i+1.
    \]
    
    On the other hand, the entries $a_1,\dots,a_{n-1}$ are precisely
    the non-maximal elements of the blocks of $\alpha$. We can match
    each non-maximal element with the next element in its block.
    This gives a bijection between the non-maximal and non-minimal
    elements of the blocks. In particular, if $a_{i_j}$ is matched
    with $f_j$, then
    \[
        a_{i_j}<f_j.
    \]
    Consequently, for every $k\in[n-1]$, at least $k$ entries of
    $a$ are smaller than $f_k$. Since the entries of $a$ are
    increasing, this implies that $a_k<f_k$, or equivalently,
    \[
        a_k\leq f_k-1=s_1+\dots+s_k.
    \]
    Hence, $a$ is a $\nu^\downarrow$-Dyck path by
    Lemma~\ref{lem_nudown_paths}.
\end{proof}

\begin{lemma}\label{lemma_varphi_surjective}
    The map $\varphi$ is surjecitve. In particular, $\varphi(a^\alpha)=\alpha$.
\end{lemma}

\begin{proof}
    By definition, $a^\alpha=(a_1,\dots,a_{n-1})$ consists of the non-maximal elements of the blocks of $\alpha$. During the merging process defining the map $\varphi$, each $a_i$ is merged to the next element of its block in $\alpha$. Hence, $\varphi(a^\alpha)$ recovers $\alpha$.   
\end{proof}

\subsection{Description of the split map}
Our next purpose is to understand the cardinality of the fibers of the map $\varphi$, aiming to prove Equation~\eqref{eq_fiber_size}. For this we use a map that splits the $\nu^\downarrow$-Dyck paths in the preimage $\varphi^{-1}(\alpha)$ into a tuple of classical Dyck paths.   

\begin{definition}\label{def_split}
Let $a$ be a $\nu^\downarrow$-Dyck path and $\alpha=\varphi(a)$. We define 
\[
\texttt{split}(a)=(a_B)_{B\in \alpha}, 
\]
as the tuple indexed by the blocks $B$ of $\alpha$, where $a_B$ is the restriction of $a$ to the entries in $B$.  

\end{definition}

\begin{example}\label{ex_split}
    Following Example~\ref{ex_map_varphi} in~\Cref{Fig_split}, if $a=(2,4,4,6,8,9)$ then $\texttt{split}(a)=(a_B)_{B\in \alpha}$ where 
$a_{B_1}=(2,4,4)$ for block $B_1=\{2,4,16,19\}$, $a_{B_2}=(6,8)$ for block $B_2=\{6,8,14\}$, and $a_{B_3}=(9)$ for block $B_3=\{9,11\}$; $a_{B}=()$ is empty for all other (singleton) blocks.
\end{example}

\begin{lemma}\label{lem_split_injective}
    The map $\text{\normalfont\texttt{split}}$ is injective. 
\end{lemma}

\begin{proof}
    We can recover a $\nu^\downarrow$-Dyck path $a$ from its image $\texttt{split}(a)=(a_B)_{B\in \alpha}$ by concatenating the sequences $a_B$ and reordering the result in a weakly increasing order. Therefore, if $\texttt{split}(a)=\texttt{split}(a')$  then necessarily $a=a'$.
\end{proof}

\begin{lemma}\label{lem_length_aB}
    The sequence $a_B$ has length $|B|-1$. Moreover, $\max B$ does not appear among its entries.
\end{lemma}

\begin{proof}
By construction, each entry of $a_B$ corresponds to a merging within the block~$B$. Hence, the length of $a_B$ is equal to $|B|-1$.
Moreover, $\max B$ cannot appear as an entry of $a_B$, since this would require it to merge with an element outside~$B$.
\end{proof}

We identify each $a_B$ with a Dyck path of size $|B|-1$ as follows. Consider the Ferrers diagram above the staircase $(NE)^{|B|-1}$, and label its vertical lines with the elements of $B\setminus\{\max B\}$ in increasing order. The Dyck path associated to $a_B=(a^B_1,\dots,a^B_{|B|-1})$ is the unique path whose $i$th north step lies in the vertical line labeled $a^B_i$. We will prove that this is indeed a Dyck path in Lemma~\ref{lem_split_Dyck_paths}. 

\begin{example}
The Dyck paths associated to the three sequences $a_{B_1}=(2,4,4)$ with $B_1=\{2,4,16,19\}$, $a_{B_2}=(6,8)$ with $B_2=\{6,8,14\}$, and $a_{B_3}=(9)$ with $B_3=\{9,11\}$ from Example~\ref{ex_split} are shown on the right of~\Cref{Fig_split}.    
\end{example}

For convenience, we denote by
\defn{$\Dyck{B\setminus \{\max B\}}$}
the set of Dyck paths of size $|B|-1$ whose vertical lines are labeled by the elements of $B\setminus\{\max B\}$. If $|B|=1$, that is, if $B$ is a singleton block, then $\Dyck{B\setminus \{\max B\}}$ consists of a unique ``empty'' Dyck path, consisting of a single point.

\begin{lemma}\label{lem_split_Dyck_paths}
Let $a$ be a $\nu^\downarrow$-Dyck path, let $\alpha=\varphi(a)$, and let $\text{\normalfont\texttt{split}}(a)=(a_B)_{B\in\alpha}$. Then, for each block $B\in\alpha$, the sequence $a_B$ defines a Dyck path in $\Dyck{B\setminus\{\max B\}}$.
\end{lemma}

\begin{proof}
Let $B=\{i_1,\dots,i_b\}$ be a block of $\alpha$, with its elements ordered increasingly, $i_1<\dots<i_b$, and let $a_B=(a^B_1,\dots,a^B_{b-1})$.

By Lemma~\ref{lem_length_aB}, the sequence $a_B$ has length $|B|-1=b-1$, and $\max B$ does not appear among its entries. These are two necessary conditions for $a_B$ to define a Dyck path in $\Dyck{B\setminus\{\max B\}}$. It therefore remains to show that
\[
a^B_j\leq i_j, \qquad \text{for all } j\in[b-1].
\]
Suppose, for a contradiction, that $a^B_j>i_j$. Then at least $b-j$ entries of $a_B$ are greater than $i_j$, while exactly $b-j$ elements of $B$ are greater than $i_j$. By construction of $\varphi$, each entry of $a_B$ greater than $i_j$ must merge with a free first column index that is larger than itself and belongs to $B$, since $\varphi(a)=\alpha$. However, the counting argument above forces at least one entry $a^B_\ell$, with $\ell\geq j$, to merge with an element larger than $\max B$, a contradiction.
\end{proof}

By the previous lemma, we can regard $\texttt{split}(a)=(a_B)_{B\in\varphi(a)}$ as a map
\begin{equation}\label{eq_map_split}
\texttt{split}: \{\nu^\downarrow\text{-Dyck paths}\}
\longrightarrow
\prod_{B\in\varphi(a)} \Dyck{B\setminus\{\max B\}}.
\end{equation}
Note that the codomain depends on the image $\alpha=\varphi(a)$.

\begin{proposition}\label{prop_split_bijection}
    For each maximal $s$-noncrossing partition $\alpha$, the restriction of $\text{\normalfont\texttt{split}}$ to the preimage $\varphi^{-1}(\alpha)$ defines a bijection
    \[
    \text{\normalfont\texttt{split}}: \varphi^{-1}(\alpha)
    \longrightarrow
    \prod_{B\in\alpha}\Dyck{B\setminus\{\max B\}}.
    \]
\end{proposition}
\begin{proof}
The map is well defined by Lemma~\ref{lem_split_Dyck_paths} and injective by Lemma~\ref{lem_split_injective}. It therefore remains to prove surjectivity.

Consider the $\nu^\downarrow$-Dyck path $a^\alpha$ from Lemma~\ref{lem_path_a_alpha}, given by the sequence of non-maximal elements of the blocks of $\alpha$. By Lemma~\ref{lemma_varphi_surjective}, we know that $a^\alpha\in\varphi^{-1}(\alpha)$. Moreover, if $\texttt{split}(a^\alpha)=(a^\alpha_B)_{B\in\alpha}$, then each component $a^\alpha_B$ consists of all elements of $B\setminus\{\max B\}$, listed in increasing order. Thus, $a^\alpha_B$ defines the staircase Dyck path~$(NE)^{|B|-1}$.

Now let $(a_B)_{B\in\alpha}$ be an arbitrary element of $\prod_{B\in\alpha}\Dyck{B\setminus\{\max B\}}$. Since each $a_B$ is a Dyck path weakly above the staircase Dyck path of size $|B|-1$, we have
\[
a_B\leq a^\alpha_B
\]
in component-wise order; that is, the $i$th entry of $a_B$ is less than or equal to the $i$th entry of $a^\alpha_B$ for every $i$.

Let $a$ be the sequence obtained by concatenating the sequences $(a_B)_{B\in\alpha}$ and rearranging all entries in weakly increasing order. Since $a_B\leq a^\alpha_B$ component-wise for every $B\in\alpha$, we also have
\[
a\leq a^\alpha
\]
in component-wise order. Indeed, for every $k$, the $k$th smallest entry of $a^\alpha$ is greater than or equal to the $k$th smallest entry of $a$. Consequently, the path corresponding to $a$ lies weakly above the path corresponding to $a^\alpha$. Since $a^\alpha$ is a $\nu^\downarrow$-Dyck path, it follows that $a$ is also a $\nu^\downarrow$-Dyck path.

It remains to show that $\varphi(a)=\alpha$. Indeed, once this is established, the construction of $a$ immediately gives $\texttt{split}(a)=(a_B)_{B\in\alpha}$, proving surjectivity.

To show that $\varphi(a)=\alpha$, we construct a sequence of local transformations from $a^\alpha$ to $a$, each of which preserves the image under $\varphi$.

Let $B=\{i_1,\dots,i_b\}$ be a block of $\alpha$, with $i_1<\dots<i_b$. Suppose that a Dyck path $a_B\in\Dyck{B\setminus\{\max B\}}$ contains two consecutive entries of the form $i_k,i_{k+1}$, where $i_k$ and $i_{k+1}$ are consecutive elements of $B$. We can then apply the local move $a_B\rightarrow a_B'$, where $a_B'$ is obtained from $a_B$ by replacing the first occurrence of $i_{k+1}$ with $i_k$; in other words,
\[
a_B=(\dots,i_k,i_{k+1},\dots)
\quad\longrightarrow\quad
a_B'=(\dots,i_k,i_k,\dots).
\]
Starting from the staircase Dyck path $a^\alpha_B$, which contains each element of $B\setminus\{\max B\}$ exactly once, we can reach any Dyck path in $\Dyck{B\setminus\{\max B\}}$ by a sequence of these local moves. Consequently, starting from the tuple $(a^\alpha_B)_{B\in\alpha}$, we can reach any tuple in $\prod_{B\in\alpha}\Dyck{B\setminus\{\max B\}}$ by a sequence of local moves, applied independently to the components.

We now show that each local move preserves the image under $\varphi$. Let $a$ be the sequence obtained by concatenating the components of a tuple $(a_B)_{B\in\alpha}$ and rearranging all entries in weakly increasing order. Let $a'$ be the sequence obtained in the same way after applying a local move to one component, replacing the consecutive entries $i_k,i_{k+1}$ by $i_k,i_k$. We claim that
\[
\varphi(a')=\varphi(a).
\]

To see this, consider the merging processes defining $\varphi(a)$ and $\varphi(a')$. In the former, the relevant entries are processed in the order
\[
i_{k+1},\quad i,\quad i_k,
\]
where $i$ ranges over the entries strictly between $i_k$ and $i_{k+1}$. In the latter, the corresponding entries are processed in the order
\[
i,\quad i_k,\quad i_k.
\]
The crucial observation is that the merging steps associated with the entries strictly between $i_k$ and $i_{k+1}$ use all first column indices strictly between $i_k$ and $i_{k+1}$, and no others. Indeed, if some first column index strictly between $i_k$ and $i_{k+1}$ were not used, then $i_k$ would have to merge with an element strictly between $i_k$ and~$i_{k+1}$, contradicting the fact that $i_k$ and $i_{k+1}$ are consecutive elements of the block $B$ of~$\alpha$. On the other hand, if a first column index greater than $i_{k+1}$ were used, the corresponding block would necessarily cross $B$.

It follows that the two merging processes under $\varphi$ produce the same result: merging along $i_{k+1}$ and then $i_k$ in the first process has the same effect as merging along $i_k$ twice in the second. This proves that $\varphi(a')=\varphi(a)$, as claimed (see Figure~\ref{fig_local_move_varphi_invariance}).
\begin{figure}[htb]    
\centering
    \captionsetup[subfigure]{
        justification=centering,
        font=small,
        skip=4pt
    }
    \definecolor{red}{rgb}{0.8, 0.2, 0.2}
\definecolor{col2}{rgb}{0.1, 0.6, 0.3}
\definecolor{col2}{named}{col2}
\definecolor{blue}{rgb}{0, 0.445, 0.695}
\begin{subfigure}[t]{0.48\textwidth}
        \centering
        \begin{tikzpicture}[scale=0.4]
            \draw[col2, line width=2pt]
                (0,3.2)--(0,4.3)--(6,4.3)--(6,3.2);

            \draw[col2, dotted, line width=1pt]
                (-2,3.2)--(-2,4.3)--(0,4.3);
            \draw[col2, dotted, line width=1pt]
                (6,4.3)--(10,4.3);
            \draw[col2, dotted, line width=1pt]
                (8,4.3)--(8,3.2);
            \draw[col2, dotted, line width=1pt]
                (10,4.3)--(10,3.2);

            \node[below, text=col2] at (0,3) {$i_k$};
            \node[below, text=col2] at (6,3) {$i_{k+1}$};
            \node[above, text=col2, scale=1.5] at (-2,4.5) {$B$};

            \draw[gray, ->, line width=1pt]
                (0,4.3)--(0,5)--(5.7,5);
            \draw[gray, ->, line width=1pt]
                (6,4.3)--(6,5)--(8,5);

            \draw[red, line width=1pt] (1,3) rectangle (5,4);
        \end{tikzpicture}
        \caption{Local structure of $\varphi(a)$.}
        \label{fig:phi-a}
    \end{subfigure}
    \hfill
    \begin{subfigure}[t]{0.48\textwidth}
        \centering
        \begin{tikzpicture}[scale=0.4]
            \draw[col2, line width=2pt]
                (0,3.2)--(0,4.3)--(6,4.3)--(6,3.2);

            \draw[col2, dotted, line width=1pt]
                (-2,3.2)--(-2,4.3)--(0,4.3);
            \draw[col2, dotted, line width=1pt]
                (6,4.3)--(10,4.3);
            \draw[col2, dotted, line width=1pt]
                (8,4.3)--(8,3.2);
            \draw[col2, dotted, line width=1pt]
                (10,4.3)--(10,3.2);

            \node[below, text=col2] at (0,3) {$i_k$};
            \node[below, text=col2] at (6,3) {$i_{k+1}$};
            \node[above, text=col2, scale=1.5] at (-2,4.5) {$B$};

            \draw[gray, ->, line width=1pt]
                (0,4.3)--(0,5)--(6,5);
            
            \draw[gray, ->, line width=1pt]                (0,5.1)--(0,5.6)--(8,5.6);

            \draw[red, line width=1pt] (1,3) rectangle (5,4);
        \end{tikzpicture}
        \caption{Local structure of $\varphi(a')$.}
        \label{fig:phi-a-prime}
    \end{subfigure}

    \vspace{1cm}

    \begin{subfigure}[t]{0.48\textwidth}
        \centering
        \begin{tikzpicture}[scale=0.4]
            \fill[
                pattern={Lines[angle=-45, distance=6pt]},
                pattern color=red
            ] (1,-4) rectangle (5,-2);

            \draw[col2, line width=2pt] (0,-5)--(0,-4);
            \draw[col2, dotted, line width=1pt] (0,-4)--(1,-4);

            \draw[red, line width=1pt] (1,-4) rectangle (5,-2);

            \draw[gray, dotted, line width=1pt] (5,-2)--(6,-2);
            \draw[col2, line width=2pt] (6,-2)--(6,-1);
        \end{tikzpicture}
        \caption{Local structure of $a$.}
        \label{fig:a}
    \end{subfigure}
    \hfill
    \begin{subfigure}[t]{0.48\textwidth}
        \centering
        \begin{tikzpicture}[scale=0.4]
            \fill[
                pattern={Lines[angle=-45, distance=6pt]},
                pattern color=red
            ] (1,-3) rectangle (5,-1);

            \draw[col2, line width=2pt] (0,-5)--(0,-4.1);
            \draw[col2, line width=2pt] (0,-3.9)--(0,-3);

            \draw[col2, dotted, line width=1pt] (0,-3)--(1,-3);
            \draw[red, line width=1pt] (1,-3) rectangle (5,-1);
            \draw[gray, dotted, line width=1pt] (5,-1)--(6,-1);
        \end{tikzpicture}
        \caption{Local structure of $a'$.}
        \label{fig:a-prime}
    \end{subfigure}   
    \caption{The invariance of $\varphi$ under a local move in the proof of Proposition~\ref{prop_split_bijection}}
    \label{fig_local_move_varphi_invariance}
\end{figure}
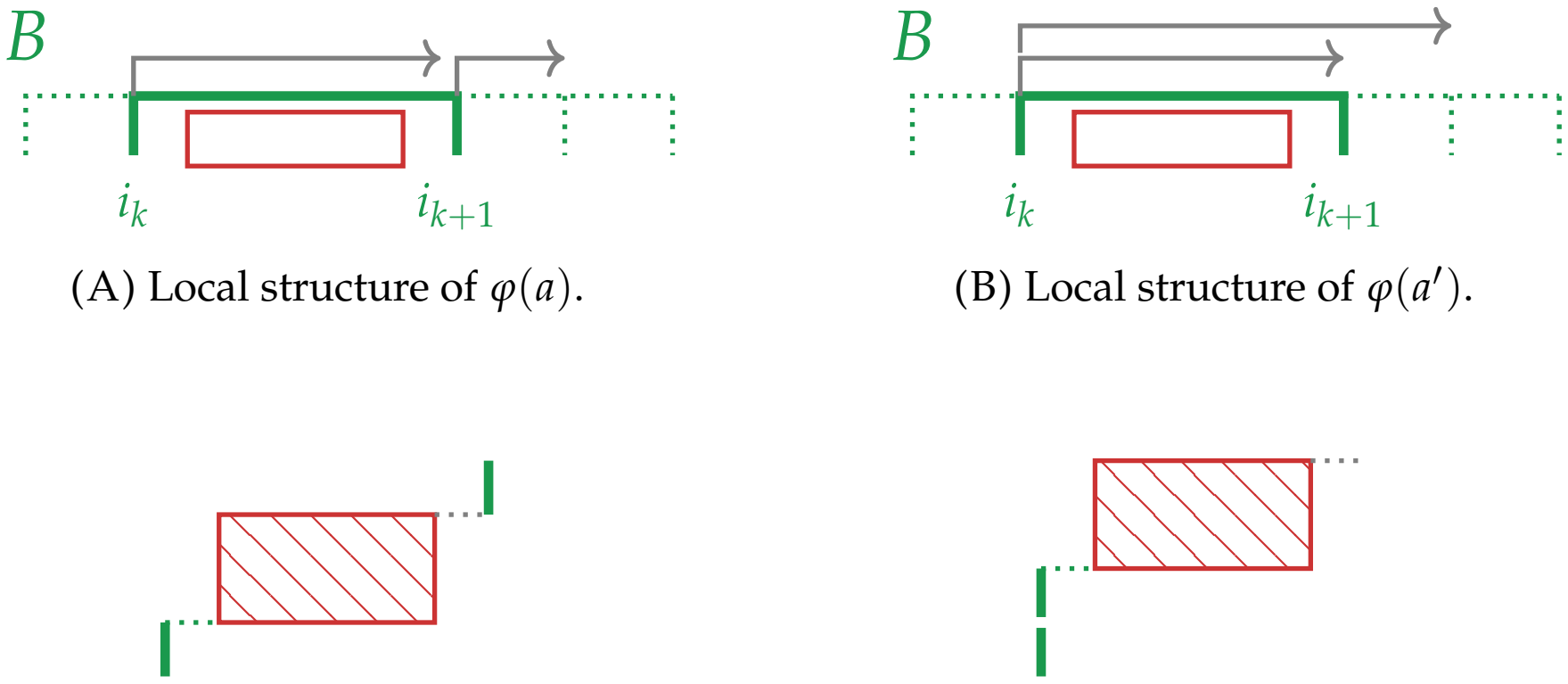

Since every tuple $(a_B)_{B\in\alpha}$ can be obtained from $(a^\alpha_B)_{B\in\alpha}$ by a sequence of these local moves, and each move preserves the image under $\varphi$, we conclude that
\[
\varphi(a)=\varphi(a^\alpha)=\alpha.
\]
Hence, $\texttt{split}(a)=(a_B)_{B\in\alpha}$. This completes the proof of surjectivity.
\end{proof}

\begin{corollary}\label{cor_fibers_cardinality}
    Let $\alpha$ be a maximal $s$-noncrossing partition with block sizes $b_1,\dots,b_\ell$. Then
    \[
    |\varphi^{-1}(\alpha)|
    = \prod_{i=1}^{\ell} C_{b_i-1}.
    \]
\end{corollary}

\begin{proof}
By Proposition~\ref{prop_split_bijection}, the fiber $\varphi^{-1}(\alpha)$ is in bijection with the Cartesian product of the sets of Dyck paths of sizes $b_1-1,\dots,b_\ell-1$. Since the number of Dyck paths of size $b_i-1$ is the Catalan number $C_{b_i-1}$, the result follows.
\end{proof}

\subsection{Proof of \texorpdfstring{\Cref{second_maintheorem}~\eqref{second_maintheorem1}}{secondmaintheorem}}

We are now ready to compute the sum of the M\"obius function over the maximal elements of the poset of $s$-noncrossing partitions.
Let $\alpha\in\NCs{s}$ be a maximal $s$-noncrossing partition with block sizes $b_1,\dots,b_\ell$. By Proposition~\ref{prop_sNC_graded}, we have $\ell=|s|-n+1$. Moreover, by Corollaries~\ref{cor_Moebius} and~\ref{cor_fibers_cardinality}, its M\"obius function is given by
\[
\mu_{\NCs{s}}(\hat{0},\alpha)
= (-1)^{n-1}\prod_{i=1}^{\ell} C_{b_i-1}
= (-1)^{n-1}|\varphi^{-1}(\alpha)|.
\]
Summing over all maximal $s$-noncrossing partitions, we obtain
\[
\sum_{\alpha\in\mathbb{\hat 1}}
\mu_{\NCs{s}}(\hat{0},\alpha)
=
(-1)^{n-1}\sum_{\alpha\in\mathbb{\hat 1}}
|\varphi^{-1}(\alpha)|
=
(-1)^{n-1}\cdot
\#\{\nu^\downarrow\text{-Dyck paths}\},
\]
where the last equality follows from the fact that the fibers of $\varphi$ partition the set of $\nu^\downarrow$-Dyck paths. This completes the proof.
    
\subsection{Geometric Interpretation}\label{section::geometric_interpretation}
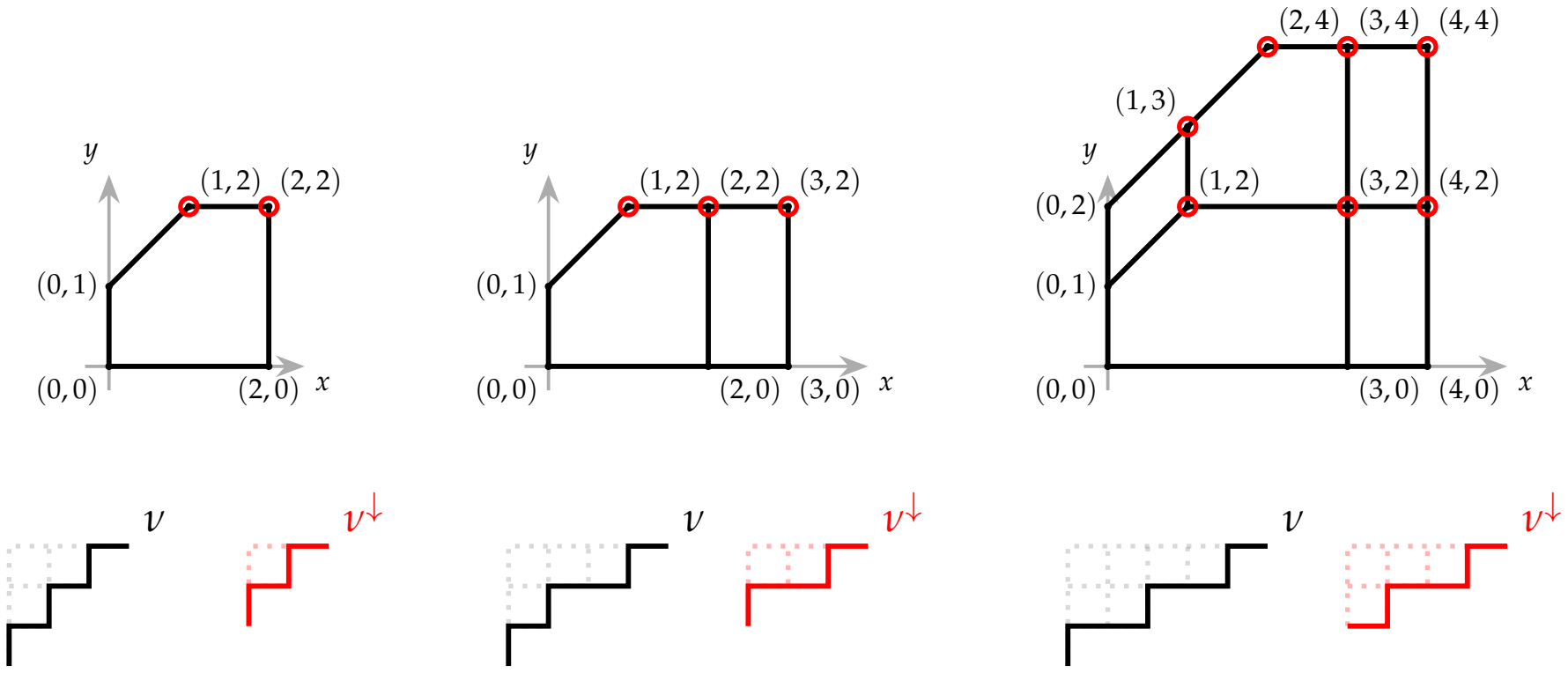
\begin{figure}[h!]
    \centering
    \begin{tikzpicture}[scale=1.5, >=Stealth]

    \begin{scope}[yshift=0cm, xshift=0cm,  scale=0.4, transform shape]
    \draw[->, gray!65, line width=0.7pt]
        (-0.3,0) -- (2.45,0) node[below right, black] {$x$};
    \draw[->, gray!65, line width=0.7pt] (0,-0.3) -- (0,2.4) node[above left, black] {$y$};

    \draw[black, line width=1.1pt]
        (0,0) -- (2,0) -- (2,2) -- (1,2) -- (0,1) -- cycle;

    \foreach \p in {(0,0),(2,0),(2,2),(1,2),(0,1)}
        \fill[black] \p circle (1.3pt);

    \node[below left]  at (0,0) {$ (0,0) $};
    \node[below]       at (2,0) {$ (2,0) $};
    \node[above right] at (2,2) {$ (2,2) $};
    \node[above right]       at (1,2) {$ (1,2) $};
    \node[left]        at (0,1) {$ (0,1) $};
    \draw[red, line width=1pt] (1,2) circle (3pt);
\draw[red, line width=1pt] (2,2) circle (3pt);
\end{scope}

\begin{scope}[yshift=0cm, xshift=2.2cm,  scale=0.4, transform shape]
    \draw[->, gray!65, line width=0.7pt]
        (-0.3,0) -- (4,0) node[below right, black] {$x$};
    \draw[->, gray!65, line width=0.7pt]
        (0,-0.3) -- (0,2.4) node[above left, black] {$y$};

    \draw[black, line width=1.1pt]        (0,0) -- (2,0) -- (2,2) -- (1,2) -- (0,1) -- cycle;
    \draw[black, line width=1.1pt]       (2,0) -- (3,0) -- (3,2) -- (2,2);

    \foreach \p in {(0,0),(2,0),(2,2),(1,2),(0,1),(3,0),(3,2)}
        \fill[black] \p circle (1.3pt);

    \node[below left]  at (0,0) {$ (0,0) $};
    \node[below right]       at (2,0) {$ (2,0) $};
    \node[above right] at (2,2) {$ (2,2) $};
    \node[above right]       at (1,2) {$ (1,2) $};
    \node[left]        at (0,1) {$ (0,1) $};
    \node[below right] at (3,0) {$ (3,0) $};
    \node[above right] at (3,2) {$ (3,2) $};
    
    \draw[red, line width=1pt] (1,2) circle (3pt);
    \draw[red, line width=1pt] (2,2) circle (3pt);
    \draw[red, line width=1pt] (3,2) circle (3pt);
\end{scope}

\begin{scope}[yshift=0cm, xshift=5cm,  scale=0.4, transform shape]
    \draw[->, gray!65, line width=0.7pt]
        (-0.3,0) -- (5,0) node[below right, black] {$x$};
    \draw[->, gray!65, line width=0.7pt]
        (0,-0.3) -- (0,2.4) node[above left, black] {$y$};

    \draw[black, line width=1.1pt] (0,0) -- (4,0) -- (4,4) -- (2,4) -- (0,2) -- cycle;
    \draw[black, line width=1.1pt] (3,0) -- (3,4);
    \draw[black, line width=1.1pt] (0,1) -- (1,2)--(4,2);
    \draw[black, line width=1.1pt] (1,2) -- (1,3);

    \foreach \p in {(0,0),(3,0),(4,0),(0,1),(0,2),(3,2),(4,2),(1,2),(1,3),(2,4),(3,4),(4,4)}
        \fill[black] \p circle (1.3pt);

    \node[below left]  at (0,0) {$ (0,0) $};
    \node[below right]       at (3,0) {$ (3,0) $};
    \node[below right] at (4,0) {$ (4,0) $};
    \node[left]        at (0,1) {$ (0,1) $};
    \node[left]        at (0,2) {$ (0,2) $};
    \node[above right]       at (1,2) {$ (1,2) $};
    \node[above right]  at (3,2) {$ (3,2) $};
    \node[above right]       at (4,2) {$ (4,2) $};
    \node[above left]        at (1,3) {$ (1,3) $};
    \node[above right]       at (2,4) {$ (2,4) $};
    \node[above right]  at (3,4) {$ (3,4) $};
    \node[above right] at (4,4) {$ (4,4) $};
    
    \draw[red, line width=1pt] (1,2) circle (3pt);
    \draw[red, line width=1pt] (3,2) circle (3pt);
    \draw[red, line width=1pt] (4,2) circle (3pt);
    \draw[red, line width=1pt] (4,4) circle (3pt);
    \draw[red, line width=1pt] (3,4) circle (3pt);
    \draw[red, line width=1pt] (2,4) circle (3pt);
    \draw[red, line width=1pt] (1,3) circle (3pt);

\end{scope}

    \begin{scope}[yshift=-1.5cm, xshift=-.5cm, scale=0.2, transform shape]
    \draw[color=gray, dotted, line width=1pt, opacity=0.3] (0,0) -- (0,3)--(3,3);
    \draw[color=gray, dotted, line width=1pt, opacity=0.3] (0,1)--(1,1) -- (1,3);
    \draw[color=gray, dotted, line width=1pt, opacity=0.3] (0,2)--(2,2) -- (2,3);
    \draw[black, line width=1.1pt](0,0) -- (0,1) -- (1,1) -- (1,2) -- (2,2) -- (2,3)--(3,3);
    \node[above right, scale=3]  at (3,3) {$\nu$};
    \end{scope}

    \begin{scope}[yshift=-1.5cm, xshift=.5cm,  scale=0.2, transform shape]
    \draw[color=red, dotted, line width=1pt, opacity=0.3] (1,1) -- (1,3)--(2,3);
    \draw[color=red, dotted, line width=1pt, opacity=0.3] (1,2)--(2,2) -- (2,3);
    \draw[red, line width=1.1pt](1,1) -- (1,2) -- (2,2) -- (2,3)--(3,3);
    \node[above right, red, scale=3]  at (3,3) {$\nu^\downarrow$};
    \end{scope}

    \begin{scope}[yshift=-1.5cm, xshift=2cm,  scale=0.2, transform shape]
    \draw[color=gray, dotted, line width=1pt, opacity=0.3] (0,0) -- (0,3)--(3,3);
    \draw[color=gray, dotted, line width=1pt, opacity=0.3] (0,1)--(1,1) -- (1,3);
    \draw[color=gray, dotted, line width=1pt, opacity=0.3] (0,2)--(2,2) -- (2,3);
    \draw[black, line width=1.1pt](0,0) -- (0,1) -- (1,1) -- (1,2) -- (3,2) -- (3,3)--(4,3);
    \node[above right, scale=3]  at (4,3) {$\nu$};
    \end{scope}

    \begin{scope}[yshift=-1.5cm, xshift=3cm,  scale=0.2, transform shape]
    \draw[color=red, dotted, line width=1pt, opacity=0.3] (1,1) -- (1,3)--(3,3);
    \draw[color=red, dotted, line width=1pt, opacity=0.3] (1,2)--(2,2) -- (2,3);
    \draw[red, line width=1.1pt](1,1) -- (1,2) -- (3,2) -- (3,3)--(4,3);
    \node[above right, red, scale=3]  at (4,3) {$\nu^\downarrow$};
    \end{scope}

    \begin{scope}[yshift=-1.5cm, xshift=5cm,  scale=0.2, transform shape]
    \draw[color=gray, dotted, line width=1pt, opacity=0.3] (0,1) -- (0,3);
    \draw[color=gray, dotted, line width=1pt, opacity=0.3] (-1,0)--(-1,3) -- (3,3);
    \draw[color=gray, dotted, line width=1pt, opacity=0.3] (-1,1)--(1,1) -- (1,3);
    \draw[color=gray, dotted, line width=1pt, opacity=0.3] (-1,2)--(2,2) -- (2,3);
    \draw[black, line width=1.1pt] (-1,0)--(-1,1) -- (0,1) -- (1,1) -- (1,2) -- (3,2) -- (3,3)--(4,3);
    \node[above right, scale=3]  at (4,3) {$\nu$};
    \end{scope}

    \begin{scope}[yshift=-1.5cm, xshift=6.2cm,  scale=0.2, transform shape]
    \draw[color=red, dotted, line width=1pt, opacity=0.3] (1,1) -- (1,3);
    \draw[color=red, dotted, line width=1pt, opacity=0.3] (0,2) -- (1,2);
    \draw[color=red, dotted, line width=1pt, opacity=0.3] (0,1) -- (0,3)--(3,3);
    \draw[color=red, dotted, line width=1pt, opacity=0.3] (1,2)--(2,2) -- (2,3);
    \draw[red, line width=1.1pt](0,1)--(1,1) -- (1,2) -- (3,2) -- (3,3)--(4,3);
    \node[above right, red, scale=3]  at (4,3) {$\nu^\downarrow$};
    \end{scope}

\end{tikzpicture}   
    \caption{Geometric intuition behind the number of $\nu^\downarrow$-Dyck paths in the $\nu$-associahedron for $\nu=(NE)^3$ (left), $\nu=NENEENE$ (middle), and $\nu=NEENEENE$ (right).}
    \label{Fig_Fig_positive_points}
\end{figure}

\begin{figure}[h!]
    \centering
    \includegraphics[width=1\textwidth]{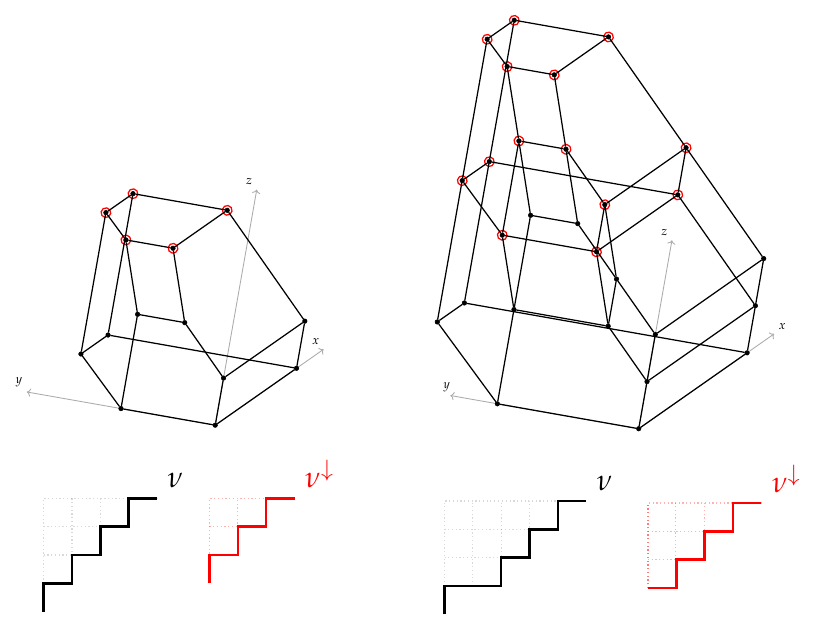} 
    \caption{Geometric intuition behind the number of $\nu^\downarrow$-Dyck paths in the $\nu$-associahedron for $\nu=(NE)^4$ (left), and $\nu=NEENENENE$ (right).}
    \label{Fig_Fig_positive_points2}
\end{figure}

    Our proof of \Cref{second_maintheorem} is purely combinatorial. Nevertheless, we would like to point out that the number of $\nu^\downarrow$-Dyck paths has an interpretation by the underlying geometric structure of the $\nu$-associahedron~\cite{tamcom}, a polytopal complex whose edge graph is the Hasse diagram of the $\nu$-Tamari lattice introduced by Préville-Ratelle and Viennot \cite{preville2017nutamari}.    
    More precisely, Ceballos provides in \cite{alt} a canonical realization of $\nu$-associahedra. Under this realization, the number of $\nu^\downarrow$-Dyck paths is precisely the number of vertices whose coordinates are all strictly positive. 
    Examples of $\nu$-associahedra in dimensions two and three are shown in~\Cref{Fig_Fig_positive_points,Fig_Fig_positive_points2}, where the red-circled vertices are precisely those whose coordinates are all strictly positive, corresponding to $\nu^\downarrow$-Dyck paths.

\begin{remark}
We briefly outline the argument of the mentioned correspondence between $\nu^\downarrow$-Dyck paths and vertices with strictly positive coordinates. In the canonical realization of $\nu$-associahedra, a vertex has strictly positive coordinates if and only if its associated \emph{$\nu$-tree} has no nodes on the first vertical line other than the root and, provided that $\nu$ starts with a north step, the bottommost node.

In analogy with the bijection between $\nu$-trees and $\nu$-Dyck paths known as horizontal flush (see \cite{ceballos_vTamari_subword_2020}), we define the vertical flush bijection analogously. Under this bijection, the vertices under consideration correspond precisely to the $\nu$-Dyck paths that begin with a north step followed by an east step, that is, paths of the form $(NE\dots)$. These paths are in natural bijection with $\nu^\downarrow$-Dyck paths.
\end{remark}


\section{Enumeration of generalized parking functions}\label{section::parking}

In this section, we prove~\Cref{second_maintheorem}~\eqref{second_maintheorem2}. We begin by recalling the definition of parking functions in our more general setting.

Let $\nu$ be a lattice path with $n$ north steps. A \defn{labeled $\nu$-Dyck path} $\overline{a}$ is a path~$a$ weakly above~$\nu$ whose north steps are labeled with $1, \dots, n$ without repetition with labels increasing along every consecutive sequence of north steps. The sequence $(b_1,\dots,b_n)$ obtained by recording the column indices of the north steps in increasing order of their labels is called a \defn{$\nu$-parking function}. 
For $\nu=(NE)^n$, this definition specializes to the classical notion of parking functions. 

\begin{figure}[h!]
    \centering
    \includegraphics[width=0.9\textwidth]{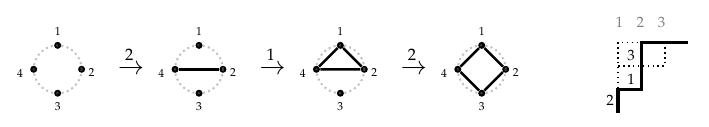} 
    \caption{A maximal chain in $\NC{4}$ (left) and the corresponding labeled Dyck path (right), under Stanley's bijection $\Lambda$.}
    \label{Fig_bijection_stanley}
\end{figure}

Stanley~\cite[Theorem 3.1]{Stanley1997} described a nice bijection between maximal chains $x_1< \dots<x_{n}$ in the lattice $\NC{n}$ of noncrossing partitions and parking functions $(b_1,\dots,b_{n-1})$ of length $n-1$. To define this bijection, consider a cover relation $x\lessdot y$ in $\NC{n}$, where $y$ is obtained from $x$ by merging two blocks $B$ and $B'$. Assuming that $\min B < \min B'$, set
$\Lambda(x, y) = \max\; \{ i \in B : i<\min B' \}$.
The bijection on maximal chains is then given by
\[
\Lambda(x_1,\dots , x_n)=(\Lambda(x_1,x_2),\dots,\Lambda(x_{n-1},x_n)).
\]
An example of the bijection $\Lambda$ is illustrated in \Cref{Fig_bijection_stanley}.

We observe that Stanley's bijection between maximal chains of noncrossing partitions extends to their relabeled counterparts.

\begin{observation}\label{bij_lambda_tilde}
    Stanley's map naturally extends to a bijection $\Lambda_B$ from
    the set of maximal chains in the noncrossing partition
    lattice $\NC{B}$ on $B$ to the set of parking functions
    $\Park{B\setminus\{\max B\}}$.
    Here, a parking function $b=(b_1,\dots,b_{|B|-1})$ is obtained
    by recording the column indices of the north steps of a labeled
    Dyck path with column index set $B\setminus\{\max B\}$, in
    increasing order of their labels.
\end{observation}

\subsection{A labeled version of the split map}
A \defn{labeled product of Dyck paths} is a tuple of Dyck paths in which the north steps are assigned distinct labels from $1$ up to the total number of north steps, with the labels increasing along every consecutive sequence of north steps within each path.
Our first step is to extend the splitting map (Definition~\ref{def_split}) to \emph{labeled} $\nu^\downarrow$-Dyck paths.

\begin{definition}
    Let $\overline{a}$ be a labeled $\nu^\downarrow$-Dyck path, and let $a$ be its underlying unlabeled path. 
    If $\texttt{split}(a)=(a_B)_{B\in \varphi(a)}$, we define
    \[
        \overline{\texttt{split}}(\overline{a})
        =(\overline{a}_B)_{B\in \varphi(a)},
    \]
    where each $\overline{a}_B$ has underlying unlabeled path $a_B$ and inherits the labels of the corresponding north steps of $\overline{a}$.
\end{definition}

\begin{example}\label{ex_park}
Let $s = (3, 4, 3, 3, 2, 3, 1)$, and consider the labeled $\nu^\downarrow$-Dyck path~$\overline{a}$ shown in \Cref{Fig_split_park}. Let $a$ denote its underlying unlabeled path. The corresponding maximal $s$-noncrossing partition $\alpha = \varphi(a)$ has non-singleton blocks $B_1=\{2, 4, 16, 19\}$, $B_2=\{6, 8, 14\}$, and $B_3=\{9, 11\}$, and is illustrated in \Cref{Fig_split}. The tuple $\overline{\texttt{split}}(\overline{a})$ consists of classical labeled Dyck paths with column-index sets $\{2, 4, 16\}$, $\{6, 8\}$, and $\{9\}$, respectively, and is shown in \Cref{Fig_split_park}.

 \begin{figure}[h]
    \centering
    \includegraphics[width=.9\textwidth]{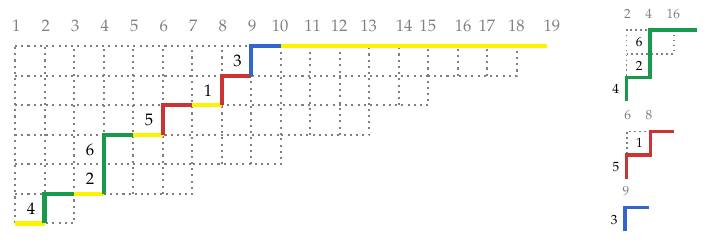} 
    \caption{Left: a labeled $\nu^\downarrow$-Dyck path $\overline{a}$. Right: the labeled product of classical Dyck paths $\overline{\texttt{split}}(\overline{a})$.}
    \label{Fig_split_park}
\end{figure}
\end{example}
We can regard the map
\[
    \overline{\texttt{split}}(\overline{a})
    =(\overline{a}_B)_{B\in\varphi(a)},
\]
where $a$ is the underlying unlabeled path of $\overline{a}$, as a map
\begin{equation}\label{eq_map_split_labeled}
    \overline{\texttt{split}}:
    \{\text{labeled }\nu^\downarrow\text{-Dyck paths}\}
    \longrightarrow
    \left\{\text{labeled }
    \prod_{B\in\varphi(a)} \Dyck{B\setminus\max B}\right\}.
\end{equation}
Note that the codomain depends on the image $\alpha=\varphi(a)$.
For a maximal $s$-noncrossing partition $\alpha\in\NCs{s}$, we denote by
$\overline{\varphi^{-1}(\alpha)}$ the set of labeled
$\nu^\downarrow$-Dyck paths whose underlying unlabeled paths belong
to $\varphi^{-1}(\alpha)$.

\begin{proposition}\label{prop_split_bijection_labeled}
    For each maximal $s$-noncrossing partition $\alpha$, the map
    $\overline{\text{\normalfont\texttt{split}}}$ restricts to a bijection
    \[
        \overline{\text{\normalfont\texttt{split}}}:
        \overline{\varphi^{-1}(\alpha)}
        \longrightarrow
        \left\{\text{\normalfont labeled }
        \prod_{B\in\alpha} \Dyck{B\setminus\max B}\right\}.
    \]
\end{proposition}

\begin{proof}
    The proof is a straightforward adaptation of Proposition~\ref{prop_split_bijection}, with labels carried
    along throughout the splitting process.
\end{proof}

\subsection{Proof of \texorpdfstring{\Cref{second_maintheorem}~\eqref{second_maintheorem2}}{secondmaintheorem}} 

We can now associate a pair $(b_B,s_B)$ with each labeled Dyck path $\overline{a}_B$ via the map
\[
    \overline{a}_B \longmapsto (b_B,s_B),
\]
where $b_B\in \Park{B\setminus \{\max B\}}$ is the parking function obtained by recording the column indices of the north steps in increasing order of their labels, and $s_B$ is the set of labels appearing on its north steps. Thus, $s_B$ records the actual labels assigned to the north steps, rather than merely their relative order.

\begin{example}\label{ex_shuffle_pairs}
    In our running Example~\ref{ex_park}, illustrated in
    \Cref{Fig_split_park}, the corresponding pairs are
    \begin{center}
        \begin{tabular}{ll}
            $b_{B_1}=(4,2,4)$, & $s_{B_1}=\{2,4,6\}$, \\
            $b_{B_2}=(8,6)$,   & $s_{B_2}=\{1,5\}$, \\
            $b_{B_3}=(9)$,     & $s_{B_3}=\{3\}$.
        \end{tabular}
    \end{center}
    For all other singleton blocks $B$, we have
    $b_B=()$ and $s_B=\emptyset$.
\end{example}

\begin{lemma}\label{lem_maximal_chains_labeled_tuples}
    For each maximal $s$-noncrossing partition $\alpha$,
    maximal chains in $\NCm{\leq \alpha}{s}$ are in bijection with tuples of labeled Dyck paths $(\overline{a}_B)_{B\in\alpha}$.
\end{lemma}
\begin{proof}
Let $(\overline{a}_B)_{B\in\alpha}$ be a tuple of labeled Dyck paths, and let $(b_B,s_B)_{B\in \alpha}$ be the corresponding pairs.  
By Observation~\ref{bij_lambda_tilde}, each parking function $b_B$ uniquely determines a maximal chain in the noncrossing partition lattice $\NC{B}$ via Stanley's bijection~$\Lambda_B$.

We now explain how the pairs $(b_B,s_B)_{B\in\alpha}$ encode a maximal chain in the lower interval of a maximal $s$-noncrossing partition $\alpha\in\NCm{}{s}$. Recall that
\[
    \NCm{\leq \alpha}{s} = \prod_{B\in \alpha} \NC{B}.
\]
A maximal chain in a product of posets is obtained by shuffling maximal chains in the individual factors. More precisely, each cover relation in the product changes exactly one coordinate, while all other coordinates remain unchanged. Consequently, a maximal chain in $\NCm{\leq \alpha}{s}$ is uniquely determined by a choice of a maximal chain in each factor $\NC{B}$, together with a shuffle specifying the order in which their cover relations occur.

The pairs $(b_B,s_B)$ encode precisely this information. Indeed, the parking function $b_B$ determines the maximal chain in the factor $\NC{B}$ via Stanley's bijection~$\Lambda_B$, while the set $s_B$ specifies the positions occupied by the cover relations of this chain in the shuffle. Since the sets $(s_B)_{B\in\alpha}$ form a partition of the set of labels, they uniquely determine the shuffle. Conversely, a choice of maximal chains in the factors, together with a shuffle of their cover relations, determines the corresponding pairs $(b_B,s_B)_{B\in\alpha}$.

It follows that maximal chains in $\NCm{\leq \alpha}{s}$ are in bijection with tuples of labeled Dyck paths~$(\overline{a}_B)_{B\in\alpha}$. 
\end{proof}

\begin{example}\label{ex_max_chain_s_cp}
    We continue Examples~\ref{ex_park} and~\ref{ex_shuffle_pairs}.
    Consider the maximal chain $\mathrm{m}$ in~$\NCs{s}$ illustrated
    in \Cref{Fig_shufle}. Each column displays the blocks of an
    $s$-noncrossing partition, and moving from left to right
    corresponds to merging two blocks within one of the components.
    The arrows are labeled according to Stanley's bijections~$\Lambda_B$, with the color of each label indicating the
    component to which the corresponding cover relation belongs.
    Thus, the figure illustrates how the maximal chains in the
    individual components are shuffled to form $\mathrm{m}$.

    More precisely, the parking functions
    $b_{B_1}=(4,2,4)$, $b_{B_2}=(8,6)$, and $b_{B_3}=(9)$,
    together with the label sets
    $s_{B_1}=\{2,4,6\}$, $s_{B_2}=\{1,5\}$, and
    $s_{B_3}=\{3\}$, determine the parking function
    $b=(8,4,9,2,6,4)$.
    The corresponding labeled $\nu^\downarrow$-Dyck path is shown
    in \Cref{Fig_split_park}. In order to obtain the corresponding maximal chain, we use the maximal chain corresponding to each $b_B$ under Stanley's bijection. Then we shuffle their cover relations according to the $s_B$'s, as illustrated in \Cref{Fig_shufle}. 

    \begin{figure}[h]
        \centering
        \includegraphics[width=.9\textwidth]{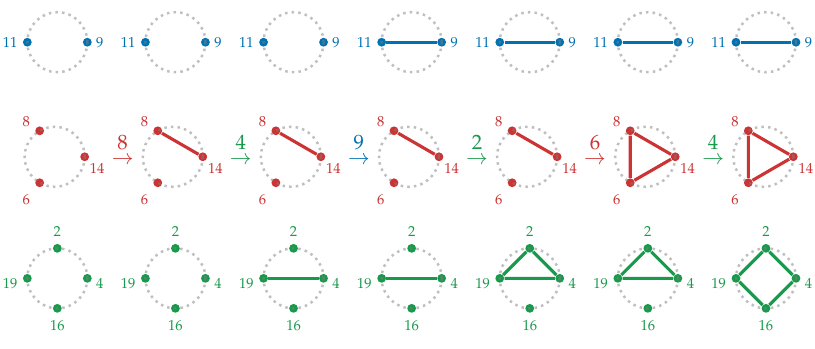}
        \caption{Maximal chain corresponding to the
        $\nu^\downarrow$-parking function $(8,4,9,2,6,4)$.}
        \label{Fig_shufle}
    \end{figure}
\end{example}

\begin{proof}[{Proof of \texorpdfstring{\Cref{second_maintheorem}~\eqref{second_maintheorem2}}{secondmaintheorem}}]
    
By Lemma~\ref{lem_maximal_chains_labeled_tuples}, maximal chains in $\NCm{\leq \alpha}{s}$ are in bijection with tuples of labeled Dyck paths $(\overline{a}_B)_{B\in\alpha}$. By Proposition~\ref{prop_split_bijection_labeled}, these tuples are precisely the elements in the image of
$\overline{\text{\normalfont\texttt{split}}}$ restricted to
$\overline{\varphi^{-1}(\alpha)}$. Thus, we obtain a bijection between maximal chains in $\NCm{\leq \alpha}{s}$ and $\overline{\varphi^{-1}(\alpha)}$.

Finally, since every maximal chain in $\NCm{}{s}$ has a unique maximal endpoint $\alpha$, summing over all maximal $s$-noncrossing partitions gives
\[
\begin{aligned}
    \#\{\text{maximal chains in }\NCm{}{s}\}
    &=\sum_{\substack{\alpha\in\NCm{}{s}\\
                      \alpha\text{ maximal}}}
      \left|\overline{\varphi^{-1}(\alpha)}\right|\\
    &=\#\{\text{labeled }\nu^\downarrow\text{-Dyck paths}\}.
\end{aligned}
\]
The latter is precisely the number of $\nu^\downarrow$-parking functions.
\end{proof}

\section{Relations and enumerative coincidences}\label{section::relations}
This section relates the enumerative results of \Cref{section_s_noncrossing_partitions} to established results for Coxeter groups of type $A$. We also explore enumerative coincidences and differences between the posets of $s$-noncrossing partitions and rational noncrossing partitions.

\subsection{The Fuss-Catalan case}\label{section::fuss_case}
In this subsection, we restrict our attention to the uniform sequence $s = m^{n+1} = (m, \dots, m)$. While we do not expect a nice closed product formula for general sequences, in this special case \Cref{second_maintheorem} simplifies to Corollary~\ref{corfuss}. For this purpose, we define $\nu^{\downarrow i}=\nu^{\downarrow i}(m^{n+1}) =E^{m-i}N(E^{m}N)^{n}$ for a non-negative integer $i\leq m$.

The enumeration of both $\nu^{\downarrow i}$-Dyck paths and $\nu^{\downarrow i}$-parking functions in this uniform setting is well studied. Drube \cite{Drube2023} determined the number of $\nu^{\downarrow i}$-Dyck paths via a notion of raised $k$-Dyck paths. Similarly, the enumeration of $\nu^{\downarrow i}$-parking functions was established by Yan \cite[Theorem 1.25]{Yan2015} using $u$-parking functions, and by Stanley and Wang \cite[Theorem 1.2]{StaWan2016} under the notion of $(r,k)$-parking functions. 

\begin{definition}[\cite{Drube2023}]
    For $\alpha, \beta \geq 0$, a \defn{raised $k$-Dyck path} of length $\ell=kn+\beta-\alpha$ and shape~$(\alpha, \beta)$ is an integer lattice path from $(0, \alpha)$ to $(\ell, \beta)$ composed of up steps~$U = (1, 1)$ and down steps $D = (1, 1-k)$, constrained to lie weakly above the line $y = 0$.
\end{definition}

\begin{lemma}\label{trivial_bijection}
    For the uniform sequence $s = m^{n+1} = (m, \dots, m)$, the set of~$\nu^{\downarrow i}$-Dyck paths, $0\leq i \leq m$, is in bijective correspondence with raised $k$-Dyck paths for~$k=m+1$ and shape $(\alpha, \beta)=(0,m-i)$.
\end{lemma}

\begin{figure}[htbp]
    \centering

  \begin{subfigure}[c]{0.68\textwidth}
        \centering

        \begin{minipage}[c]{0.40\linewidth}
            \centering
            \resizebox{\linewidth}{!}{%
            \begin{tikzpicture}[scale=0.8, baseline=(current bounding box.center)]

                \begin{scope}[rotate=-45]

                    \draw[color=gray, dotted, line width=1, opacity=0.3]
                        (1,0)--(1,1);
                    \draw[color=gray, dotted, line width=1, opacity=0.3]
                        (0,2)--(3,2);
                    \draw[color=gray, dotted, line width=1, opacity=0.3]
                        (0,0)--(0,2);
                    \draw[color=gray, dotted, line width=1, opacity=0.3]
                        (0,1)--(1,1)--(1,2);
                    \draw[color=gray, dotted, line width=1, opacity=0.3]
                        (1,1)--(3,1)--(3,2);
                    \draw[color=gray, dotted, line width=1, opacity=0.3]
                        (2,1)--(2,2);
                    \draw[color=gray, dotted, line width=1, opacity=0.3]
                        (0,0)--(1,0);

                    \draw[{Triangle[length=2mm,width=2mm]}-, color=blue, line width=2pt]
                        (0,0)--(1,0);
                    \draw[{Triangle[length=2mm,width=2mm]}-, color=blue, line width=2pt]
                        (1,0)--(1,1);
                    \draw[{Triangle[length=2mm,width=2mm]}-, color=blue, line width=2pt]
                        (1,1)--(2,1);
                    \draw[{Triangle[length=2mm,width=2mm]}-, color=blue, line width=2pt]
                        (2,1)--(3,1);
                    \draw[{Triangle[length=2mm,width=2mm]}-, color=blue, line width=2pt]
                        (3,1)--(3,2);
                    \draw[{Triangle[length=2mm,width=2mm]}-, color=blue, line width=2pt]
                        (3,2)--(4,2);
                    \draw[{Triangle[length=2mm,width=2mm]}-, color=blue, line width=2pt]
                        (4,2)--(5,2);

                \end{scope}

                \node at (2.5,-2.55) {$\nu^\downarrow$};

            \end{tikzpicture}%
            }
        \end{minipage}
        \hfill
        \begin{minipage}[c]{0.14\linewidth}
            \centering
            \begin{tikzpicture}
                \node[above=3pt] at (0,0) {\small reflect};
                \draw[<->, >=Stealth, line width=1pt]
                    (-0.5,0)--(0.5,0);
            \end{tikzpicture}
        \end{minipage}
        \hfill
        \begin{minipage}[c]{0.40\linewidth}
            \centering
            \resizebox{\linewidth}{!}{%
            \begin{tikzpicture}[scale=0.8, baseline=(current bounding box.center)]

                \begin{scope}[xscale=-1]
                    \begin{scope}[rotate=-45]

                        \draw[color=gray, dotted, line width=1, opacity=0.3]
                            (1,0)--(1,1);
                        \draw[color=gray, dotted, line width=1, opacity=0.3]
                            (0,2)--(3,2);
                        \draw[color=gray, dotted, line width=1, opacity=0.3]
                            (0,0)--(0,2);
                        \draw[color=gray, dotted, line width=1, opacity=0.3]
                            (0,1)--(1,1)--(1,2);
                        \draw[color=gray, dotted, line width=1, opacity=0.3]
                            (1,1)--(3,1)--(3,2);
                        \draw[color=gray, dotted, line width=1, opacity=0.3]
                            (2,1)--(2,2);
                        \draw[color=gray, dotted, line width=1, opacity=0.3]
                            (0,0)--(1,0);

                        \draw[{Triangle[length=2mm,width=2mm]}-, color=blue, line width=2pt]
                            (0,0)--(1,0);
                        \draw[{Triangle[length=2mm,width=2mm]}-, color=blue, line width=2pt]
                            (1,0)--(1,1);
                        \draw[{Triangle[length=2mm,width=2mm]}-, color=blue, line width=2pt]
                            (1,1)--(2,1);
                        \draw[{Triangle[length=2mm,width=2mm]}-, color=blue, line width=2pt]
                            (2,1)--(3,1);
                        \draw[{Triangle[length=2mm,width=2mm]}-, color=blue, line width=2pt]
                            (3,1)--(3,2);
                        \draw[{Triangle[length=2mm,width=2mm]}-, color=blue, line width=2pt]
                            (3,2)--(4,2);
                        \draw[{Triangle[length=2mm,width=2mm]}-, color=blue, line width=2pt]
                            (4,2)--(5,2);

                    \end{scope}
                \end{scope}

                \node at (-2.5,-2.55) {$\nu^\downarrow$ (reflect)};

            \end{tikzpicture}%
            }
        \end{minipage}

    \end{subfigure}
    \hfill
    \begin{subfigure}[c]{0.30\textwidth}
        \centering
        \resizebox{\linewidth}{!}{%
        \begin{tikzpicture}[scale=0.8, baseline=(current bounding box.center)]

            \draw[-{Triangle[length=2mm,width=1mm]}, color=gray,
                line width=1, opacity=0.3] (-2,0)--(4,0);
            \draw[-{Triangle[length=2mm,width=1mm]}, color=gray,
                line width=1, opacity=0.3] (-2,0)--(-2,5);
            \draw[-{Triangle[length=2mm,width=1mm]}, color=gray,
                line width=1, opacity=0.3] (-2,0)--(-2,-1);

            \draw[color=gray, line width=1, opacity=0.3]
                (-2.15,1)--(-1.85,1);
            \draw[color=gray, line width=1, opacity=0.3]
                (-2.15,2)--(-1.85,2);
            \draw[color=gray, line width=1, opacity=0.3]
                (-2.15,3)--(-1.85,3);
            \draw[color=gray, line width=1, opacity=0.3]
                (-2.15,4)--(-1.85,4);

            \draw[color=gray, line width=1, opacity=0.3]
                (-1,-0.15)--(-1,0.15);
            \draw[color=gray, line width=1, opacity=0.3]
                (0,-0.15)--(0,0.15);
            \draw[color=gray, line width=1, opacity=0.3]
                (1,-0.15)--(1,0.15);
            \draw[color=gray, line width=1, opacity=0.3]
                (2,-0.15)--(2,0.15);
            \draw[color=gray, line width=1, opacity=0.3]
                (3,-0.15)--(3,0.15);
            \draw[color=gray, line width=1, opacity=0.3]
                (4,-0.15)--(4,0.15);
            \draw[color=gray, line width=1, opacity=0.3]
                (5,-0.15)--(5,0.15);

            \draw[color=gray, dotted, line width=1, opacity=0.3]
                (1,3)--(2,1);
            \draw[color=gray, dotted, line width=1, opacity=0.3]
                (2,4)--(3,2);
            \draw[color=gray, dotted, line width=1, opacity=0.3]
                (4,3)--(3,2);
            \draw[color=gray, dotted, line width=1, opacity=0.3]
                (0,2)--(3,5)--(5,1);

            \node[anchor=south west, scale=1.2] at (-3.4,1.5)
                {\color{black}{$\alpha$}};
            \node[anchor=south west, scale=1.2] at (5,0.1)
                {\color{black}{$(\ell,\beta)$}};

            \draw[-{Triangle[length=2mm,width=2mm]}, color=blue, line width=2]
                (-2,0)--(-1,1);
            \draw[-{Triangle[length=2mm,width=2mm]}, color=blue, line width=2]
                (-1,1)--(0,2);
            \draw[-{Triangle[length=2mm,width=2mm]}, color=blue, line width=2]
                (0,2)--(1,0);
            \draw[-{Triangle[length=2mm,width=2mm]}, color=blue, line width=2]
                (1,0)--(2,1);
            \draw[-{Triangle[length=2mm,width=2mm]}, color=blue, line width=2]
                (2,1)--(3,2);
            \draw[-{Triangle[length=2mm,width=2mm]}, color=blue, line width=2]
                (3,2)--(4,0);
            \draw[-{Triangle[length=2mm,width=2mm]}, color=blue, line width=2]
                (4,0)--(5,1);

            \draw (5,1) node[scale=0.3, circle, draw, fill=black, anchor=center]{};

        \end{tikzpicture}%
        }

        \caption*{\small raised $k$-Dyck path}
    \end{subfigure}

    \caption{Correspondence between
    $\nu^{\downarrow i}$-Dyck paths and raised $k$-Dyck paths with parameters $k=m+1$, $\alpha=0$ and $\beta=m-i$. In this example, $\nu=m^{n+1}=2^3=(2,2,2)$ and $i=1$.}
    \label{Fig_bounding_paths}

\end{figure}
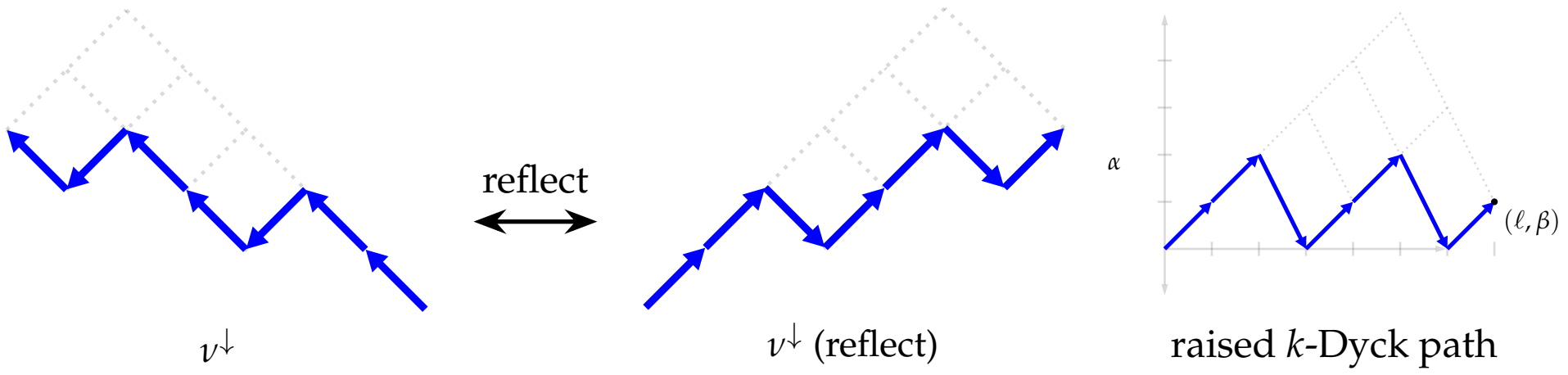

\begin{proof}

As we can observe from~\Cref{Fig_bounding_paths}, the shape $F_{\nu^{\downarrow i}}$ containing all possible $\nu^{\downarrow i}$-Dyck paths and the grid containing all raised $k$-Dyck paths are the same up to rescaling and reflection. This establishes the claim. 
A concrete bijection 
\[
\phi \colon \{\text{$\nu^{\downarrow i}$-Dyck paths} \}\to \{\text{raised $k$-Dyck paths}\}
\]
is obtained by reversing the $\nu^{\downarrow i}$-Dyck paths and exchanging each east step $E$ by an up step $U$ and each north step $N$ by a down step $D$.     
\end{proof}

Recall that the \defn{Raney numbers} are defined by
$R_{k,r}(n) = \frac{r}{kn+r} \binom{kn+r}{n}.$

Stanley and Wang \cite{StaWan2016} define an $(r,k)$-parking function as a sequence of positive integers $(b_1,\dots,b_n)$ whose ordered rearrangement $a_1\leq \dots \leq a_n$ satisfies $a_i \leq k+(i-1)r$ for $i=1,\dots,n$. In our terminology, this corresponds to a labeled~$\nu$-Dyck path for $\nu=E^{k-1}(NE^r)^{n}$.

\begin{theorem}[\cite{Drube2023, StaWan2016, Yan2015}] \label{theorem_counting}
    Fix $\nu^{\downarrow i}=\nu^{\downarrow i}(m^{n+1})$.
    \begin{enumerate}
        \item The number of $\nu^{\downarrow i}$-Dyck paths is given by the Raney number 
        \[ R_{m+1,m-i+1}(n) = \frac{m-i+1}{(m+1)(n+1)-i}\binom{(m+1)(n+1)-i}{n}. \] \label{item:counting_1}
        \item The number of $\nu^{\downarrow i}$-parking functions is $(m+1-i)(mn+m+1-i)^{n-1}$. \label{item:counting_2}
    \end{enumerate}
\end{theorem}
\begin{proof}
\eqref{item:counting_1}:
The $\nu^{\downarrow i}$-Dyck paths are, by Lemma~\ref{trivial_bijection}, in bijection with raised $k$-Dyck paths with parameters $k = m+1$, $\alpha = 0$, $\beta = m-i$. According to \cite[Corollary 4]{Drube2023}, the number of such paths is given by $R_{m+1, m-i+1}(n)$.

\eqref{item:counting_2}:
    According to Stanley and Wang \cite[Theorem 1.2]{StaWan2016}, the number of $(r,k)$-parking functions is $k(rn+k)^{n-1}$. An~$\nu^{\downarrow i}$-parking function corresponds precisely to this formulation by setting the parameters $r=m$ and $k=m+1-i$. 
    Substituting these parameters into their formula immediately yields
    \[ (m+1-i)(mn+m+1-i)^{n-1},\]
    as desired
\end{proof}

\begin{corollary}\label{corfuss}
    Let $s = m^{n+1}=(m, \dots, m)$. The poset of $s$-noncrossing partitions $\NCs{s}$ satisfies:
    \begin{enumerate}
        \item $\sum\limits_{\alpha \in \hat{1}} \mu_{NC_{s}} (\hat{0}, \alpha) = (-1)^n \frac{1}{n+1}\dbinom{(m+1)(n+1)-2}{n}$. \label{item:CC1}
        \item The number of maximal chains is $m^n(n+1)^{n-1}$. \label{item:CC2}
    \end{enumerate}
\end{corollary}
\begin{proof}
This follows directly from \Cref{second_maintheorem,theorem_counting} by setting $i=1$.
\end{proof}

\subsection{Finite Coxeter groups}\label{section::coxeter_type_A}

Several generalizations of \Cref{kreweras1} and \Cref{kreweras2} have been studied, particularly in the framework of finite Coxeter groups. The following theorem summarizes some of these results.

\begin{theorem}[\cite{chapoton_eneumerative_2004,Edelman1980_chain,REINER1997195,Reiner2004,reading_chains_2008}]\label{thm_coxeter}
    Let $W$ be a finite Coxeter group with Coxeter element $c$. The generalized noncrossing partition lattice $\NC{W,c}$ satisfies the following properties:
    \begin{enumerate}
        \item The number of $k$-multichains is the Coxeter Fuss--Catalan number
        \[
            \Catt{k}{W}
            :=
            \prod \limits_{i=1}^{n}
            \frac{kh+e_i+1}{e_i+1}.
        \]
        \label{thm_coxeter_item1}

        \item The M\"obius function is given by
        \[
            \mu_{\NC{W,c}}(\hat{0},\hat{1})
            =
            (-1)^n\Catp{+}{W},
        \]
        where $n=\rank{W}$ and
        \[
            \Catp{+}{W}
            :=
            \prod \limits_{i=1}^{n}
            \frac{h+e_i-1}{e_i+1}
        \]
        is the number of positive clusters of the corresponding cluster algebra (that is, clusters consisting entirely of positive roots).
        \label{thm_coxeter_item2}

        \item The number of maximal chains is
        \[
            \frac{n!\,h^n}{|W|}.
        \]
        \label{thm_coxeter_item3}
    \end{enumerate}
    Here, $h$ is the Coxeter number and $e_1,\dots,e_n$ are the exponents of $W$.
\end{theorem}

The formulas in \Cref{thm_coxeter}~\eqref{thm_coxeter_item1} and \Cref{thm_coxeter}~\eqref{thm_coxeter_item2} for the number of $k$-multichains and the M\"obius function were stated by Chapoton in~\cite[Proposition~9]{chapoton_eneumerative_2004}. They follow from formulas for the zeta polynomials of $\NC{W,c}$ in the classical types, obtained by Edelman~\cite[Theorem~4.2]{Edelman1980_chain}, Reiner~\cite[Proposition~7]{REINER1997195}, and Athanasiadis and Reiner~\cite[Theorem~1.2~(iii)]{Reiner2004}, together with computational verification for the exceptional types by Reiner.

The interpretation of the formula in \Cref{thm_coxeter}~\eqref{thm_coxeter_item2} in terms of positive clusters follows from the work of Fomin and Zelevinsky on cluster algebras~\cite[Proposition~3.9]{fomin_ysystems_2003}.

Furthermore, the M\"obius function of any interval $[u,v]$ in $\NC{W,c}$ can be computed in terms of certain falling chains in $[u,v]$, as shown by Athanasiadis, Brady, and Watt~\cite[Corollary~4.3]{athaniasiadis_shellability_2007}. In the special case where $u$ and $v$ are the minimal and maximal elements, respectively, they relate the M\"obius function of the entire lattice to the number of positive clusters of the generalized associahedron of the corresponding type, using results from~\cite{brady_noncrossing_2008}.

Finally, \Cref{thm_coxeter}~\eqref{thm_coxeter_item3} is stated by Reading in~\cite[Theorem~3.6]{reading_chains_2008}. It can be derived from the formula in \Cref{thm_coxeter}~\eqref{thm_coxeter_item1} using~\cite[Proposition~3.12.1]{Stanley2012}, by multiplying the coefficient of the leading term $k^n$ by $n!$ and using the identity $\prod_{i=1}^n(e_i+1)=|W|$.

\begin{remark}
    For Coxeter groups of type $A_n$, \Cref{thm_coxeter} recovers the classical results in \Cref{kreweras1,kreweras2}. In our setting, this corresponds to the poset $\NCs{s}$ of $s$-noncrossing partitions for $s=1^{n+1}$, with associated path $\nu=\nu(s)=(NE)^{n+1}$.
\end{remark}

\begin{remark}
    The number of clusters of type $A_n$ is the Catalan number $C_{n+1}$, whereas the number of positive clusters is $C_n$.
    Equivalently, clusters and positive clusters in type $A_n$ are counted by the numbers of $\nu$-Dyck paths and $\nu^\downarrow$-Dyck paths, respectively, for $\nu=(NE)^{n+1}$.
    As discussed in \Cref{section::geometric_interpretation}, the latter number also counts the vertices of the canonical realization of the $n$-dimensional associahedron~\cite{alt} whose coordinates are all positive.
\end{remark}

\begin{remark}\label{rem_reducedEuler}
    The formula in \Cref{thm_coxeter}~\eqref{thm_coxeter_item2} also admits a topological interpretation.
    Recall that the order complex $\Delta(P)$ of a finite poset $P$ is the simplicial complex whose faces are the chains in $P$.
    For a finite poset $P$ with a unique minimal element~$\hat{0}$ and a unique maximal element $\hat{1}$, the M\"obius function satisfies~\cite[Proposition~3.8.6]{Stanley2012}
    \[
        \mu_P(\hat{0},\hat{1})
        =
        \widetilde{\chi}\bigl(
        \Delta(P\setminus\{\hat{0},\hat{1}\})
        \bigr).
    \]
    Therefore, as shown by Armstrong~\cite[Theorem~3.7.4]{Armstrong2009},
    \begin{equation}\label{eq_reducedEuler}
        \widetilde{\chi}\bigl(
        \Delta(\NC{W,c}\setminus\{1,c\})
        \bigr)
        =
        (-1)^n\Catp{+}{W}.
    \end{equation}

    Moreover, by~\cite[Theorem~3.7.6]{Armstrong2009}, this order complex is homotopy equivalent to a wedge of $\Catp{+}{W}$ many $(n-2)$-dimensional spheres.
\end{remark}

Another generalization of noncrossing partitions is given by the lattice of $m$-divisible noncrossing partitions, introduced by Edelman in~\cite{Edelman1980_chain}. Its extension to finite Coxeter groups, denoted by $\operatorname{NC}^m(W)$, is due to Armstrong~\cite{Armstrong2009}.

\begin{theorem}[\textnormal{\cite[Theorem~3.6.9, Corollary~3.6.10, Theorem~3.7.7]{Armstrong2009}}]\label{thm_fuss}
    Let $W$ be a finite Coxeter group. The generalized noncrossing partition poset $\operatorname{NC}^m(W)$ satisfies the following properties:
    \begin{enumerate}
        \item The number of $k$-multichains is given by the Fuss--Catalan number $\Catt{km}{W}$.

        \item The number of maximal chains is
        \[
            \frac{n!\,(mh)^n}{|W|}.
        \]
        \label{Fuss2}

        \item The order complex
        $\Delta\left(\operatorname{NC}^m(W)\setminus\{(c)_m\}\right)$
        has reduced Euler characteristic
        \[
            \widetilde{\chi}\left(
            \Delta(\operatorname{NC}^m(W)\setminus\{(c)_m\})
            \right)
            =
            (-1)^{n-1}\operatorname{Cat}^{(m-1)}_+(W),
        \]
        where $n=\rank{W}$ and
        \[
            \operatorname{Cat}^{(m)}_+(W)
            =
            \prod \limits_{i=1}^{n}
            \frac{mh+e_i-1}{e_i+1}.
        \]
        \label{Fuss3}
    \end{enumerate}
\end{theorem}

\begin{remark}\label{rem_reducedEuler_vs_eleni}
    In contrast to Remark~\ref{rem_reducedEuler}, the reduced Euler characteristic in \Cref{thm_fuss}~\eqref{Fuss3} admits an interpretation in terms of the M\"obius function:
    \[
        \widetilde{\chi}\left(
        \Delta(\operatorname{NC}^m(W)\setminus\{(c)_m\})
        \right)
        =
        \mu_{\widehat{\operatorname{NC}}^m(W)}(\hat{0},\hat{1}),
    \]
    where $\widehat{\operatorname{NC}}^m(W)$ is obtained from $\operatorname{NC}^m(W)$ by adjoining a unique maximal element~$\hat{1}$.
    Note, however, that this M\"obius function is not equal to
    \[
        \sum_{\alpha \in \mathbb{\hat{1}}}
        \mu_{\operatorname{NC}^m(W)}(\hat{0},\alpha).
    \]

    For example, in type $A_2$ with $m=2$, the Coxeter number is $h=3$ and the exponents are $e_1=1$ and $e_2=2$. The poset $\operatorname{NC}^2(A_2)$ is illustrated in \Cref{fig:ncw_posets}, and we have
    \[
        \widetilde{\chi}\left(
        \Delta(\operatorname{NC}^2(A_2)\setminus\{(c)_2\})
        \right)
        =
        -\operatorname{Cat}^{(1)}_+(A_2)
        =
        -2.
    \]
    Indeed, the order complex of the poset obtained by deleting the bottom element has $11$ vertices and $12$ edges. Hence, its reduced Euler characteristic is
    \[
        \widetilde{\chi}=-1+11-12=-2,
    \]
    where the term $-1$ accounts for the empty face.

    On the other hand,
    \[
        \sum_{\alpha \in \mathbb{\hat{1}}}
        \mu_{\operatorname{NC}^2(A_2)}(\hat{0},\alpha)
        =
        1+2+1+1+2
        =
        7
        \neq -2.
    \]
\end{remark}

An explicit formula for the sum of the M\"obius function over the maximal elements can be deduced from work of Tzanaki~\cite{Tzanaki2008}.

\begin{theorem}[{\cite[Corollary~4.3 and Lemma~4.5]{Tzanaki2008}}]\label{thm_tzanaki}
    The set of maximal falling chains in $\operatorname{NC}^m(W)$ is in bijection with the set of facets of $\Delta_+^m(\Phi)$. In particular,
    \[
        \sum_{\alpha \in \mathbb{\hat{1}}}
        \mu_{\operatorname{NC}^m(W)}(\hat{0},\alpha)
        =
        (-1)^n
        \#\{\text{facets of }\Delta_+^m(\Phi)\}
        =
        (-1)^n\operatorname{Cat}^{(m)}_+(W).
    \]
\end{theorem}

The second equality in the formula of \Cref{thm_tzanaki} follows from the work of Fomin and Reading on generalized cluster complexes~\cite[Proposition~12.4]{fomin_generalizedcluster_2005}.

\begin{example}
    For type $A_2$, the Coxeter number is $h=3$, and the exponents
    are $e_1=1$ and $e_2=2$. Substituting these values into the
    formula for the positive Fuss--Catalan numbers yields
    \[
        \operatorname{Cat}^{(1)}_+(A_2)=2
        \qquad\text{and}\qquad
        \operatorname{Cat}^{(2)}_+(A_2)=7.
    \]
    Similarly, for type $B_2$, the Coxeter number is $h=4$, and
    the exponents are $e_1=1$ and $e_2=3$. In this case, we obtain
    \[
        \operatorname{Cat}^{(1)}_+(B_2)=3
        \qquad\text{and}\qquad
        \operatorname{Cat}^{(2)}_+(B_2)=10.
    \]
    In the four cases, the resulting values agree with the corresponding
    sums
    \[
        \sum_{\alpha \in \mathbb{\hat{1}}}
    \mu_{\operatorname{NC}^m(W)}(\hat{0},\alpha).
    \]
    The posets involved in these computations are depicted in
    \Cref{fig:ncw_posets}.

\begin{figure}[htbp]
    \centering

    \begin{subfigure}[b]{0.24\textwidth}
        \centering
        \includegraphics[height=4cm,keepaspectratio]{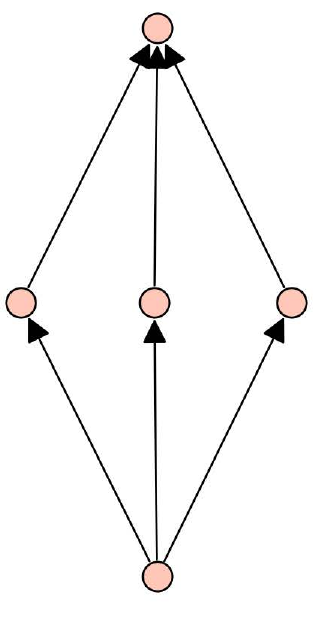}
        \caption*{$\operatorname{NC}^{(1)}(A_2)$}
    \end{subfigure}
    \hfill
    \begin{subfigure}[b]{0.24\textwidth}
        \centering
        \includegraphics[height=4cm,keepaspectratio]{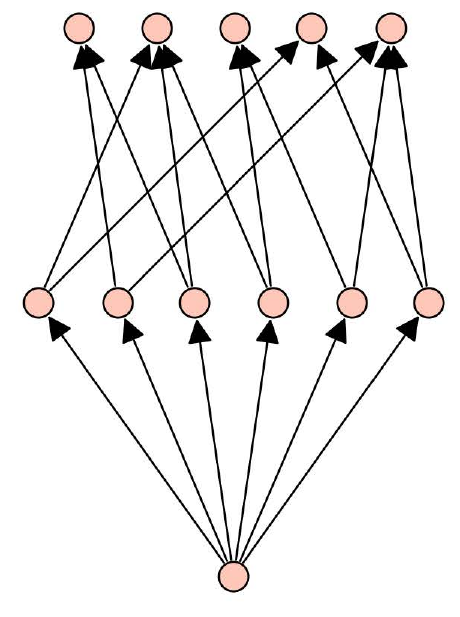}
        \caption*{$\operatorname{NC}^{(2)}(A_2)$}
    \end{subfigure}
    \hfill
    \begin{subfigure}[b]{0.24\textwidth}
        \centering
        \includegraphics[height=4cm,keepaspectratio]{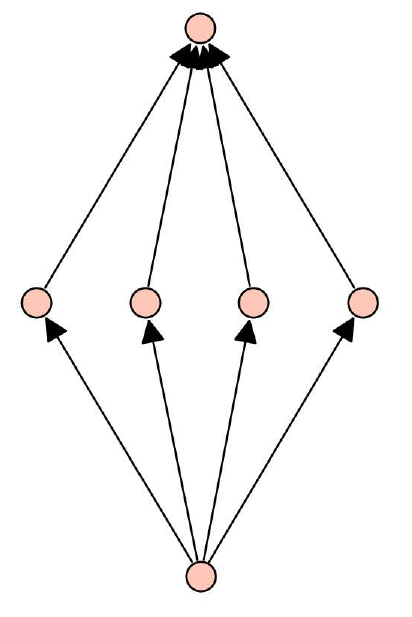}
        \caption*{$\operatorname{NC}^{(1)}(B_2)$}
    \end{subfigure}
    \hfill
    \begin{subfigure}[b]{0.24\textwidth}
        \centering
        \includegraphics[height=4cm,keepaspectratio]{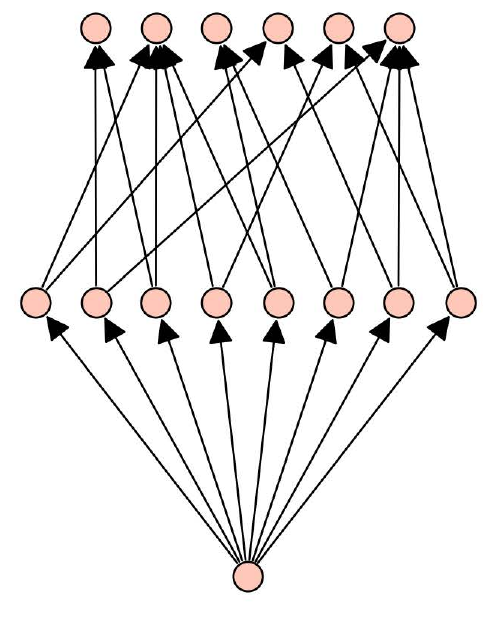}
        \caption*{$\operatorname{NC}^{(2)}(B_2)$}
    \end{subfigure}

    \caption{Hasse diagrams of the posets
    $\operatorname{NC}^{(m)}(W)$ for the Coxeter groups $W=A_2,B_2$ and $m=1,2$.}
    \label{fig:ncw_posets}
\end{figure}
\end{example}

We emphasize that \Cref{thm_fuss}~\eqref{Fuss3} and \Cref{thm_tzanaki} concern different enumerative quantities, as explained in Remark~\ref{rem_reducedEuler_vs_eleni}. In particular, their formulas differ by a shift of one in both the exponent of $(-1)$ and the parameter $m$.

\subsection{The Fuss--Catalan case of type $A$}

In this section, we explain how the results of \Cref{thm_fuss,thm_tzanaki} specialize for the Coxeter group of type $A_n$. In this case, 
\[
\operatorname{NC}^m(A_n) = \NCm{m}{n+1}
\]
 is the poset of $m$-divisible noncrossing partitions of $[m(n+1)]$ ordered by reverse refinement.

\begin{corollary}\label{corfuss_coxeter}
    The poset $\mathrm{NC}^m(A_n)$ of $m$-divisible noncrossing partitions of $[m(n+1)]$ satisfies:
    \begin{enumerate}
        \item $\sum\limits_{\alpha \in \hat{1}} \mu_{\mathrm{NC}^m(A_n)} (\hat{0}, \alpha)
        = (-1)^n \frac{1}{n+1}\dbinom{(m+1)(n+1)-2}{n}$.
        \label{Coxeter_item:CC1}
        \item The number of maximal chains is $m^n(n+1)^{n-1}$.
        \label{Coxeter_item:CC2}
    \end{enumerate}
\end{corollary}

\begin{proof}
    Recall that the Coxeter number of type $A_n$ is $h=n+1$, its exponents are
    $e_i=i$ for $i=1,\ldots,n$, and its Coxeter group has order $|W|=(n+1)!$.

    Substituting these values into \Cref{thm_fuss}~\eqref{Fuss2} yields
    $m^n(n+1)^{n-1}$, proving~\eqref{Coxeter_item:CC2}.

    On the other hand, substituting the Coxeter number and exponents of type
    $A_n$ into the formula for $\operatorname{Cat}^{(m)}_+(W)$ in
    \Cref{thm_tzanaki} gives
    \[
        \operatorname{Cat}^{(m)}_+(A_n)
        =
        \frac{1}{n+1}
        \binom{(m+1)(n+1)-2}{n}.
    \]
    This establishes~\eqref{Coxeter_item:CC1}.
\end{proof}

\begin{remark}
    An alternative proof of Corollary~\ref{corfuss_coxeter}~\eqref{item:CC1} follows from a stronger result of Krattenthaler. In~\cite[Proposition~A, (31)]{Krattenthaler2006}, he obtains an explicit formula for the polynomial
    \begin{equation}\label{poly_krat}
        \sum_{u,w \in (\mathrm{NC}^m(W))^*}
        \mu^*(u,w)\,
        (-x)^{\operatorname{rank}^*(w)}
        (-y)^{\operatorname{rank}^*(u)},
    \end{equation}
    where $(\mathrm{NC}^m(W))^*$ denotes the dual poset of $\mathrm{NC}^m(W)$, obtained by reversing all order relations, and $\mu^*$ and $\operatorname{rank}^*$ denote its Möbius function and rank function, respectively. The polynomial in~\eqref{poly_krat} admits the following expression:
    \[
        \sum_{r,s\geq 0}
        x^s y^r
        \frac{1}{s+1}
        \binom{n}{s}
        \binom{m(n+1)}{r}
        \binom{m(n+1)+s-r-1}{s-r}.
    \]
    Extracting the coefficient of $x^n y^0$, which comes from the unique term with $s=n$ and $r=0$, yields the formula in Corollary~\ref{corfuss_coxeter}~\eqref{Coxeter_item:CC1}.
\end{remark}

\begin{remark}\label{rem_enumerative_coincidence}
    By Corollaries \ref{corfuss} and \ref{corfuss_coxeter}, the posets of $s$-noncrossing partitions
    $\NCs{m^{n+1}}$ and $m$-divisible noncrossing partitions
    $\NCm{m}{n+1}$ have the same number of maximal chains and the same sum
    of Möbius function values over their maximal elements.
    Nevertheless, these posets need not be isomorphic, as illustrated in
    \Cref{Fig_posets_combined} for $m=n=2$.

    Indeed, every element of $\NCm{2}{3}$ has up-degree $0$, $2$, or $6$,
    whereas the partition $\{1,\{2,5\},3,4,6\}$ in $\NCs{(2,2,2)}$
    has up-degree $1$. Hence, the two posets are not isomorphic.

    \begin{figure}[htbp]
        \centering
        \begin{subfigure}[b]{0.35\textwidth}
            \centering
            \includegraphics[height=4cm]{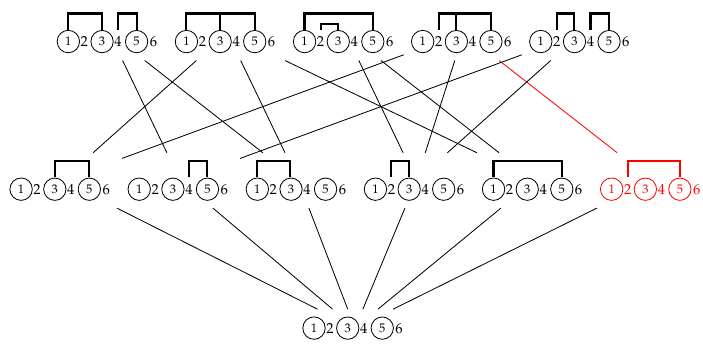}
        \end{subfigure}
        \hfill
        \begin{subfigure}[b]{0.35\textwidth}
            \centering
            \includegraphics[height=4cm]{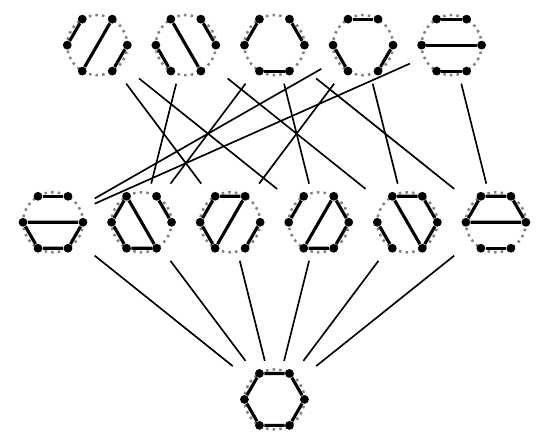}
        \end{subfigure}
        \caption{The posets $\NCs{(2,2,2)}$ and $\NCm{2}{3}$ have the same
        enumerative properties but are not isomorphic. The elements of
        $\NCm{2}{3}$ have up-degrees $0$, $2$, or $6$, whereas the
        highlighted partition in $\NCs{(2,2,2)}$ has up-degree $1$.}
        \label{Fig_posets_combined}
    \end{figure}
\end{remark}

\subsection{Rational noncrossing partitions}\label{section::rational}

Armstrong, Rhoades, and Williams introduced the notion of
\defn{rational noncrossing partitions} (also called
\defn{inhomogeneous noncrossing partitions}) in \cite{Arm2013}.
For coprime positive integers $a<b$, these partitions are in bijection
with lattice paths weakly above the main diagonal of an $a\times b$
rectangle and carry a natural poset structure given by reverse refinement.

In the Fuss--Catalan case, where $(a,b)=(n,mn+1)$, this poset
coincides with the poset of $m$-divisible noncrossing partitions of
$[mn]$. Consequently, it has the same enumerative properties as the
poset of $s$-noncrossing partitions for $s=m^n$; see
Remark~\ref{rem_enumerative_coincidence}. This coincidence, however,
does not extend to the general rational case.


\begin{example}
We consider the poset of inhomogeneous noncrossing partitions for the
parameters $(a,b)=(3,5)$. There are seven lattice paths weakly above the
main diagonal of the $3\times 5$ rectangle. The corresponding
noncrossing partitions are illustrated in \Cref{Fig_inhomogeneous35},
with each path matched to the corresponding noncrossing partition of
$[4]$ displayed to its right.
The poset, ordered by reversed refinement, is depicted in
\Cref{Fig_inhomogeneous35_poset}. It has $4$ maximal chains, and the
sum of the Möbius function values of its maximal elements is also~$4$.

On the other hand, the lowest lattice path weakly above the main
diagonal of a $3\times 5$ rectangle is
$\nu=NENEENEE$. Consider the sequence $s=(1,2,1)$, for which
$\nu=\nu(s)$. The corresponding poset of $s$-noncrossing
partitions is illustrated in \Cref{Fig_s_ncp}. It has $5$ maximal
chains, whereas the sum of the Möbius function values of its maximal
elements is~$3$.

Thus, unlike in the Fuss--Catalan case, the poset of inhomogeneous
noncrossing partitions and the poset of $s$-noncrossing partitions
need not have the same enumerative properties.
\begin{figure}[htbp]
\centering


\noindent
\hfill
\begin{minipage}[t]{0.22\textwidth}
\centering
\vspace{0pt}
\resizebox{\linewidth}{!}{%
\begin{tikzpicture}

    \draw [color=red, line width=1, dashed] (1,1)--(2.7,2);
    \draw [color=red, line width=1, dashed] (3,2)--(4.7,3);

    \draw [color=black, line width=2]
        (0,0)--(0,1)--(1,1)--(1,2)--(3,2)--(3,3)--(5,3);

    \draw [color=gray, line width=1, dashed] (0,0)--(5,3);

    \draw (0,0) node [scale=0.8, circle, draw, fill=black] {};
    \draw (5,3) node [scale=0.8, circle, draw, fill=black] {};

\draw (1,1) node [scale=0.9, circle, draw, fill=black, label={[font=\Huge]north west:{1}}] {};
\draw (2,2) node [scale=0.9, circle, draw, fill=black, label={[font=\Huge]north west:{2}}] {};
\draw (3,2) node [scale=0.9, circle, draw, fill=black, label={[font=\Huge]north west:{3}}] {};
\draw (4,3) node [scale=0.9, circle, draw, fill=black, label={[font=\Huge]north west:{4}}] {};

    \begin{scope}[yshift=1.5cm, xshift=8cm, scale=1.5]

        \draw[gray!50, line width=0.8pt] (0,0) circle (1);

        \foreach \i in {1,...,4} {
            \coordinate (n\i) at ({90-(\i-1)*90}:1);
        }

        \foreach \i in {1,...,4} {
            \node[
                circle,
                fill=black,
                inner sep=1.8pt,
                label={[font=\Huge, label distance=-2pt]
                    {90-(\i-1)*90}:\i}
            ] at (n\i) {};
        }

        \draw[line width=1.5, black] (n1)--(n3);

    \end{scope}

\end{tikzpicture}%
}
\end{minipage}
\hfill
\begin{minipage}[t]{0.22\textwidth}
\centering
\vspace{0pt}
\resizebox{\linewidth}{!}{%
\begin{tikzpicture}

    \draw [color=red, line width=1, dashed] (1,1)--(4.4,3);
    \draw [color=red, line width=1, dashed] (2,2)--(3.7,3);

    \draw [color=black, line width=2]
        (0,0)--(0,1)--(1,1)--(1,2)--(2,2)--(2,3)--(5,3);

    \draw [color=gray, line width=1, dashed] (0,0)--(5,3);

    \draw (0,0) node [scale=0.8, circle, draw, fill=black] {};
    \draw (5,3) node [scale=0.8, circle, draw, fill=black] {};

\draw (1,1) node [scale=0.9, circle, draw, fill=black, label={[font=\Huge]north west:{1}}] {};
\draw (2,2) node [scale=0.9, circle, draw, fill=black, label={[font=\Huge]north west:{2}}] {};
\draw (3,3) node [scale=0.9, circle, draw, fill=black, label={[font=\Huge]north west:{3}}] {};
\draw (4,3) node [scale=0.9, circle, draw, fill=black, label={[font=\Huge]north west:{4}}] {};

    \begin{scope}[yshift=1.5cm, xshift=8cm, scale=1.5]

        \draw[gray!50, line width=0.8pt] (0,0) circle (1);

        \foreach \i in {1,...,4} {
            \coordinate (n\i) at ({90-(\i-1)*90}:1);
        }

        \foreach \i in {1,...,4} {
            \node[
                circle,
                fill=black,
                inner sep=1.8pt,
                label={[font=\Huge, label distance=-2pt]
                    {90-(\i-1)*90}:\i}
            ] at (n\i) {};
        }

        \draw[line width=1.5, black] (n2)--(n4);

    \end{scope}

\end{tikzpicture}%
}
\end{minipage}
\hfill
\begin{minipage}[t]{0.22\textwidth}
\centering
\vspace{0pt}
\resizebox{\linewidth}{!}{%
\begin{tikzpicture}

    \draw [color=red, line width=1, dashed] (1,1)--(4.4,3);

    \draw [color=black, line width=2]
        (0,0)--(0,1)--(1,1)--(1,3)--(5,3);

    \draw [color=gray, line width=1, dashed] (0,0)--(5,3);

    \draw (0,0) node [scale=0.8, circle, draw, fill=black] {};
    \draw (5,3) node [scale=0.8, circle, draw, fill=black] {};

\draw (1,1) node [scale=0.9, circle, draw, fill=black, label={[font=\Huge]north west:{1}}] {};
\draw (2,3) node [scale=0.9, circle, draw, fill=black, label={[font=\Huge]north west:{2}}] {};
\draw (3,3) node [scale=0.9, circle, draw, fill=black, label={[font=\Huge]north west:{3}}] {};
\draw (4,3) node [scale=0.9, circle, draw, fill=black, label={[font=\Huge]north west:{4}}] {};

    \begin{scope}[yshift=1.5cm, xshift=8cm, scale=1.5]

        \draw[gray!50, line width=0.8pt] (0,0) circle (1);

        \foreach \i in {1,...,4} {
            \coordinate (n\i) at ({90-(\i-1)*90}:1);
        }

        \foreach \i in {1,...,4} {
            \node[
                circle,
                fill=black,
                inner sep=1.8pt,
                label={[font=\Huge, label distance=-2pt]
                    {90-(\i-1)*90}:\i}
            ] at (n\i) {};
        }

        \draw[line width=1.5, black] (n2)--(n3)--(n4)--(n2);

    \end{scope}

\end{tikzpicture}%
}
\end{minipage}
\hfill
\begin{minipage}[t]{0.22\textwidth}
\centering
\vspace{0pt}
\resizebox{\linewidth}{!}{%
\begin{tikzpicture}

    \draw [color=red, line width=1, dashed] (3,2)--(4.7,3);

    \draw [color=black, line width=2]
        (0,0)--(0,2)--(3,2)--(3,3)--(5,3);

    \draw [color=gray, line width=1, dashed] (0,0)--(5,3);

    \draw (0,0) node [scale=0.8, circle, draw, fill=black] {};
    \draw (5,3) node [scale=0.8, circle, draw, fill=black] {};

\draw (1,2) node [scale=0.9, circle, draw, fill=black, label={[font=\Huge]north west:{1}}] {};
\draw (2,2) node [scale=0.9, circle, draw, fill=black, label={[font=\Huge]north west:{2}}] {};
\draw (3,2) node [scale=0.9, circle, draw, fill=black, label={[font=\Huge]north west:{3}}] {};
\draw (4,3) node [scale=0.9, circle, draw, fill=black, label={[font=\Huge]north west:{4}}] {};

    \begin{scope}[yshift=1.5cm, xshift=8cm, scale=1.5]

        \draw[gray!50, line width=0.8pt] (0,0) circle (1);

        \foreach \i in {1,...,4} {
            \coordinate (n\i) at ({90-(\i-1)*90}:1);
        }

        \foreach \i in {1,...,4} {
            \node[
                circle,
                fill=black,
                inner sep=1.8pt,
                label={[font=\Huge, label distance=-2pt]
                    {90-(\i-1)*90}:\i}
            ] at (n\i) {};
        }

        \draw[line width=1.5, black] (n1)--(n2)--(n3)--(n1);

    \end{scope}

\end{tikzpicture}%
}
\end{minipage}
\hfill

\par\vspace{1cm}


\noindent
\hfill
\begin{minipage}[t]{0.22\textwidth}
\centering
\vspace{0pt}
\resizebox{\linewidth}{!}{%
\begin{tikzpicture}

    \draw [color=red, line width=1, dashed] (2,2)--(3.7,3);

    \draw [color=black, line width=2]
        (0,0)--(0,2)--(2,2)--(2,3)--(5,3);

    \draw [color=gray, line width=1, dashed] (0,0)--(5,3);

    \draw (0,0) node [scale=0.8, circle, draw, fill=black] {};
    \draw (5,3) node [scale=0.8, circle, draw, fill=black] {};

\draw (1,2) node [scale=0.9, circle, draw, fill=black, label={[font=\Huge]north west:{1}}] {};
\draw (2,2) node [scale=0.9, circle, draw, fill=black, label={[font=\Huge]north west:{2}}] {};
\draw (3,3) node [scale=0.9, circle, draw, fill=black, label={[font=\Huge]north west:{3}}] {};
\draw (4,3) node [scale=0.9, circle, draw, fill=black, label={[font=\Huge]north west:{4}}] {};

    \begin{scope}[yshift=1.5cm, xshift=8cm, scale=1.5]

        \draw[gray!50, line width=0.8pt] (0,0) circle (1);

        \foreach \i in {1,...,4} {
            \coordinate (n\i) at ({90-(\i-1)*90}:1);
        }

        \foreach \i in {1,...,4} {
            \node[
                circle,
                fill=black,
                inner sep=1.8pt,
                label={[font=\Huge, label distance=-2pt]
                    {90-(\i-1)*90}:\i}
            ] at (n\i) {};
        }

        \draw[line width=1.5, black] (n1)--(n2)--(n4)--(n1);

    \end{scope}

\end{tikzpicture}%
}
\end{minipage}
\hfill
\begin{minipage}[t]{0.22\textwidth}
\centering
\vspace{0pt}
\resizebox{\linewidth}{!}{%
\begin{tikzpicture}

    \draw [color=red, line width=1, dashed] (1,2)--(2.7,3);

    \draw [color=black, line width=2]
        (0,0)--(0,2)--(1,2)--(1,3)--(5,3);

    \draw [color=gray, line width=1, dashed] (0,0)--(5,3);

    \draw (0,0) node [scale=0.8, circle, draw, fill=black] {};
    \draw (5,3) node [scale=0.8, circle, draw, fill=black] {};

\draw (1,2) node [scale=0.9, circle, draw, fill=black, label={[font=\Huge]north west:{1}}] {};
\draw (2,3) node [scale=0.9, circle, draw, fill=black, label={[font=\Huge]north west:{2}}] {};
\draw (3,3) node [scale=0.9, circle, draw, fill=black, label={[font=\Huge]north west:{3}}] {};
\draw (4,3) node [scale=0.9, circle, draw, fill=black, label={[font=\Huge]north west:{4}}] {};

    \begin{scope}[yshift=1.5cm, xshift=8cm, scale=1.5]

        \draw[gray!50, line width=0.8pt] (0,0) circle (1);

        \foreach \i in {1,...,4} {
            \coordinate (n\i) at ({90-(\i-1)*90}:1);
        }

        \foreach \i in {1,...,4} {
            \node[
                circle,
                fill=black,
                inner sep=1.8pt,
                label={[font=\Huge, label distance=-2pt]
                    {90-(\i-1)*90}:\i}
            ] at (n\i) {};
        }

        \draw[line width=1.5, black] (n1)--(n3)--(n4)--(n1);

    \end{scope}

\end{tikzpicture}%
}
\end{minipage}
\hfill
\begin{minipage}[t]{0.22\textwidth}
\centering
\vspace{0pt}
\resizebox{\linewidth}{!}{%
\begin{tikzpicture}

    \draw [color=black, line width=2]
        (0,0)--(0,3)--(1,3)--(5,3);

    \draw [color=gray, line width=1, dashed] (0,0)--(5,3);

    \draw (0,0) node [scale=0.8, circle, draw, fill=black] {};
    \draw (5,3) node [scale=0.8, circle, draw, fill=black] {};

\draw (1,3) node [scale=0.9, circle, draw, fill=black, label={[font=\Huge]north west:{1}}] {};
\draw (2,3) node [scale=0.9, circle, draw, fill=black, label={[font=\Huge]north west:{2}}] {};
\draw (3,3) node [scale=0.9, circle, draw, fill=black, label={[font=\Huge]north west:{3}}] {};
\draw (4,3) node [scale=0.9, circle, draw, fill=black, label={[font=\Huge]north west:{4}}] {};

    \begin{scope}[yshift=1.5cm, xshift=8cm, scale=1.5]

        \draw[gray!50, line width=0.8pt] (0,0) circle (1);

        \foreach \i in {1,...,4} {
            \coordinate (n\i) at ({90-(\i-1)*90}:1);
        }

        \foreach \i in {1,...,4} {
            \node[
                circle,
                fill=black,
                inner sep=1.8pt,
                label={[font=\Huge, label distance=-2pt]
                    {90-(\i-1)*90}:\i}
            ] at (n\i) {};
        }

        \draw[line width=1.5, black]
            (n1)--(n2)--(n3)--(n4)--(n1);

    \end{scope}

\end{tikzpicture}%
}
\end{minipage}
\hfill

\caption{All lattice paths weakly above the main diagonal of the $a\times b$ rectangle for $(a,b)=(3,5)$ and their corresponding inhomogeneous noncrossing partitions.}
\label{Fig_inhomogeneous35}

\end{figure}
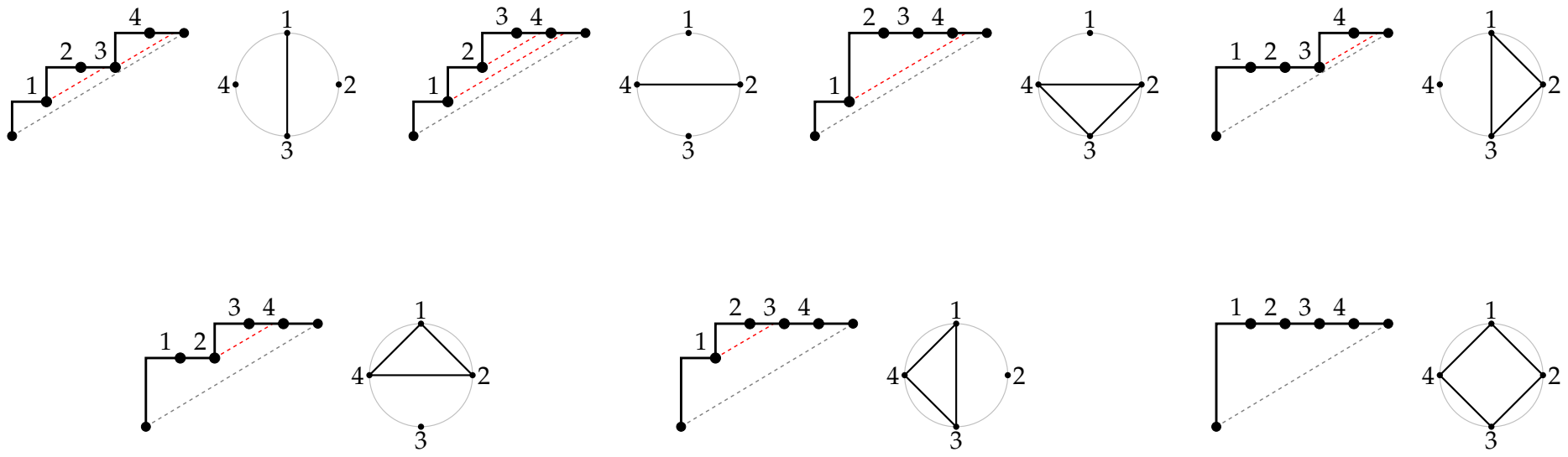

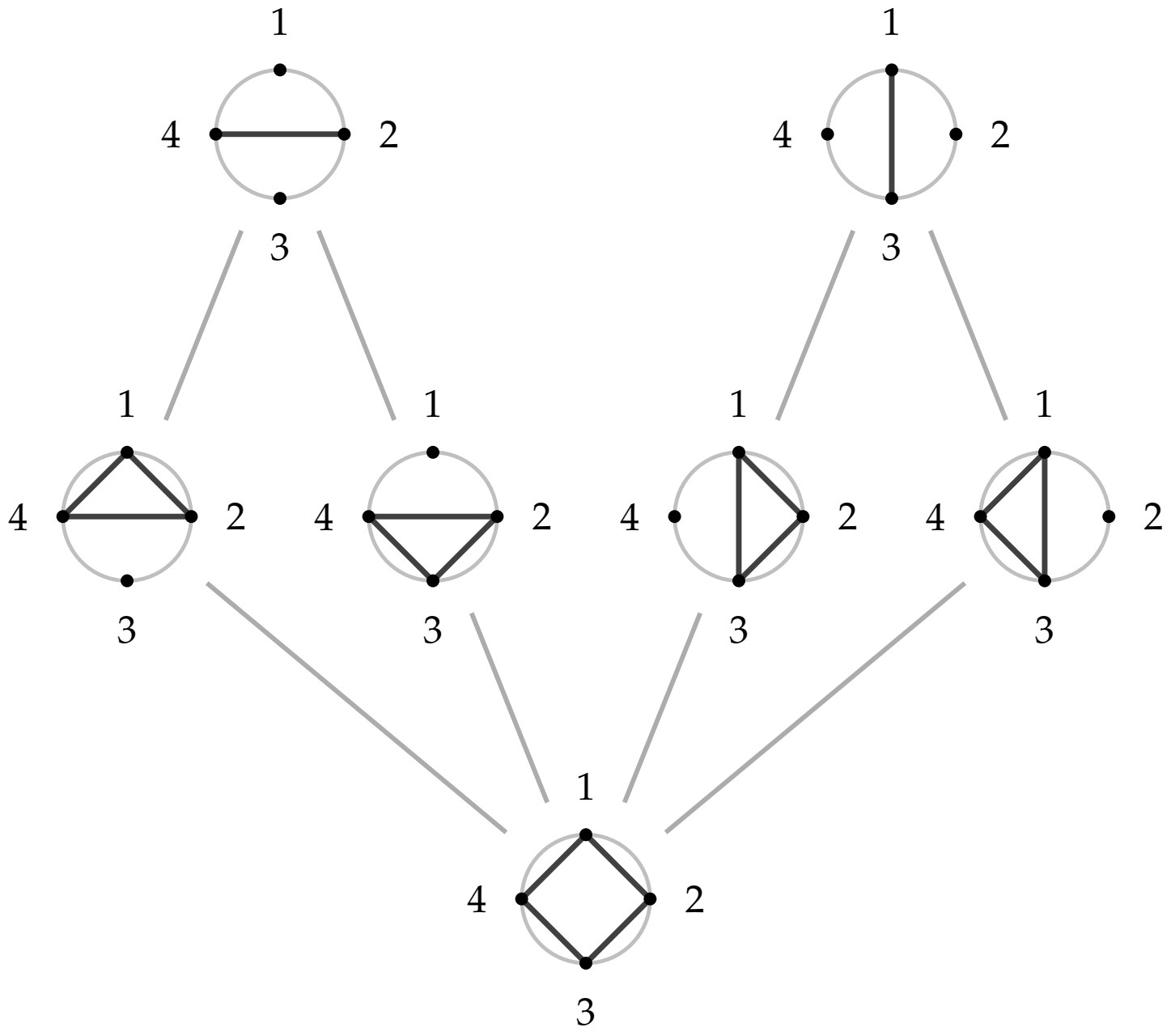
\begin{figure}[htbp]
\centering

\begin{tikzpicture}[
    x=1.25cm,
    y=1.25cm,
    line cap=round,
    line join=round
]


\coordinate (I)     at (0,-3);
\coordinate (A1)    at (-3,-.5);
\coordinate (A2)    at (-1,-.5);
\coordinate (A3)    at (1,-.5);
\coordinate (A4)    at (3,-.5);
\coordinate (beta)  at (-2,2);
\coordinate (alpha) at (2,2);


\draw[gray!65, line width=1.1pt]
    (I)--(A1)
    (I)--(A2)
    (I)--(A3)
    (I)--(A4);

\draw[gray!65, line width=1.1pt]
    (A1)--(beta)
    (A2)--(beta)
    (A3)--(alpha)
    (A4)--(alpha);


\begin{scope}[shift={(I)}]

    \fill[white] (0,0) circle (.68);
    \draw[gray!50, line width=.9pt] (0,0) circle (.42);

    \draw[black!75, line width=1.3pt]
        (0,.42)--(.42,0)--(0,-.42)--(-.42,0)--cycle;

    \foreach \angle in {90,0,-90,180}
        \fill[black] (\angle:.42) circle (1.5pt);

    \node[font=\small, anchor=south] at (0,.55) {1};
    \node[font=\small, anchor=west] at (.55,0) {2};
    \node[font=\small, anchor=north] at (0,-.55) {3};
    \node[font=\small, anchor=east] at (-.55,0) {4};

\end{scope}


\begin{scope}[shift={(A1)}]

    \fill[white] (0,0) circle (.68);
    \draw[gray!50, line width=.9pt] (0,0) circle (.42);

    \draw[black!75, line width=1.3pt]
        (-.42,0)--(0,.42)--(.42,0)--cycle;

    \foreach \angle in {90,0,-90,180}
        \fill[black] (\angle:.42) circle (1.5pt);

    \node[font=\small, anchor=south] at (0,.55) {1};
    \node[font=\small, anchor=west] at (.55,0) {2};
    \node[font=\small, anchor=north] at (0,-.55) {3};
    \node[font=\small, anchor=east] at (-.55,0) {4};

\end{scope}


\begin{scope}[shift={(A2)}]

    \fill[white] (0,0) circle (.68);
    \draw[gray!50, line width=.9pt] (0,0) circle (.42);

    \draw[black!75, line width=1.3pt]
        (.42,0)--(0,-.42)--(-.42,0)--cycle;

    \foreach \angle in {90,0,-90,180}
        \fill[black] (\angle:.42) circle (1.5pt);

    \node[font=\small, anchor=south] at (0,.55) {1};
    \node[font=\small, anchor=west] at (.55,0) {2};
    \node[font=\small, anchor=north] at (0,-.55) {3};
    \node[font=\small, anchor=east] at (-.55,0) {4};

\end{scope}


\begin{scope}[shift={(A3)}]

    \fill[white] (0,0) circle (.68);
    \draw[gray!50, line width=.9pt] (0,0) circle (.42);

    \draw[black!75, line width=1.3pt]
        (0,.42)--(.42,0)--(0,-.42)--cycle;

    \foreach \angle in {90,0,-90,180}
        \fill[black] (\angle:.42) circle (1.5pt);

    \node[font=\small, anchor=south] at (0,.55) {1};
    \node[font=\small, anchor=west] at (.55,0) {2};
    \node[font=\small, anchor=north] at (0,-.55) {3};
    \node[font=\small, anchor=east] at (-.55,0) {4};

\end{scope}


\begin{scope}[shift={(A4)}]

    \fill[white] (0,0) circle (.68);
    \draw[gray!50, line width=.9pt] (0,0) circle (.42);

    \draw[black!75, line width=1.3pt]
        (-.42,0)--(0,.42)--(0,-.42)--cycle;

    \foreach \angle in {90,0,-90,180}
        \fill[black] (\angle:.42) circle (1.5pt);

    \node[font=\small, anchor=south] at (0,.55) {1};
    \node[font=\small, anchor=west] at (.55,0) {2};
    \node[font=\small, anchor=north] at (0,-.55) {3};
    \node[font=\small, anchor=east] at (-.55,0) {4};

\end{scope}


\begin{scope}[shift={(beta)}]

    \fill[white] (0,0) circle (.68);
    \draw[gray!50, line width=.9pt] (0,0) circle (.42);

    \draw[black!75, line width=1.3pt]
        (.42,0)--(-.42,0);

    \foreach \angle in {90,0,-90,180}
        \fill[black] (\angle:.42) circle (1.5pt);

    \node[font=\small, anchor=south] at (0,.55) {1};
    \node[font=\small, anchor=west] at (.55,0) {2};
    \node[font=\small, anchor=north] at (0,-.55) {3};
    \node[font=\small, anchor=east] at (-.55,0) {4};

\end{scope}


\begin{scope}[shift={(alpha)}]

    \fill[white] (0,0) circle (.68);
    \draw[gray!50, line width=.9pt] (0,0) circle (.42);

    \draw[black!75, line width=1.3pt]
        (0,.42)--(0,-.42);

    \foreach \angle in {90,0,-90,180}
        \fill[black] (\angle:.42) circle (1.5pt);

    \node[font=\small, anchor=south] at (0,.55) {1};
    \node[font=\small, anchor=west] at (.55,0) {2};
    \node[font=\small, anchor=north] at (0,-.55) {3};
    \node[font=\small, anchor=east] at (-.55,0) {4};

\end{scope}

\end{tikzpicture}

\caption{The poset of inhomogeneous noncrossing partitions associated with $(a,b)=(3,5)$.}
\label{Fig_inhomogeneous35_poset}

\end{figure}

\end{example}
\begin{remark}
    Rational noncrossing partitions exhibit rich enumerative and
    symmetry properties. In particular, Bodnar and Rhoades~\cite{bodnar_cyclic_2016}
    proved that they are invariant under rotation and that this action
    exhibits the cyclic sieving phenomenon. They also introduced
    rational noncrossing parking functions, obtained by decorating
    rational noncrossing partitions, and established representation
    theoretic results for the resulting $\mathfrak S_a\times \mathbb{Z}_{b-1}$-action.

    Our posets of $s$-noncrossing partitions exhibit a different
    collection of structural and enumerative properties. In
    particular, we establish enumerative formulas for their maximal
    chains and Möbius function values
    (\Cref{first_maintheorem,second_maintheorem}), and their
    connection with the core label order is studied in
    \cite{mueller2026vcorelabelorder}.
    Thus, although the two families share certain enumerative
    properties in the Fuss--Catalan case, they exhibit distinct
    combinatorial structures and phenomena in general.
\end{remark}

\section*{Acknowledgement}
This work was funded by the Austrian Science Fund (FWF), project numbers  10.55776/P33278 and 10.55776/I5788.

\subsection*{Statement on AI usage}
No AI tools were used in the development of the mathematical content of this manuscript. In particular, AI tools were not used to discover mathematical results or to develop or verify their proofs.





\bibliographystyle{alpha}
\bibliography{sn-bibliography}  
\end{document}